\documentclass[11pt]{article}
\usepackage[a4paper,margin=28mm,headheight=14pt]{geometry}
\usepackage[T1]{fontenc}
\usepackage{lmodern,amsmath,amssymb,amsthm,mathtools,mathrsfs}
\usepackage{enumitem,booktabs,array,longtable,microtype,xurl,cite,needspace}
\usepackage[dvipsnames]{xcolor}
\usepackage{tikz}
\usetikzlibrary{arrows.meta,calc}
\usepackage[colorlinks=true,linkcolor=MidnightBlue,citecolor=MidnightBlue,urlcolor=MidnightBlue]{hyperref}
\newtheorem{theorem}{Theorem}[section]
\newtheorem{proposition}[theorem]{Proposition}
\newtheorem{lemma}[theorem]{Lemma}
\newtheorem{corollary}[theorem]{Corollary}
\theoremstyle{definition}\newtheorem{definition}[theorem]{Definition}
\newtheorem*{definition*}{Definition}

\newtheorem{question}[theorem]{Question}
\theoremstyle{remark}
\numberwithin{equation}{section}
\newcommand{\R}{\mathbb R}
\newcommand{\C}{\mathbb C}
\newcommand{\Z}{\mathbb Z}

\newcommand{\cA}{\mathcal A} \newcommand{\cB}{\mathcal B} \newcommand{\cC}{\mathcal C}
 \newcommand{\cE}{\mathcal E} \newcommand{\cF}{\mathcal F}
 \newcommand{\cH}{\mathcal H} \newcommand{\cI}{\mathcal I}
 \newcommand{\cK}{\mathcal K} 
\newcommand{\cM}{\mathcal M} \newcommand{\cN}{\mathcal N} \newcommand{\cO}{\mathcal O}
\newcommand{\cP}{\mathcal P} \newcommand{\cQ}{\mathcal Q} \newcommand{\cR}{\mathcal R}
  \newcommand{\cU}{\mathcal U}
\newcommand{\cV}{\mathcal V}  \newcommand{\cX}{\mathcal X}
 
\newcommand{\sE}{\mathscr E}
\newcommand{\sN}{\mathscr N}
\newcommand{\sR}{\mathscr R}

\DeclareMathOperator{\Div}{div}
\DeclareMathOperator{\re}{Re}
\DeclareMathOperator{\im}{Im}
\DeclareMathOperator{\img}{im}
\DeclareMathOperator{\Id}{Id}
\DeclareMathOperator{\Int}{int}
\DeclareMathOperator{\Sym}{Sym}
\DeclareMathOperator{\Hess}{Hess}

\DeclareMathOperator{\osc}{osc}
\DeclareMathOperator{\tr}{tr}
\DeclareMathOperator{\Tr}{Tr}
\DeclareMathOperator{\vol}{vol}
\DeclareMathOperator{\Hol}{Hol}
\DeclareMathOperator{\ord}{ord}
\DeclareMathOperator{\dist}{dist}
\DeclareMathOperator{\diam}{diam}
\DeclareMathOperator{\supp}{supp}
\DeclareMathOperator{\Sp}{Sp}
\newcommand{\SL}{\mathrm{SL}}

\newcommand{\dd}{\,\mathrm d}
\newcommand{\loc}{\mathrm{loc}}
\newcommand{\uL}{\underline L}
\def\Xint#1{\mathchoice
 {\XXint\displaystyle\textstyle{#1}}%
 {\XXint\textstyle\scriptstyle{#1}}%
 {\XXint\scriptstyle\scriptscriptstyle{#1}}%
 {\XXint\scriptscriptstyle\scriptscriptstyle{#1}}%
 \!\int}
\def\XXint#1#2#3{{\setbox0=\hbox{$#1{#2#3}{\int}$ }\vcenter{\hbox{$#2#3$ }}\kern-.6\wd0}}
\def\fint{\Xint-}

\newcommand{\Mmet}{\cM_{\mathrm{met}}}
\newcommand{\geuc}{g_{\rm euc}}
\newcommand{\tM}{\widetilde M}
\newcommand{\tg}{\widetilde g}
\newcommand{\bt}{\mathbf t}

\newcommand{\vnd}{v_{\rm nd}}
\newcommand{\vTW}{v_{\rm TW}}
\newcommand{\fTW}{f_{\rm TW}}
\newcommand{\atet}{\alpha_{\rm tet}}
\newcommand{\Ptet}{P_{\rm tet}}
\newcommand{\Vtr}{V_{\rm tr}}

\newcommand{\bdX}{\partial\overline{\cX}}

\setlist[enumerate,1]{label=\textup{(\roman*)},leftmargin=2.4em}
\let\oldthebibliography\thebibliography
\renewcommand{\thebibliography}[1]{\oldthebibliography{#1}%
  \setlength{\itemsep}{1.5pt plus .3pt minus .3pt}}

\hypersetup{pdftitle={Generic Regularity of Z/2 Harmonic One-Forms at the Morgan--Shalen Boundary},pdfauthor={Siqi He}}
\title{Generic Regularity of $\Z/2$ Harmonic One-Forms\\
at the Morgan--Shalen Boundary}
\author{Siqi He}
\date{}
\begin{document}
\maketitle
\begin{abstract}
Let $M$ be a closed three-manifold, and fix a point in the Morgan--Shalen boundary of the $\SL_2(\C)$ character variety of $\pi_1(M)$. For every Riemannian metric $g$ on $M$, this boundary point uniquely determines a $\Z/2$ harmonic one-form $v_g$. We prove that for a generic metric $g$, the branch locus of $v_g$ is a finite embedded graph with smooth edges and four-valent vertices: along the edges, the tangent cone of $v_g$ is the nondegenerate model, while at each vertex it is the first Taubes--Wu tetrahedral model.
\end{abstract}

\section{Introduction}\label{sec:intro}
$\Z/2$ harmonic one-forms, introduced by Taubes \cite{Taubes13}, describe the ideal boundary of the moduli space of flat $\SL_2(\C)$ connections on a closed three-manifold. When a sequence of flat connections degenerates with unbounded energy, a subsequence has a rescaled limit given by a $\Z/2$ harmonic one-form. More generally, moduli spaces in gauge theory with non-compact structure groups often fail to be compact, and $\Z/2$ harmonic spinors arise as rescaled limits in their compactness theorems. Examples include $\SL_2(\C)$ generalizations of the anti-self-dual equations and the Kapustin--Witten equations \cite{Taubes13b,TaubesKW}, the Vafa--Witten equations \cite{TaubesVW}, and generalized Seiberg--Witten equations \cite{HaydysWalpuski,WalpuskiZhang}.

Let $M$ be a closed, connected, oriented three-manifold. A $\Z/2$ harmonic one-form $v$ on $M$ vanishes on a closed set $Z$ and takes values in a flat real line bundle $\cI$ over $M\setminus Z$. A main difficulty in studying $\Z/2$ harmonic one-forms is that the singular set is not known to be smooth; by the work of Taubes and Zhang \cite{Taubes,Zhang}, $Z$ is only known to have locally finite length. Li, Parise and Zhang \cite{LiPariseZhang} showed that, near nondegenerate points, where the frequency is $1/2$, the branching locus is a smooth curve. When the singular set is assumed to be a smooth curve, Donaldson \cite{Donaldson21} developed the deformation theory of $\Z/2$ harmonic one-forms under variations of the metric; see also \cite{Parker23,Takahashi23,HeParkerWalpuski,HeRzemienieckiWalpuski}, and \cite{HaydysMazzeoTakahashi,HaydysMazzeoTakahashiExamples,ChenHeYan,ChenHeExamples} for branching along a graph. This leads naturally to the following question of Taubes.

\begin{question}[Taubes {\cite[p.~9]{Taubes13}}]\label{q:taubes}
	Is there a ``generic metric'' theorem for $\Z/2$ harmonic one-forms, to the effect that, for a metric in a suitable dense set, the zero locus $Z$ is the union of a finite set and a compact embedded Lipschitz, or even smooth, curve?
\end{question}

When the singular set is not known to be smooth or graphic, these deformation results do not apply, and the dependence of a $\Z/2$ harmonic one-form on the metric requires a different formulation. Such a formulation comes from the Morgan--Shalen compactification and \cite{HWZ}.

Let $\Gamma:=\pi_1(M)$. Culler and Shalen \cite{CullerShalen} and Morgan and Shalen \cite{MorganShalen} compactified the $\SL_2(\C)$ character variety $\cX(\Gamma)$ of $\Gamma$ by projective classes of length functions, and each ideal point is represented by an isometric action of $\Gamma$ on an $\R$-tree. Each ideal point has such a representative that, for every Riemannian metric $g$ on $M$, admits an equivariant harmonic map from $\tM$ to the tree \cite{KS,DaskalopoulosDostoglouWentworth}. He, Wentworth and Zhang \cite{HWZ} showed that the differential of this map is a $\Z/2$ harmonic one-form, and that this gives a map from the Morgan--Shalen boundary to the boundary of Taubes's compactification of flat $\SL_2(\C)$ connections. For a fixed action, the one-form is thus determined by the metric.

Fix a complete $\R$-tree $(T,d_T)$ and an isometric action $\rho\colon\Gamma\curvearrowright T$ with no fixed point, no fixed end and no invariant geodesic. Let $\Mmet$ be the space of smooth Riemannian metrics on $M$ with the smooth topology. For every $g\in\Mmet$, there is a unique $\rho$-equivariant harmonic map
\[
 u_g\colon(\tM,\tg)\longrightarrow T
\]
\cite{HWZ}, and we write $v_g$ for its $\Z/2$ harmonic one-form.

Away from its zero locus $Z_g$, the one-form $v_g$ takes values in a flat real line bundle $\cI_g$. The discontinuity locus $D_g$ is the set of points where $\cI_g$ does not extend as a flat real line bundle. The singular set $S_g$ of $u_g$ is the set of points with no neighborhood whose image lies in a geodesic. The precise definitions are given in Section~\ref{sec:loci}, and we have $D_g\subset S_g\subset Z_g$. In this setting, a reformulation of Question~\ref{q:taubes} becomes the following.

\begin{question}[Reformulation of Question~\ref{q:taubes}]\label{q:reformulation}
Given the action $\rho$, is the discontinuity locus $D_g$ of $v_g$ a graph for a generic metric $g\in\Mmet$?
\end{question}

In Question~\ref{q:reformulation}, the action $\rho$ is fixed and only the metric varies. We do not know how to prove an analogous generic regularity theorem for the universal moduli space of $\Z/2$ harmonic one-forms.

At a point $p\in Z_g$, the rescalings of $v_g$ at $p$ converge, up to scale and sign, to a homogeneous $\Z/2$ harmonic one-form on $\R^3$ \cite{SpinorTangentUniqueness}. We say that $v_g$ has \emph{tangent cone} a homogeneous model at $p$ if, up to rotation and multiplication by a nonzero constant, the model is this limit. Two models are relevant.

\begin{definition*}
The \emph{nondegenerate model} is the homogeneous $\Z/2$ harmonic one-form $d\re(z^{3/2})$ on $\R^3$, where $z:=x_1+ix_2$. Its zero locus is the $x_3$-axis. The \emph{first Taubes--Wu tetrahedral model} is the homogeneous $\Z/2$ harmonic one-form obtained by differentiating the homogeneous harmonic extension of the first tetrahedral eigensection of Taubes and Wu \cite{TaubesWuModels}. Its zero locus consists of four rays through the vertices of a regular tetrahedron.
\end{definition*}

\begin{figure}[!htbp]
\centering
\begin{tikzpicture}[x=1cm,y=1cm,>=Stealth,font=\small]
\begin{scope}[shift={(0,0)}]
 \draw[gray] (0,0) circle (1.05);
 \draw[gray,dashed] (-1.05,0) arc[start angle=180,end angle=0,x radius=1.05,y radius=.27];
 \draw[gray] (-1.05,0) arc[start angle=180,end angle=360,x radius=1.05,y radius=.27];
 \draw[MidnightBlue,thick] (0,-1.05)--(0,1.05);
 \fill[MidnightBlue] (0,1.05) circle (2.2pt) (0,-1.05) circle (2.2pt);
 \fill[gray] (0,0) circle (1.2pt);
 \node[align=center] at (0,-1.55) {Nondegenerate model};
\end{scope}
\begin{scope}[shift={(5,0)}]
 \draw[gray] (0,0) circle (1.05);
 \draw[gray,dashed] (-1.05,0) arc[start angle=180,end angle=0,x radius=1.05,y radius=.27];
 \draw[gray] (-1.05,0) arc[start angle=180,end angle=360,x radius=1.05,y radius=.27];
 % Orthographic projection of four regular tetrahedral directions.
 \coordinate (a) at (0,.974);
 \coordinate (b) at (.339,-.673);
 \coordinate (c) at (-.975,-.260);
 \coordinate (d) at (.636,-.040);
 \draw[MidnightBlue,thick,dashed] (c)--(0,0)--(d);
 \draw[MidnightBlue,thick] (a)--(0,0)--(b);
 \foreach \point in {a,b,c,d}{\fill[MidnightBlue] (\point) circle (2.2pt);}
 \fill[gray] (0,0) circle (1.2pt);
 \node[align=center] at (0,-1.55) {Taubes--Wu tetrahedral model};
\end{scope}
\end{tikzpicture}
\caption{Zero directions of the two models on the unit sphere.}
\label{fig:cone-links}
\end{figure}
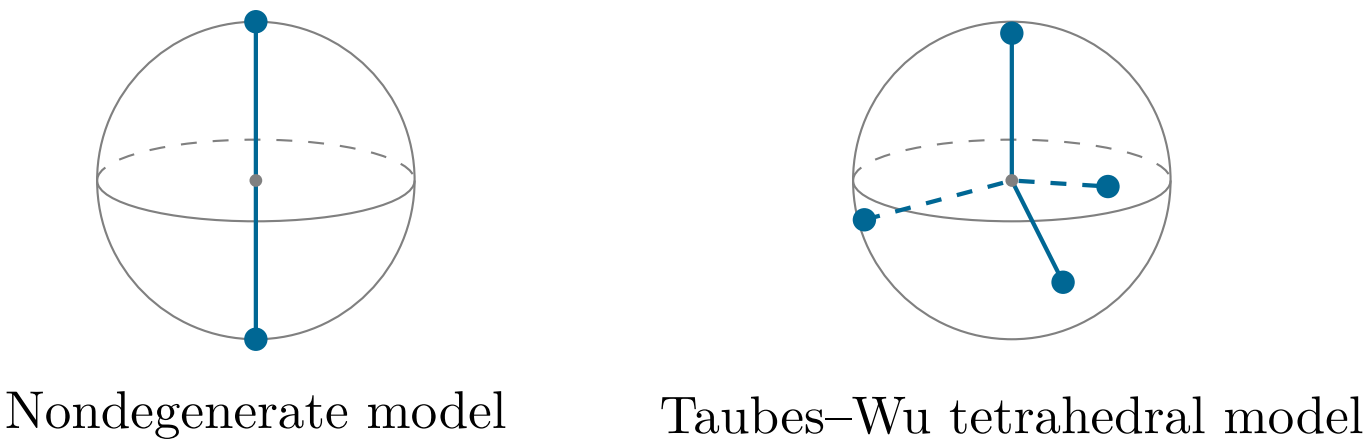

\begin{definition*}
The pair $(v_g,D_g)$ has a \emph{tetrahedral graph singularity} if $D_g$ is a finite embedded graph with the following properties.
\begin{enumerate}
\item At every point of valence two, $D_g$ is locally a smooth embedded arc and $v_g$ has tangent cone the nondegenerate model.
\item Every other point $p\in D_g$ is a four-valent vertex, and $v_g$ has tangent cone the first Taubes--Wu tetrahedral model at $p$.
\end{enumerate}
In particular, the definition allows \(D_g\) to be a smooth embedded link, possibly empty.
\end{definition*}

Here a finite embedded graph means the image of a finite topological graph embedded in $M$. Moreover, near $p\in Z_g\setminus D_g$, we write $v_g=dF$ with $F$ harmonic. We call $p$ a \emph{Morse} zero if $\Hess F(p)$ is nonsingular. A subset of $\Mmet$ is residual if its complement is meager.

\begin{theorem}\label{thm:main}
There is a residual set of metrics $g\in\Mmet$ for which $(v_g,D_g)$ has a tetrahedral graph singularity and $Z_g\setminus D_g$ is a finite set of Morse zeros.
\end{theorem}

In general, four-valent vertices cannot be excluded by a generic choice of metric. By Proposition~\ref{prop:tet-persistence}, they are stable under small perturbations of the metric. In Appendix~\ref{app:tetrahedral-example}, we construct an explicit $\Z/2$ harmonic 1-form on $M=(S^1\times S^2)\#(S^1\times S^2)$, a boundary point $\xi$ and a metric $g_0$ such that for any $g$ sufficiently close to $g_0$, $D_{g,\xi}$ is a graph with four-valent vertices, see Theorem~\ref{thm:tetrahedral-example} and Corollary~\ref{cor:cayley-boundary}.

Theorem~\ref{thm:main} answers Question~\ref{q:reformulation}. Recently, Walpuski \cite{WalpuskiSplitting} smoothed the Taubes--Wu tetrahedral model on $\R^3$ by splitting the four-valent vertex of the target tree into two trivalent vertices. Following his idea, we obtain a direct corollary of Theorem~\ref{thm:main}.

\begin{corollary}[{cf.\ \cite{WalpuskiSplitting}}]\label{cor:trivalent}
Suppose that every point of $T$ has valence at most three. Then there is a residual set of metrics $g\in\Mmet$ for which $D_g$ is a smooth embedded link and $v_g$ has tangent cone the nondegenerate model at every point of $D_g$.
\end{corollary}

Let $\overline{\cX(\Gamma)}$ be the Morgan--Shalen compactification and $\partial\overline{\cX(\Gamma)}$ its boundary. For $g\in\Mmet$ and $\xi\in\partial\overline{\cX(\Gamma)}$, let $v_{g,\xi}$ be the $\Z/2$ harmonic one-form given by the boundary map of He--Wentworth--Zhang \cite{HWZ}, and let $D_{g,\xi}$ be its discontinuity locus.

By Theorem~\ref{thm:main} and Lemma~\ref{lem:boundary-actions}, for every $\xi\in\partial\overline{\cX(\Gamma)}$, the pair $(v_{g,\xi},D_{g,\xi})$ has a tetrahedral graph singularity for a residual set of metrics $g\in\Mmet$. If the metric is fixed and $\xi$ varies, we have the following result.

\begin{corollary}\label{cor:ms-boundary}
There is a residual set of metrics $g\in\Mmet$ for which $(v_{g,\xi},D_{g,\xi})$ has a tetrahedral graph singularity for a residual set of $\xi\in\partial\overline{\cX(\Gamma)}$.
\end{corollary}

\medskip
\noindent\textbf{Ideas of the proof.}
As pointed out by Donaldson \cite{Donaldson21}, the discontinuity locus $D_g$ can be viewed as a free boundary. A difficulty in proving generic regularity is that we have no direct control over how $D_g$ varies under perturbations of the metric. For the classical and thin obstacle problems, generic regularity of free boundaries is proved using one-parameter families of solutions that are monotone in the parameter, together with cleaning lemmas \cite{FigalliRosOtonSerra,FernandezRealTorresLatorre}. In our setting, due to the $\Z/2$ ambiguity, there is no natural ordering of the harmonic maps as the metric varies.

Our starting point is the tangent cone. By the classification of Chen \cite{FourPointSpectrum}, the only homogeneous harmonic maps of frequency less than two are the nondegenerate model and the first Taubes--Wu tetrahedral model. The two models are special because all their lower modes come from translations of $\R^3$. For any other tangent cone model, the space of lower modes has dimension at least four. 

Moreover, the tangent map of the harmonic map $u_g$ is unique \cite{SpinorTangentUniqueness}, which controls the behavior of $D_g$ near these points. Therefore, the main task is to show that, for a generic metric, the tangent map at every point of $D_g$ is given by one of the two models above. We will use the extra lower mode of each of the other models to perturb such tangent cones away.

To be more explicit, we call a singular point \emph{exceptional} if its tangent map is not one of the two models. At an exceptional point $p$ of $g$, we vary the metric in four directions supported away from $p$. This gives metrics $g_{\bt}$, $\bt\in\R^4$ near $0$, with $g_0=g$, such that the derivatives of $u_{g_{\bt}}$ with respect to $\bt$ approximate four lower modes. Such variations exist by a Runge-type approximation (Section~\ref{sec:transfer-section}).

The main new ingredient is a quantitative replacement for transversality. The three-ball inequality of Section~\ref{sec:three-ball} shows that, for $\bt\ne \bt'$, the maps $u_{g_{\bt}}$ and $u_{g_{\bt'}}$ stay separated at all small scales around $p$. Therefore, if $g_{\bt}$ and $g_{\bt'}$ have exceptional points close to each other, then $\bt$ and $\bt'$ are close, in a H\"older sense. Since the exceptional points vary in a three-dimensional space while $\bt$ varies in $\R^4$, for almost every $\bt$ the metric $g_{\bt}$ has no exceptional point near $p$. A countability argument then shows that the metrics with an exceptional point form a meager set.

\medskip
\noindent\textbf{Acknowledgements.} The author would like to thank Jiahuang Chen, Rafe Mazzeo, Thomas Walpuski, Richard Wentworth, Greg Parker and Boyu Zhang for many helpful comments and discussions during the preparation of this paper.

\medskip
\noindent\textbf{AI disclosure.} GPT-5.6 and Astra 6 were used extensively in preparing this paper, including for literature review and for developing definitions and proofs. Astra 6.3 has been used to shorten some proofs. The formulation of the generic regularity problem via the Morgan--Shalen boundary is based on earlier joint work with Wentworth and Zhang~\cite{HWZ}.

The author previously thought that some form of generic regularity for $\Z/2$ harmonic one-forms should hold, and expected that for a generic metric the discontinuity locus would be a smooth embedded curve. In August 2026, GPT-5.6 gave the counterexample in Appendix~\ref{app:tetrahedral-example}, where the discontinuity locus has two four-valent vertices that are stable under small perturbations of the metric. With the help of GPT-5.6, the author also studied the stability of the discontinuity locus near the nondegenerate model of frequency $1/2$.

After that, the author considered what other singularities of the discontinuity locus are stable under metric perturbations. Using GPT-6 Astra, the author obtained an initial proof of the classification of tangent maps of degree less than two, though the proof was very complicated. Later, Jiahuang Chen~\cite{FourPointSpectrum} gave a complete classification with a much simpler argument.

From this classification, the author noticed that the nondegenerate model and the tetrahedral model share a common property: every lower mode of either model comes from a translation of $\R^3$. Then, using GPT, the author pursued this direction. However, carrying out this approach required comparing rescalings at a singular point with the same tangent map at all sufficiently small scales. This brought the author back to the uniqueness of tangent cones for $\Z/2$ harmonic one-forms, a problem for which the author had previously tried to construct a counterexample in \cite{ChenHeExamples}, and led to the work in~\cite{SpinorTangentUniqueness}.

In early November 2026, the author combined these arguments and got the first draft of this series of papers using AI. The author later read through and rewrote most of the paper to make it more accessible. The author takes full responsibility for its contents.

\section{Harmonic maps to trees and \texorpdfstring{$\Z/2$}{Z/2} harmonic one-forms}\label{sec:prelim}

In this section, we introduce basic properties of harmonic maps into $\R$-trees and their associated $\Z/2$ harmonic one-forms, following \cite{GS,Sun,HWZ}.

\subsection{Harmonic maps to trees}\label{sec:conventions}

An $\R$-tree $(T,d_T)$ is a complete metric space in which any two points are joined by a unique arc, and this arc is isometric to an interval.

Let $M$, $\Gamma$, $T$ and $\rho$ be as in Section~\ref{sec:intro}. A metric $g$ on $M$ lifts to a metric $\tg$ on $\tM$. We write $\dd V_g$ and $\dd S_g$ for the volume and induced area measures, $B_r^g(p)$ for the geodesic ball centered at $p$, $B_r(x)\subset\R^3$ for the Euclidean ball centered at $x$, and $B_r:=B_r(0)$. We denote distance by $d_g$. Our Laplacian is $\Delta:=\Div\nabla$, so $-\Delta\ge0$.

We use the Korevaar--Schoen definition of Sobolev maps and energy \cite{KS}. In particular, for a $\rho$-equivariant map $u\colon(\tM,\tg)\to T$ in $W^{1,2}_{\loc}$, the measures
\[
 \frac{3}{4\pi r^2}\int_{\partial B_r^{\tg}(x)}
 \frac{d_T(u(x),u(y))^2}{r^2}\,\dd S_{\tg}(y)\,\dd V_{\tg}(x)
\]
converge weakly on compact subsets as $r\downarrow0$. We write $|\nabla u|_g^2\dd V_{\tg}$ for the limiting measure. Since $u$ is $\rho$-equivariant, the energy density $|\nabla u|_g^2$ descends to $M$, and we define the energy of $u$ by
\[
 E_g(u):=\int_M|\nabla u|_g^2\dd V_g.
\]
A map $u\in W^{1,2}_{\loc}(\tM,T)$ is \emph{harmonic} if it minimizes energy under compactly supported variations. We use the same definition for maps from any connected Riemannian three-manifold to an $\R$-tree.

Harmonic maps are locally Lipschitz \cite{GS,Sun}. By \cite[Proposition~3.4]{GS}, a nonconstant harmonic map is nonconstant on every nonempty open set.

The following theorem of Sun describes the local image of a harmonic map.

\begin{theorem}[{\cite[Theorem~1.4]{Sun}}]\label{thm:sun}
The image of a harmonic map $u$ to an $\R$-tree is locally finite, that is, every point in the domain has a neighborhood whose image is contained in a finite union of geodesic segments.
\end{theorem}

Hence, for every point $p$ in the domain, there is a ball $B$ about $p$ such that $u(B)$ is contained in a finite union of geodesic segments that start at $u(p)$ and meet only at $u(p)$. We call such a union a \emph{star} with vertex $u(p)$, and we call the segments its \emph{branches}.

A star with branches numbered by $1,\dots,N$ is called a \emph{labeled star}. We identify it isometrically with a subset of the standard $N$-star
\[
 \Sigma_N:=\bigcup_{i=1}^N\{te_i:t\ge0\}\subset\R^N
\]
with its path metric, such that the vertex is $o=0$ and the $i$th branch lies in $\{te_i:t\ge0\}$. Then we have $u(B)\subset\Sigma_N$ with $u(p)=o$.

Let $u$ be a nonconstant harmonic map to an $\R$-tree, and let $p$ be a point in its domain. For small $r>0$, we define
\[
 A_u(p,r):=\Bigl(\frac1{r^2}\int_{\partial B_r^g(p)}d_T(u,u(p))^2\dd S_g\Bigr)^{1/2},\; E_u(p,r):=\int_{B_r^g(p)}|\nabla u|_g^2\dd V_g.
\]
The \emph{frequency} of $u$ at $p$ is defined as
\[
 N_u(p,r):=\frac{E_u(p,r)}{rA_u(p,r)^2}.
\]
When $u$ and $p$ are fixed, we simply write $A(r)$, $E(r)$ and $N(r)$. By \cite{GS,Sun}, there is a constant $C$, depending only on the geometry of $g$ near $p$, such that
\begin{equation}\label{eq:frequency-monotone}
 e^{Cs^2}N(s)\le e^{Cr^2}N(r)\qquad(0<s\le r).
\end{equation}
Hence the limit
\[
 \ord_pu:=\lim_{r\downarrow0}N_u(p,r)
\]
exists, and we call it the \emph{order} of $u$ at $p$. For the Euclidean metric, $N$ is constant if and only if $u$ is homogeneous about $p$.

Put $\alpha:=\ord_pu$. Since $u(B)\subset\Sigma_N$ with $o=u(p)$ for a small ball $B$ about $p$, we have $\Delta_gd_T(u,u(p))^2=2|\nabla u|_g^2$ near $p$, and hence
\[
 \frac{d}{dr}\log A(r)=\frac{N(r)}r+O(r).
\]
Integrating from $r$ to $tr$, we obtain, for every $t>0$,
\begin{equation}\label{eq:scaling-ratio}
 \lim_{r\downarrow0}\frac{A(tr)}{A(r)}=t^\alpha,\qquad
 \lim_{r\downarrow0}\frac{E(tr)}{E(r)}=t^{2\alpha+1}.
\end{equation}

\subsection{The associated \texorpdfstring{$\Z/2$}{Z/2} harmonic one-form}\label{sec:loci}

\begin{definition}\label{def:z2-form}
Let $(M,g)$ be a closed Riemannian three-manifold. A \emph{$\Z/2$ harmonic one-form} on $M$ is a triple $(Z,\cI,v)$ with the following properties.
\begin{enumerate}
 \item $Z\subsetneq M$ is a closed set, and $\cI$ is a flat real line bundle over $M\setminus Z$ with a parallel fiber metric.
 \item $v$ is a smooth nowhere vanishing $\cI$-valued one-form on $M\setminus Z$ with
 \[
  dv=d^*v=0,\qquad \int_{M\setminus Z}|\nabla v|^2\dd V_g<\infty.
 \]
 \item The function $|v|$ extends to a H\"older continuous function on $M$ with $Z=|v|^{-1}(0)$.
\end{enumerate}
We call $Z$ the \emph{zero locus} of $v$. A point $p\in Z$ is a \emph{point of discontinuity} if $\cI$ is nontrivial on $B\setminus Z$ for every small ball $B$ about $p$. The \emph{discontinuity locus} $D\subset Z$ is the set of points of discontinuity.
\end{definition}

We regard $\cI$ as a flat real line bundle over $M\setminus D$.

Let $\Omega$ be a connected Riemannian three-manifold, and let $u\colon\Omega\to T$ be a nonconstant harmonic map. A point $p\in\Omega$ is called \emph{regular} if there is a neighborhood $W$ of $p$ such that $u(W)$ is contained in a geodesic in $T$. The \emph{singular set} $S_u$ is the set of non-regular points. If $\tau$ is an arclength coordinate on the geodesic, then $\tau\circ u$ is an ordinary harmonic function on $W$.

The function $|\nabla u|$ has a continuous representative, and every point at which it is nonzero is regular. Put
\[
 Z_u:=\{p\in\Omega:|\nabla u|(p)=0\}.
\]
For different choices of $W$ and $\tau$, the one-forms $d(\tau\circ u)$ agree up to sign on the overlaps. These signs define a flat real line bundle $\cI_u$ over $\Omega\setminus Z_u$ with a parallel fiber metric, and the one-forms $d(\tau\circ u)$ define an $\cI_u$-valued one-form $v_u$ with $|v_u|=|\nabla u|$. We write $D_u\subset Z_u$ for the discontinuity locus of $\cI_u$. By definition, we have
\begin{equation}\label{eq:locus-inclusion}
 D_u\subset S_u\subset Z_u.
\end{equation}
Moreover, if $V$ is open and $u(V)\subset\Sigma_N$, then $S_u\cap V\subset u^{-1}(o)$.

Now we consider the $\rho$-equivariant harmonic map $u_g\colon(\tM,\tg)\to T$. Since $\rho$ has no fixed point, $u_g$ is nonconstant. Since $u_g$ is $\rho$-equivariant, the constructions above descend to $M$, and we denote the resulting objects by $S_g$, $Z_g$, $D_g$, $\cI_g$ and $v_g$. By \cite{HWZ}, $(Z_g,\cI_g,v_g)$ is a $\Z/2$ harmonic one-form on $M$.

\begin{proposition}\label{prop:primitive}
Let $V$ be an open set with $u(V)\subset\Sigma_N$. Then there is a harmonic section $F\in C^\infty(V\setminus D_u;\cI_u)$ with
\[
 dF=v_u,\qquad |F|=d_T(u,o).
\]
\end{proposition}
\begin{proof}
Near a point of $V\setminus Z_u$, we choose the arclength coordinate $\tau$ with $\tau(o)=0$, and put $F:=\tau\circ u$. Then $F$ is harmonic with $dF=v_u$ and $|F|=d_T(u,o)$. The coordinate $\tau$ is unique up to sign, so $F$ is a section of $\cI_u$ over $V\setminus Z_u$. Since $|F|$ is locally bounded, by Lemma~\ref{lem:capacity}, $F$ extends to a harmonic section in $C^\infty(V\setminus D_u;\cI_u)$.
\end{proof}

By \cite[Theorem~5.6]{HWZ}, we have $\ord_pu=1$ for $p\notin Z_u$, and there is a constant $\delta_0>0$, depending only on the dimension of the domain, such that
\begin{equation}\label{eq:order-gap}
 \ord_pu\ge1+\delta_0\qquad(p\in Z_u).
\end{equation}

\begin{lemma}\label{lem:order-two}
We have $\ord_pu\ge2$ for every $p\in Z_u\setminus D_u$.
\end{lemma}
\begin{proof}
Let $B$ be a small ball about $p$ with $u(B)\subset\Sigma_N$ and $o=u(p)$. By Proposition~\ref{prop:primitive}, there is a harmonic function $F$ on $B$ with $|F|=d_T(u,o)$ and $|dF|=|v_u|$. Then $F(p)=0$ and $dF(p)=0$. Since $\ord_pu$ is the vanishing order of $F$ at $p$, we have $\ord_pu\ge2$.
\end{proof}

\subsection{Convergence of harmonic maps}\label{sec:local-compactness}

Let $\Omega$ be a connected three-manifold. For a metric $g$ on $\Omega$, a harmonic map $u\colon(\Omega,g)\to T$ and $K\Subset\Omega$, we define the energy on $K$ as
\[
 E_g(u;K):=\int_K|\nabla u|_g^2\dd V_g.
\]

Let $u$ be harmonic with corresponding $\Z/2$ harmonic 1-form $v_u$. Using the fiber metric of $\cI_u$, we define the \emph{quadratic tensor} $v_u\otimes v_u$ on $\Omega\setminus Z_u$ as
\[
 (v_u\otimes v_u)(X,Y):=\langle v_u(X),v_u(Y)\rangle_{\cI_u}.
\]
Since $|v_u\otimes v_u|=|v_u|^2$, the quadratic tensor extends continuously across $Z_u$ by $0$.

Let $g_j\to g$ smoothly on $\Omega$, and let $u_j\colon(\Omega,g_j)\to T$ be harmonic maps.

\begin{proposition}\label{prop:compactness}
Suppose that $u_j$ converges locally uniformly to a nonconstant harmonic map $u\colon(\Omega,g)\to T$. Then the following hold.
\begin{enumerate}
\item $|\nabla u_j|_{g_j}\to|\nabla u|_g$ locally uniformly on $\Omega$. In particular, $E_{g_j}(u_j;K)\to E_g(u;K)$ for every $K\Subset\Omega$.
\item $v_{u_j}\otimes v_{u_j}\to v_u\otimes v_u$ locally uniformly on $\Omega$, and smoothly on compact subsets of $\Omega\setminus Z_u$.
\item If $p_j\to p$ in $\Omega$, then $\limsup_j\ord_{p_j}u_j\le\ord_pu$.
\end{enumerate}
\end{proposition}

The proof is given in Appendix~\ref{app:local-compactness}.

Let $K\subset\Omega\setminus Z_u$ be compact, and let $w$ be another harmonic map with $v_w\otimes v_w$ close to $v_u\otimes v_u$ on $K$. Over $K$, we choose local trivializations of $\cI_u$ and $\cI_w$. Then $v_u$ and $v_w$ could be regarded as ordinary one-forms. We choose suitable trivializations such that 
\begin{equation}\label{eq:bundle-identification}
 \langle v_u,v_w\rangle_g>0.
\end{equation}
This gives an isomorphism $\cI_w\cong\cI_u$ near $K$. By Proposition~\ref{prop:compactness}\textup{(ii)}, this applies to $w=u_j$ for large $j$.

\begin{corollary}[{cf.\ \cite[Theorem~3.7]{Sun}}]\label{cor:exact-trapping}
Let $u_j\to u$ be as in Proposition~\ref{prop:compactness}, and let $X\subset T$ be a closed subtree with $u(B)\subset X$ for a ball $B\Subset\Omega$. Then, for every ball $B'\Subset B$, we have $u_j(B')\subset X$ for large $j$.
\end{corollary}

The proof is given in Appendix~\ref{app:subtree-confinement}.

Now we consider the equivariant harmonic maps $u_g$, $g\in\Mmet$, for the fixed action $\rho$.

\begin{proposition}\label{prop:fixed-action-continuity}
Let $g_0\in\Mmet$.
\begin{enumerate}
\item There are a neighborhood $\cU$ of $g_0$ and $C>0$ such that
\begin{equation}\label{eq:tree-endpoint-bound}
 \sup_M d_T(u_{g'},u_{g''})\le C\|g'-g''\|_{C^0(g_0)}
 \qquad(g',g''\in\cU).
\end{equation}
\item If $g_j\to g_0$ smoothly, then $v_{g_j}\otimes v_{g_j}\to v_{g_0}\otimes v_{g_0}$ uniformly on $M$ and smoothly on compact subsets of $M\setminus Z_{g_0}$.
\end{enumerate}
\end{proposition}

Part \textup{(ii)} follows from \textup{(i)}  and Proposition~\ref{prop:compactness}. The proof of \textup{(i)} is given in Appendix~\ref{app:fixed-action-continuity}.

\begin{corollary}\label{cor:fixed-target}
Let $g\in\Mmet$.
\begin{enumerate}
\item Let $B^+\subset M$ be a ball, and let $X\subset T$ be a closed subtree with $u_g(B^+)\subset X$. Then, for every ball $B\Subset B^+$, there is a neighborhood $\cU$ of $g$ such that $u_{g'}(B)\subset X$ for every $g'\in\cU$.
\item The set $\{(g',p)\in\Mmet\times M:p\in S_{g'}\}$ is closed in $\Mmet\times M$.
\item Let $p\in S_g$. There are a neighborhood $\cU$ of $g$, a ball $B$ about $p$ and a labeled star $\Sigma_N\subset T$ with vertex $u_g(p)$ such that $u_{g'}(B)\subset\Sigma_N$ for every $g'\in\cU$.
\end{enumerate}
\end{corollary}
\begin{proof}
Part \textup{(i)} follows from Proposition~\ref{prop:fixed-action-continuity}\textup{(i)} and Corollary~\ref{cor:exact-trapping}. If $p\notin S_g$, we apply \textup{(i)} to a closed geodesic segment $X$. Then $S_{g'}\cap B=\varnothing$ for every $g'\in\cU$, which gives \textup{(ii)}. For \textup{(iii)}, we choose a ball $B^+$ about $p$ and a closed star $\Sigma_N\subset T$ with vertex $u_g(p)$ such that $u_g(B^+)\subset\Sigma_N$, and apply \textup{(i)} with $X=\Sigma_N$.
\end{proof}

\section{Tangent maps and the discontinuity locus}\label{sec:tangent-models}
Homogeneous $\Z/2$ harmonic one-forms on $\R^3$ and the associated $\Z/2$ eigensections on $S^2$ were studied by Taubes--Wu \cite{TaubesWuModels,TaubesWu} and Chen--He \cite{ChenHe}. We use the tangent map to describe the local structure of $D_g$.

\subsection{Structure of homogeneous harmonic maps}\label{sec:cone-geometry}

\begin{definition}\label{def:cone}
Let $\alpha>1$. A \emph{homogeneous harmonic map of degree $\alpha$} is a nonconstant harmonic map $u\colon\R^3\to\Sigma_N$ satisfying
\[
 u(sx)=s^\alpha u(x),
\]
where $x\in\R^3$ and $s>0$.
\end{definition}

Let $u$ be a homogeneous harmonic map of degree $\alpha$. By Proposition~\ref{prop:primitive}, there is a harmonic section $F\in C^\infty(\R^3\setminus D_u;\cI_u)$ with
\[
 dF=v_u,\qquad |F|=d_T(u,o).
\]
Since $u$ is homogeneous, $F$ is also homogeneous. Put $P_u:=Z_u\cap S^2$, and call its points \emph{punctures}. Write $F=r^\alpha f$, where $f$ is a section of $\cI_u$ over $S^2\setminus P_u$. Since $F$ is homogeneous of degree $\alpha$, we have
\begin{equation}\label{eq:euler-primitive}
 F=\alpha^{-1}\iota_xv_u,\qquad
 |v_u|^2=|df|^2+\alpha^2|f|^2\quad\text{on }S^2\setminus P_u.
\end{equation}
Since $F$ is harmonic, a straightforward computation gives
\[
 -\Delta_{S^2}f=\alpha(\alpha+1)f\qquad\text{on }S^2\setminus P_u.
\]
We call $f$ the \emph{associated $\Z/2$ eigensection}. Since $|f|=d_T(u,o)$ on $S^2$, the function $|f|$ extends continuously to $S^2$.

\begin{definition}\label{def:cone-invariants}
The \emph{nodal set} of $f$ and the \emph{spine} of $u$ are defined as
\[
 \begin{gathered}
 \sN_u:=u^{-1}(o)\cap S^2=\{|f|=0\},\\
 \Sp(u):=\{b\in\R^3:u(x+tb)=u(x)\text{ for all }x\in\R^3,\ t\in\R\}.
 \end{gathered}
\]
The map $u$ is called \emph{cylindrical} if $\Sp(u)\ne\{0\}$.
\end{definition}

For $b\in\R^3$, we write $\partial_bF:=v_u(b)$. Then we have the following.

\begin{lemma}\label{lem:spine-criterion}
Let $b\in\R^3$. Then $b\in\Sp(u)$ if and only if $\partial_bF=0$ on $\R^3\setminus Z_u$.
\end{lemma}
\begin{proof}
If $b\in\Sp(u)$, then $F(x+tb)=F(x)$, so $\partial_bF=0$.

Conversely, suppose that $\partial_bF=0$ on $\R^3\setminus Z_u$. We write $u=(u_1,\dots,u_N)$ in the star $\Sigma_N\subset\R^N$. Note that $|F|=d_T(u,o)$. Put $W:=\R^3\setminus(u^{-1}(o)\cup Z_u)$. Near each point of $W$, exactly one $u_i$ is nonzero, and $u_i=|F|$. Hence we have $\partial_bu_i=0$ on $W$ for every $i$.

It remains to show that $\R^3\setminus W$ has measure zero. Since $dF=v_u\ne0$ on $\R^3\setminus Z_u$, the set $u^{-1}(o)\setminus Z_u=\{F=0\}\setminus Z_u$ is a smooth surface. By \cite{Taubes,Zhang}, $Z_u$ has locally finite length. Hence we have $\partial_bu_i=0$ almost everywhere. Since $u_i$ is Lipschitz, it is constant on every line parallel to $b$, and we conclude $b\in\Sp(u)$.
\end{proof}

\begin{lemma}\label{lem:punctures}
The set $P_u$ is finite, and $P_u\subset\sN_u$.
\end{lemma}
\begin{proof}
By homogeneity, $Z_u\cap\{1/2\le|x|\le2\}$ is a disjoint union of radial segments of length $3/2$. Since $Z_u$ has locally finite length, there are finitely many such segments, so $P_u$ is finite.

By \eqref{eq:euler-primitive}, we have $\alpha|f|\le|v_u|$ on $S^2\setminus P_u$. Moreover, $|v_u|$ is continuous and vanishes on $P_u$, which implies the claim.
\end{proof}

We have the following local expansion of $\Z/2$ eigensections.
\begin{proposition}[{\cite[Lemma~2.3]{TaubesWu}}]\label{prop:puncture-expansion}
Let $q\in P_u$, and let $z$ be a conformal coordinate centered at $q$. There are $c\ne0$ and $n_q\in\tfrac12\Z$ with $n_q\ge\tfrac32$ such that
\[
 f=\re(cz^{n_q})+o(|z|^{n_q}).
\]
\end{proposition}

We call $n_q$ the \emph{vanishing order} of $f$ at $q$. By homogeneity, we have
\begin{equation}\label{eq:ray-order}
 \ord_{tq}u=n_q\qquad(t>0).
\end{equation}

By Proposition~\ref{prop:puncture-expansion}, near each $q\in P_u$ the nodal set $\sN_u$ consists of $2n_q$ arcs meeting at $q$. On $\sN_u\setminus P_u$, by \eqref{eq:euler-primitive}, we have $|df|=|v_u|\ne0$. Therefore $\sN_u\setminus P_u$ is a smooth curve and $\sN_u$ is a finite embedded graph. The \emph{nodal domains} of $f$ are defined to be the components of $S^2\setminus\sN_u$.

If $u$ is cylindrical, we choose coordinates with $e_3\in\Sp(u)$, and write $z:=x_1+ix_2$ and $t:=x_3$.

\begin{lemma}\label{lem:positive-spine}
Let $u$ be cylindrical. Then $\Sp(u)=Z_u$ is the $t$-axis. Moreover, $\alpha\in\tfrac12\Z$, $\alpha\ge\tfrac32$, and $F=\re(cz^\alpha)$ for some $c\in\C\setminus\{0\}$.
\end{lemma}
\begin{proof}
Since $\alpha>1$, we have $0\in Z_u$, and hence $\R e_3\subset\Sp(u)\subset Z_u$. By Lemma~\ref{lem:punctures}, $Z_u$ is a finite union of rays. Since $Z_u$ is invariant under translations along the $t$-axis, we conclude $\Sp(u)=Z_u=\R e_3$.

By translation invariance and \eqref{eq:ray-order}, we have
\[
 \alpha=\ord_0u=\ord_{e_3}u=n_{e_3}\in\tfrac12\Z,\qquad \alpha\ge\tfrac32.
\]
Since $F$ is harmonic, homogeneous of degree $\alpha$ and depends only on $z$, we have $F=\re(cz^\alpha)$ for some $c\ne0$.
\end{proof}

\subsection{Classification below degree two and lower modes}\label{sec:cone-spectra}

By Proposition~\ref{prop:low-frequency-models} below, the following two models are the only homogeneous models of degree $\alpha\in(1,2)$.

\begin{definition}\label{def:models}
The \emph{nondegenerate model} and the \emph{first Taubes--Wu tetrahedral model} are
\[
 \vnd:=d\re(z^{3/2}),\qquad
 \vTW:=d(r^{\atet}\fTW),
\]
where $z:=x_1+ix_2$, and $\fTW$ is the first tetrahedral eigensection of Taubes and Wu \cite{TaubesWuModels}, with eigenvalue $\atet(\atet+1)$.
\end{definition}

We recall the construction of $\fTW$. Let $\Ptet\subset S^2$ be the vertices of a regular tetrahedron. The great-circle arcs joining these vertices divide $S^2$ into four congruent triangles. We take a positive first Dirichlet eigenfunction on one triangle and extend it to the other three by odd reflection across the arcs. Since three arcs meet at each vertex, the resulting section $\fTW$ has holonomy $-1$ around each point of $\Ptet$. By construction, $\atet(\atet+1)$ is the first Dirichlet eigenvalue of each triangle.

\begin{figure}[htbp]
\centering
\begin{tikzpicture}[scale=0.94,line cap=round,line join=round,
 link/.style={very thick,MidnightBlue},
 puncture/.style={circle,fill=black,inner sep=1.7pt}]
\foreach \shift in {0,5.2}{
 \begin{scope}[xshift=\shift cm]
 \fill[gray!5] (0,0) circle (1.25);
 \draw[gray!50] (0,0) circle (1.25);
 \draw[gray!35,dashed] (-1.25,0) arc[start angle=180,end angle=360,x radius=1.25,y radius=.26];
 \end{scope}
}
\begin{scope}
 \draw[link] (0,1.25) .. controls (-1.15,.86) and (-1.15,-.86) .. (0,-1.25);
 \draw[link] (0,1.25) .. controls (.20,.85) and (.20,-.85) .. (0,-1.25);
 \draw[link] (0,1.25) .. controls (1.15,.86) and (1.15,-.86) .. (0,-1.25);
 \node[puncture] at (0,1.25) {};
 \node[puncture] at (0,-1.25) {};
 \node[align=center,anchor=north] at (0,-1.5) {Nondegenerate model};
\end{scope}
\begin{scope}[xshift=5.2cm]
 \coordinate (a) at (0,1.06);
 \coordinate (b) at (-1,-.58);
 \coordinate (c) at (1,-.58);
 \coordinate (d) at (0,-.02);
 \draw[link] (a) .. controls (-.65,.72) and (-.98,.10) .. (b);
 \draw[link] (b) .. controls (-.44,-.94) and (.44,-.94) .. (c);
 \draw[link] (c) .. controls (.98,.10) and (.65,.72) .. (a);
 \draw[link] (a)--(d)--(b);
 \draw[link] (d)--(c);
 \foreach \point in {a,b,c,d}{\node[puncture] at (\point) {};}
 \node[align=center,anchor=north] at (0,-1.5) {Tetrahedral model};
\end{scope}
\end{tikzpicture}
\caption{The nodal sets (blue) and the punctures (black) of the two eigensections on $S^2$.}
\label{fig:spherical-links}
\end{figure}
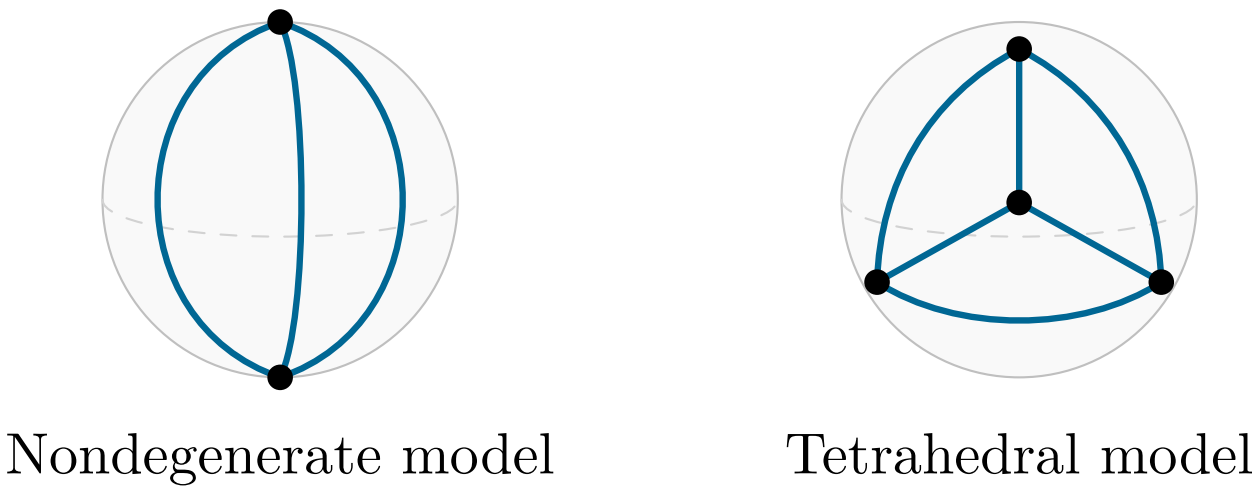

The nodal sets of the two eigensections are illustrated in Figure~\ref{fig:spherical-links}. They divide $S^2$ into three and four nodal domains, respectively. In both cases, any two nodal domains have a common boundary arc.

For homogeneous $\Z/2$ harmonic one-forms $v,w$ on $\R^3$, we write $v\sim w$ if, after a rotation of $\R^3$, we have $v=Cw$ for some $C\ne0$.

For a finite set $P\subset S^2$ of even cardinality, let $\cI_P$ be the flat real line bundle over $S^2\setminus P$ with holonomy $-1$ around each point of $P$. We consider the Friedrichs extension of $-\Delta_{S^2}$ on sections of $\cI_P$. By \cite[Proposition~1.1]{TaubesWu}, its spectrum is discrete. Put
\[
 \cB_P:=\{\beta\ge0:\beta(\beta+1)\text{ is an eigenvalue of }\cI_P\}.
\]
For an eigensection $\psi$ with eigenvalue $\beta(\beta+1)$, the section $r^\beta\psi$ is harmonic and homogeneous of degree $\beta$.

Let $u$ be a homogeneous harmonic map of degree $\alpha$. We take $P:=D_u\cap S^2\subset P_u$, so that $\cI_u|_{S^2\setminus P}\cong\cI_P$. Let $E_<(u)$ be the direct sum of the eigenspaces of $\cI_P$ with eigenvalue less than $\alpha(\alpha+1)$, and put $m(u):=\dim E_<(u)$. We call the elements of $E_<(u)$ \emph{lower modes}.

For $b\in\R^3$, we call $\psi_b:=\partial_bF|_{S^2}$ a \emph{translation mode}, and put
\[
 \Vtr(u):=\{\psi_b:b\in\R^3\}.
\]

\begin{lemma}\label{lem:angular-spectrum}
\begin{enumerate}
\item For any $b \in \R^3$, either $\psi_b = 0$ or $\psi_b$ is an eigensection of eigenvalue $\alpha(\alpha - 1)$. In particular $\Vtr(u) \subset E_<(u)$.
\item $\dim \Vtr(u) = 3 - \dim\Sp(u)$.
\end{enumerate}
\end{lemma}
\begin{proof}
Since $F$ is harmonic and homogeneous of degree $\alpha$, $\partial_bF=r^{\alpha-1}\psi_b$ is harmonic and homogeneous of degree $\alpha-1$. Since $\partial_bF=v_u(b)$ has finite energy on $\{1<|x|<2\}$, by homogeneity, $\psi_b$ has finite energy on $S^2$. Hence every nonzero $\psi_b$ is an eigensection with eigenvalue $\alpha(\alpha-1)$. By Lemma~\ref{lem:spine-criterion}, the kernel of the linear map $b\mapsto\psi_b$ is $\Sp(u)$, which proves \textup{(ii)}.
\end{proof}

Let $n_\Omega$ be the number of nodal domains of $f$. Let $E_f$ be the span of the sections that equal $f$ on one nodal domain and vanish elsewhere. Then $\dim E_f=n_\Omega$, and every nonzero $w\in E_f$ has Rayleigh quotient $\alpha(\alpha+1)$. If $w\in E_f$ is $L^2$-orthogonal to $E_<(u)$, then, by the min--max principle, $w$ is an eigensection with eigenvalue $\alpha(\alpha+1)$. Fix a nodal domain $U$, and let $c\in\R$ with $w=cf$ on $U$. By unique continuation, we have $w=cf$ on $S^2\setminus P_u$. Hence the kernel of the orthogonal projection $E_f\to E_<(u)$ is spanned by $f$, and we conclude (cf.\ \cite[Lemma~3.9]{TaubesWu})
\begin{equation}\label{eq:nodal-lower-modes}
 m(u)\ge n_\Omega-1.
\end{equation}

Let $n_c$ be the number of components of $\sN_u$. In the graph $\sN_u$, each $q\in P_u$ has valence $2n_q$, and every other point has valence $2$. By Euler's formula, we have
\[
 \sum_{q\in P_u}(n_q-1)=n_\Omega-1-n_c.
\]
If $P_u\ne\varnothing$, then $n_c\ge1$. Since $n_q\ge3/2$, we obtain
\begin{equation}\label{eq:puncture-count}
 |P_u|\le2(n_\Omega-2).
\end{equation}

Let $|P|=2$. By \cite[Propositions~5.1 and~5.4]{ChenHe}, if $P$ is antipodal, then the first eigenvalue of $\cI_P$ is $3/4$ with multiplicity two, and all other eigenvalues are greater than $2$. Otherwise, every eigenvalue is simple. Hence, in both cases, the eigenvalues in $(0,2)$ and the first eigenvalue have multiplicity at most two.

Let $|P|=4$, and let $\lambda_1\le\lambda_2\le\cdots$ be the eigenvalues of $\cI_P$. An eigensection $\psi$ of $\cI_P$ is \emph{critical} if $\psi=O(\dist(\cdot,q)^{3/2})$ at each $q\in P$.

By \cite[Proposition~5.17]{ChenHe}, $\fTW$ is a critical eigensection with vanishing order $3/2$ at each point of $\Ptet$. We claim that $\atet(\atet+1)<6$. Let $U$ be one of the four triangles, and let $a\in S^2$ be its center. The midpoint $m$ of each edge is the point of this edge closest to $a$, and $\langle a,m\rangle=1/\sqrt3$. Hence we have
\[
 \{x\in S^2:\langle a,x\rangle>1/\sqrt3\}\subsetneq U.
\]
On this disc, $3\langle a,x\rangle^2-1$ is a positive Dirichlet eigenfunction of $-\Delta_{S^2}$ with eigenvalue $6$. Hence the first Dirichlet eigenvalue of the disc is $6$. By strict domain monotonicity, the first Dirichlet eigenvalue $\atet(\atet+1)$ of $U$ is less than $6$.

We use the following classification results of Chen.

\begin{theorem}[{\cite[Theorems~A and~B]{FourPointSpectrum}}]\label{thm:chen}
Let $|P|=4$.
\begin{enumerate}
\item Let $\psi$ be a critical eigensection of $\cI_P$ with eigenvalue $\lambda\le6$. Then, after a rotation, we have
\[
 P=\Ptet,\qquad \psi=c\fTW,\qquad
 \lambda=\atet(\atet+1)\in(15/4,6)
\]
for some $c\ne0$. Moreover, $\psi$ has vanishing order $3/2$ at each $q\in P$.
\item If $\lambda_1=\lambda_2=\lambda_3$, then $\lambda_1<2$ and, after a rotation, $P=\Ptet$.
\end{enumerate}
\end{theorem}

In particular, we have $\atet\in(3/2,2)$. The section $\fTW$ is nonzero in the open triangles, and $d\fTW\ne0$ on the open arcs by the Hopf lemma. Hence the zero locus of $\vTW$ consists of the four rays through $\Ptet$.

\begin{proposition}\label{prop:low-frequency-models}
Let $u$ be a homogeneous harmonic map of degree $\alpha\in(1,2)$. Then either
\begin{enumerate}
\item $\alpha=3/2$ and $v_u\sim \vnd$, or
\item $\alpha=\atet$ and $v_u\sim \vTW$.
\end{enumerate}
\end{proposition}
\begin{proof}
For cylindrical $u$, \textup{(i)} follows from Lemma~\ref{lem:positive-spine}.

Let $\Sp(u)=\{0\}$. For each nodal domain $U$ of $f$, we have $|f|\mathbf1_U\in H^1(S^2)$, and every nonzero linear combination of these functions has Rayleigh quotient $\alpha(\alpha+1)<6$. The eigenvalues of the Laplacian of $S^2$ below $6$ are $0,2,2,2$, so $n_\Omega\le4$. By \eqref{eq:puncture-count}, we have $|P_u|\le4$.

By Lemma~\ref{lem:angular-spectrum}, $\Vtr(u)$ is a three-dimensional space of eigensections with eigenvalue $\alpha(\alpha-1)\in(0,2)$. Since $P\subset P_u$ and $|P|$ is even, we have $|P|\in\{0,2,4\}$. If $P=\varnothing$, then none of the eigenvalues $0,2,6,\dots$ of $-\Delta_{S^2}$ lies in $(0,2)$. If $|P|=2$, then every eigenvalue in $(0,2)$ has multiplicity at most two. Both cases contradict $\dim \Vtr(u)=3$. Hence $P=P_u$ consists of four points. By Proposition~\ref{prop:puncture-expansion}, $f$ is a critical eigensection of $\cI_P$ with eigenvalue $\alpha(\alpha+1)<6$. Then \textup{(ii)} follows from Theorem~\ref{thm:chen}\textup{(i)}.
\end{proof}

\begin{lemma}\label{lem:distinct-branches}
Let $u$ be a homogeneous harmonic map with $v_u\sim \vnd$ or $v_u\sim \vTW$. Then $u$ maps the cones over different nodal domains of $f$ into different open branches of $\Sigma_N$.
\end{lemma}
\begin{proof}
By Figure~\ref{fig:spherical-links}, any two nodal domains of $f$ have a common boundary arc. If $u$ maps the cones over both of them into the same branch, then $d_T(u,o)$ is harmonic and nonnegative near an interior point of this arc, and vanishes at this point. This contradicts the maximum principle.
\end{proof}

\begin{lemma}\label{lem:four-modes}
Let $u$ be a homogeneous harmonic map of degree $\alpha$ with $v_u\not\sim \vnd$ and $v_u\not\sim \vTW$. Then there exist four homogeneous harmonic sections $h_i = r^{\beta_i}\psi_i$ of $\cI_u$, $1 \leq i \leq 4$, where the $\psi_i$ are eigensections, satisfying
\begin{equation*}
 \fint_{B_1}h_ih_j = \delta_{ij}, \qquad
 \beta_1, \beta_2, \beta_3 \leq \alpha-1, \quad \beta_4 < \alpha.
\end{equation*}
\end{lemma}
\begin{proof}
After rescaling, it suffices to find $h_1,\dots,h_4$ that are orthogonal on $B_1$.

Suppose that $u$ is cylindrical. By Lemma~\ref{lem:positive-spine} and $v_u\not\sim \vnd$, we may assume that $F=\re(cz^\alpha)$ with $\alpha\in\tfrac12\Z$ and $\alpha\ge2$. If $\alpha\in\Z$, then $\cI_u$ is trivial, and we take
\[
 h_1=1,\qquad h_2=x_1,\qquad h_3=x_2,\qquad h_4=x_3.
\]
If $\alpha\in\tfrac12+\Z$, then $\cI_u$ has holonomy $-1$ around the $t$-axis, and we take
\[
 h_1=\re z^{1/2},\qquad h_2=\im z^{1/2},\qquad
 h_3=\re z^{\alpha-1},\qquad h_4=\im z^{\alpha-1}.
\]

We now assume $\Sp(u)=\{0\}$. By Lemma~\ref{lem:angular-spectrum}, we have $\dim \Vtr(u)=3$, and $\Vtr(u)$ consists of eigensections with eigenvalue $\alpha(\alpha-1)$. Let $\psi_1,\psi_2,\psi_3$ be an orthogonal basis of $\Vtr(u)$. Then we have
\[
 \beta_1=\beta_2=\beta_3=\alpha-1.
\]

We claim that $m(u)=\dim E_<(u)\ge4$. Then there is an eigensection $\psi_4\in E_<(u)$ orthogonal to $\Vtr(u)$, with eigenvalue $\beta_4(\beta_4+1)$ and $\beta_4<\alpha$. Since $\psi_1,\dots,\psi_4$ are orthogonal on $S^2$, the sections $h_i=r^{\beta_i}\psi_i$ are orthogonal on $B_1$.

To prove the claim, suppose that $m(u)=3$. Then we have $E_<(u)=\Vtr(u)$. By Proposition~\ref{prop:low-frequency-models}, we have $\alpha\ge2$. Hence the first three eigenvalues satisfy
\begin{equation}\label{eq:triple-eigenvalue}
 \lambda_1=\lambda_2=\lambda_3=\alpha(\alpha-1)\ge2.
\end{equation}
By \eqref{eq:nodal-lower-modes}, the number $n_\Omega$ of nodal domains satisfies $n_\Omega\le m(u)+1=4$. Then by \eqref{eq:puncture-count}, we conclude $|P|\le|P_u|\le4$. If $P=\varnothing$, then $\lambda_1=0$. If $|P|=2$, then $\lambda_1$ has multiplicity at most two. If $|P|=4$, then $\lambda_1<2$ by Theorem~\ref{thm:chen}\textup{(ii)}. Each case contradicts \eqref{eq:triple-eigenvalue}.
\end{proof}

\subsection{Uniqueness of tangent maps}\label{sec:tangent-uniqueness}

Let $g$ be a metric, and let $\mathsf e$ be a $g$-orthonormal frame at a point $p$, viewed as a linear isometry from $\R^3$. For $r>0$, the \emph{normal rescaling} of $g$ at $p$ is
\[
 g_{p,r}:=r^{-2}\bigl(\exp_p^g(r\,\mathsf e\,\cdot)\bigr)^*g.
\]
Then $g_{p,r}\to \geuc$ smoothly on compact subsets of $\R^3$ as $r\downarrow0$, locally uniformly in $g$ and $p$.

Let $g\in\Mmet$ and $p\in M$, and let $\widetilde p\in\tM$ be a lift of $p$. Identify a neighborhood of $p$ with its lift near $\widetilde p$. After shrinking this neighborhood, $u_g$ takes values in a finite star with vertex $o:=u_g(\widetilde p)$. We embed this star isometrically into $\Sigma_N$ with $o=0$. In the normal coordinates at $p$ given by a $g$-orthonormal frame, the \emph{rescaling} of $u_g$ is
\begin{equation}\label{eq:round-normalization}
 u_{g,p,r}(x):=A_{u_g}(p,r)^{-1}u_g(\exp_p^g(rx)),
\end{equation}
where $A_{u_g}(p,r)^{-1}$ acts by dilation on $\Sigma_N\subset\R^N$.

Let $p\in S_g$, and put $\alpha:=\ord_pu_g$. Since $S_g\subset Z_g$, \eqref{eq:order-gap} gives $\alpha>1$. For $r$ and $tr$ sufficiently small, we have
\begin{equation}\label{eq:rescaled-frequency}
 A_{u_{g,p,r}}(0,1)=1,\qquad N_{u_{g,p,r}}(0,t)=N_{u_g}(p,tr).
\end{equation}

We need the following compactness result for normalized harmonic maps.

\begin{lemma}\label{lem:normalized-compactness}
Let $g_j\to g$ be metrics that converge smoothly near $\overline B_1$ and for which $x$ are normal coordinates at $0$, and let $u_j\colon(B_1,g_j)\to\Sigma_N$ be harmonic maps with
\[
 u_j(0)=o,\qquad A_{u_j}(0,1)=1,\qquad N_{u_j}(0,1)\le\Lambda<\infty.
\]
Then, after passing to a subsequence, $u_j$ converges locally uniformly on $B_1$ to a nonconstant harmonic map $u\colon(B_1,g)\to\Sigma_N$.
\end{lemma}
The proof will be given in Appendix~\ref{app:local-compactness}.

\begin{lemma}\label{lem:subsequential-tangent}
Let $p\in S_g$. Then there exists a sequence $r_j\to0$ such that $u_{g,p,r_j}$ converges locally uniformly to a homogeneous harmonic map $u_0\colon\R^3\to\Sigma_N$ of degree $\alpha$ with $A_{u_0}(0,1)=1$.
\end{lemma}
\begin{proof}
Let $r_j\to0$ be any sequence, and let $R>0$. By \eqref{eq:scaling-ratio}, we have $A_{u_{g,p,r_j}}(0,R)=A_{u_g}(p,Rr_j)/A_{u_g}(p,r_j)\to R^\alpha$ as $j\to\infty$. By \eqref{eq:rescaled-frequency}, we have $N_{u_{g,p,r_j}}(0,R)=N_{u_g}(p,Rr_j)\to\alpha$. Hence, using Lemma~\ref{lem:normalized-compactness}, after passing to a subsequence, we obtain a harmonic map $u_0\colon\R^3\to\Sigma_N$ with $u_{g,p,r_j}\to u_0$ locally uniformly. Moreover, we have $A_{u_0}(0,1)=1$ and $N_{u_0}(0,R)=\alpha$ for every $R>0$. Since $N_{u_0}(0,\cdot)$ is constant, $u_0$ is homogeneous of degree $\alpha$.
\end{proof}

We call such a limit $u_0$ a \emph{tangent map} of $u_g$ at $p$. For a homogeneous harmonic map $u_0$, we simply write $Z_0:=Z_{u_0}$, $P_0:=P_{u_0}$, $\cI_0:=\cI_{u_0}$ and $v_0:=v_{u_0}$.

\begin{theorem}[{\cite[Theorem~1.3]{SpinorTangentUniqueness}}]\label{thm:tangent-unique}
Let $p\in S_g$. As $r\downarrow0$, the rescalings $u_{g,p,r}$ converge locally uniformly to a homogeneous harmonic map $u_0\colon\R^3\to\Sigma_N$ of degree $\ord_pu_g$ with
\[
 \int_{S^2}d_T(u_0(\omega),o)^2\dd\omega=1.
\]
\end{theorem}

\subsection{Smooth arcs and four-valent vertices}\label{sec:graph-criterion}

We describe $D_g$ near points $p\in D_g$ with $\ord_pu_g<2$. If the tangent cone of $v_g$ at $p$ is the tetrahedral model, we show that exactly one smooth arc of $D_g$ approaches $p$ along each of its four rays. The uniqueness of the tangent cone does not exclude several arcs along the same ray, so we also rescale $D_g$ at points $x$ near $p$, at scales much smaller than $d_g(p,x)$.

We say that $D_g$ is \emph{$k$-valent} at $p\in D_g$ if $p$ has a neighborhood in $D_g$ homeomorphic to $\Sigma_k$, with $p$ corresponding to $o$.

If $\ord_pu_g=3/2$, we have the following local description.

\begin{lemma}[{\cite[Theorem~1]{LiPariseZhang}}]\label{lem:tripod-dirac}
Let $p \in D_g$ with $\ord_pu_g = 3/2$. Then $D_g$ is a smooth embedded curve near $p$.
\end{lemma}

Let $g_j\to g$ smoothly on $\Omega$, and let $u_j\colon(\Omega,g_j)\to\Sigma_N$ be harmonic maps that converge locally uniformly to a nonconstant harmonic map $u\colon(\Omega,g)\to\Sigma_N$.

\begin{lemma}\label{lem:equal-order}
Let $x_j\to x$ in $\Omega$ and $\rho_j\downarrow0$. Suppose that
\[
 u_j(x_j)=o,\qquad \ord_{x_j}u_j=\ord_xu=\alpha>1.
\]
Then, after passing to a subsequence, the rescaling maps
\[
 w_j(y):=A_{u_j}(x_j,\rho_j)^{-1}u_j\bigl(\exp_{x_j}^{g_j}(\rho_jy)\bigr)
\]
converge locally uniformly on $B_1$ to a homogeneous harmonic map of degree $\alpha$.
\end{lemma}
\begin{proof}
By almost monotonicity, for $0<t\le1$ and small $r>0$, we have
\[
 \alpha\le\liminf_{j\to\infty}N_{u_j}(x_j,t\rho_j)
 \le\limsup_{j\to\infty}N_{u_j}(x_j,t\rho_j)
 \le e^{Cr^2}\lim_{j\to\infty}N_{u_j}(x_j,r)=e^{Cr^2}N_u(x,r).
\]
Letting $r\downarrow0$, we obtain $N_{w_j}(0,t)=N_{u_j}(x_j,t\rho_j)\to\alpha$ for $0<t\le1$. Since $w_j(0)=o$, $A_{w_j}(0,1)=1$ and $N_{w_j}(0,1)$ is bounded, using Lemma~\ref{lem:normalized-compactness}, after passing to a subsequence, we obtain a nonconstant harmonic map $w$ on $B_1$ such that $w_j\to w$ locally uniformly. Moreover, by Proposition~\ref{prop:compactness}\textup{(i)}, we have $N_w(0,t)=\lim_{j\to\infty}N_{w_j}(0,t)=\alpha$ for $0<t<1$. Since $N_w(0,\cdot)$ is constant, $w$ is homogeneous of degree $\alpha$.
\end{proof}

Now we consider the convergence of the discontinuity loci $D_{u_j}$ to $D_u$.

\begin{lemma}\label{lem:locus-convergence}
Let $u_j\to u$ be as above.
\begin{enumerate}
\item If $y\in D_u$, then every neighborhood of $y$ meets $D_{u_j}$ for large $j$.
\item If $Z_u=D_u$, then $D_{u_j}\to D_u$ locally in the Hausdorff sense in $\Omega$.
\end{enumerate}
\end{lemma}
\begin{proof}
\textup{(i)} Let $B$ be a ball centered at $y$. Since $\cI_u$ does not extend over $B$, it has holonomy $-1$ along a loop $c\subset B\setminus Z_u$. By Proposition~\ref{prop:compactness}\textup{(ii)} and \eqref{eq:bundle-identification}, $\cI_{u_j}$ has holonomy $-1$ along $c$ for large $j$. Hence $\cI_{u_j}$ does not extend over $B$, and $B\cap D_{u_j}\ne\varnothing$.

\textup{(ii)} If $y_j\in D_{u_j}$ and $y_j\to y\in\Omega$, then Proposition~\ref{prop:compactness}\textup{(i)} gives $y\in Z_u=D_u$. With \textup{(i)}, this proves \textup{(ii)}.
\end{proof}

Let $p\in D_g$, let $u_0$ be the tangent map of $u_g$ at $p$, and identify a neighborhood of $p$ with a ball in $\R^3$ by orthonormal normal coordinates $x$ at $p$, so that $p=0$ and $d_g(p,x)=|x|$. In Lemmas~\ref{lem:tet-confinement}--\ref{lem:tet-short-paths}, we assume that $v_0\sim \vTW$. Then $P_0$ is the vertex set of a regular tetrahedron, $n_q=3/2$ for $q\in P_0$, and $\cI_0$ has holonomy $-1$ around each ray $\R_+q$. Fix pairwise disjoint open cones $C_q$ about these rays.

\begin{lemma}\label{lem:tet-confinement}
\begin{enumerate}
\item For every $x\in D_g\setminus\{0\}$ sufficiently close to $0$, we have $\ord_xu_g=3/2$. Moreover, $\dist(x/|x|,P_0)\to0$ as $x\to0$ in $D_g\setminus\{0\}$.
\item For every sufficiently small $r>0$ and every $q\in P_0$, we have $D_g\cap C_q\cap\partial B_r\ne\varnothing$.
\end{enumerate}
\end{lemma}
\begin{proof}
\textup{(i)} Let $x_j\to0$ in $D_g\setminus\{0\}$, and put $r_j:=|x_j|$. After passing to a subsequence, $x_j/r_j\to q\in S^2$. Since $u_{g,p,r_j}\to u_0$, by Proposition~\ref{prop:compactness}, we have
\[
 q\in Z_0\cap S^2=P_0,\qquad \limsup_{j\to\infty}\ord_{x_j}u_g\le\ord_qu_0=\tfrac32.
\]
By Proposition~\ref{prop:low-frequency-models}, we have $\ord_{x_j}u_g=3/2$ for large $j$, which proves \textup{(i)}.

\textup{(ii)} Let $K$ be a closed spherical cap centered at $q$ and contained in $S^2 \cap C_q$. Recall that the holonomy of $\cI_0$ along $\partial K$ is $-1$. Smooth tensor convergence off the rays preserves this holonomy for $\cI_{u_g}$ around $r\,\partial K$, for small $r$. If $rK\cap D_g=\varnothing$, then $\cI_{u_g}$ would extend over $rK$, and this holonomy would be trivial.
\end{proof}

By Lemmas~\ref{lem:tripod-dirac} and~\ref{lem:tet-confinement}\textup{(i)}, $D_g\cap B_R\setminus\{0\}$ is a smooth embedded one-manifold for small $R$. It remains to show that exactly one arc of $D_g$ approaches $0$ along each ray. We first show that nearby points of $D_g$ are joined by short paths.

\begin{lemma}\label{lem:tet-short-paths}
There are $\eta\in(0,1/10)$ and $R>0$ such that any $x,y\in D_g\cap B_R\setminus\{0\}$ with $d:=|x-y|\le\eta|x|$ are joined by a path in $D_g\cap B_{2d}(x)$.
\end{lemma}
\begin{proof}
We first show that there are $\eta_0\in(0,1/10)$ and $R_0>0$ such that
\begin{equation}\label{eq:midpoint}
 \dist\Bigl(\frac{a+b}2,D_g\Bigr)\le\frac{|a-b|}{10}
\end{equation}
for $a,b\in D_g\cap B_{R_0}\setminus\{0\}$ with $|a-b|\le\eta_0|a|$.

Otherwise, there are $x_j,y_j\in D_g\setminus\{0\}$ with $x_j\to0$ and $0<|x_j-y_j|\le|x_j|/j$ for which \eqref{eq:midpoint} fails. Put
\[
 r_j:=|x_j|,\qquad \rho_j:=2|x_j-y_j|,\qquad
 E_j:=\frac{D_g-x_j}{\rho_j},\qquad e_j:=\frac{y_j-x_j}{\rho_j}.
\]
Then $\rho_j/r_j\to0$, $e_j\in E_j$ and $|e_j|=1/2$, and we have
\begin{equation}\label{eq:midpoint-failure}
 \dist\Bigl(\frac{e_j}2,E_j\Bigr)>\frac1{20}.
\end{equation}
We claim that, after passing to a subsequence, $E_j$ converges to a line $\ell$ through $0$ locally in the Hausdorff sense in $B_1$. Then we may assume that $e_j\to e\in\ell$. Since $e/2\in\ell$, we have $\dist(e_j/2,E_j)\to0$, which contradicts \eqref{eq:midpoint-failure}.

To prove the claim, we rescale at $p$ by $r_j$. Then $u_{g,p,r_j}\to u_0$, and by Lemma~\ref{lem:tet-confinement}\textup{(i)}, after passing to a subsequence, we have
\[
 q_j:=\frac{x_j}{r_j}\longrightarrow q\in P_0,\qquad
 \ord_{q_j}u_{g,p,r_j}=\ord_{x_j}u_g=\tfrac32=\ord_qu_0.
\]
Since $\rho_j/r_j\to0$, we may apply Lemma~\ref{lem:equal-order} to the maps $u_{g,p,r_j}$ at $q_j$ with scales $\rho_j/r_j$. After passing to a subsequence, $w_j:=u_{g,x_j,\rho_j}$ converges locally uniformly on $B_1$ to a homogeneous harmonic map $w$ of degree $3/2$. By Proposition~\ref{prop:low-frequency-models}, $Z_w=D_w$ is a line $\ell$ through $0$, and by Lemma~\ref{lem:locus-convergence}, $D_{w_j}\to\ell$ locally in the Hausdorff sense in $B_1$.

We take the frames at $x_j$ converging to the coordinate frame at $p$. Then, in the coordinates at $p$, we could write
\[
 \exp_{x_j}^g(\rho_jz)=x_j+\rho_jz+o(\rho_j),
\]
where $o(\rho_j)$ is uniform in $|z|\le1$. Hence $E_j$ has the same limit $\ell$ as $D_{w_j}$, which proves the claim.

After decreasing $R_0$, we may assume that $D_g\cap B_{R_0}\setminus\{0\}$ is a smooth one-manifold. Put $\eta:=\eta_0/2$ and $R:=R_0/2$, and let $x,y\in D_g\cap B_R\setminus\{0\}$ with $d:=|x-y|\le\eta|x|$. Since $\eta<1/20$, for $a\in B_{2d}(x)$, we have $|x|/2\le|a|<R_0$. Hence $D_g\cap B_{2d}(x)$ is a smooth one-manifold, and \eqref{eq:midpoint} holds for $a,b\in D_g\cap B_{2d}(x)$ with $|a-b|\le d$.

We now join $x$ and $y$ by chains of points of $D_g$. For $k\ge0$, we construct a finite sequence $\cC_k$ of points of $D_g$ from $x$ to $y$ such that consecutive points of $\cC_k$ have distance at most $(3/5)^kd$, and every point $c$ of $\cC_k$ satisfies
\begin{equation}\label{eq:chain-radius}
 |c-x|\le d+\frac d{10}\sum_{i<k}\Bigl(\frac35\Bigr)^i.
\end{equation}
Let $\cC_0:=(x,y)$, and suppose that $\cC_k$ is constructed. Since $\sum_{i\ge0}(3/5)^i=5/2$, by \eqref{eq:chain-radius}, the points of $\cC_k$ lie in $\overline B_{5d/4}(x)$. Hence, by \eqref{eq:midpoint}, for consecutive points $a,b$ of $\cC_k$, there is $c\in D_g$ with $|c-\tfrac12(a+b)|\le|a-b|/10$. We insert such a point between every two consecutive points of $\cC_k$, and obtain $\cC_{k+1}$. Since
\[
 \max\{|a-c|,|b-c|\}\le\frac35|a-b|,\qquad
 |c-x|\le\max\{|a-x|,|b-x|\}+\frac{|a-b|}{10},
\]
the sequence $\cC_{k+1}$ has the two properties.

Since $D_g\cap B_{2d}(x)$ is a smooth one-manifold and $D_g\cap\overline B_{3d/2}(x)$ is compact, there is $\delta>0$ such that any two points of $D_g\cap\overline B_{3d/2}(x)$ with distance less than $\delta$ are joined by a path in $D_g\cap B_{2d}(x)$. For $(3/5)^kd<\delta$, consecutive points of $\cC_k$ are joined by such paths, and hence so are $x$ and $y$.
\end{proof}

\begin{proposition}\label{prop:clean-link}
Let $p\in D_g$ with $\alpha:=\ord_pu_g<2$, and let $u_0$ be the tangent map of $u_g$ at $p$. Then we have $\ord_xu_g=3/2$ for every $x\in D_g\setminus\{p\}$ near $p$, and one of the following holds.
\begin{enumerate}
\item $\alpha=3/2$, $v_0\sim \vnd$, and $D_g$ is a smooth embedded arc near $p$.
\item $\alpha=\atet$, $v_0\sim \vTW$, and $D_g$ is four-valent at $p$. For each $q\in P_0$, exactly one smooth arc of $D_g\setminus\{p\}$ ends at $p$ in the direction $q$.
\end{enumerate}
\end{proposition}
\begin{proof}
By Proposition~\ref{prop:low-frequency-models}, either $\alpha=3/2$ and $v_0\sim \vnd$, or $\alpha=\atet$ and $v_0\sim \vTW$.

\textup{(i)} Let $\alpha=3/2$. By Lemma~\ref{lem:tripod-dirac}, $D_g$ is a smooth embedded arc near $p$. By Proposition~\ref{prop:compactness}\textup{(iii)}, we have $\ord_xu_g<\atet$ for $x\in D_g$ near $p$, and hence $\ord_xu_g=3/2$ by Proposition~\ref{prop:low-frequency-models}.

\textup{(ii)} Let $v_0\sim \vTW$. We take $\eta$ and then $R$ small, and fix $q\in P_0$. Put $E:=D_g\cap C_q\cap\{0<|x|<R\}$. By Lemma~\ref{lem:tet-confinement}\textup{(i)}, for $x,y\in E$ with $|x|\le|y|\le(1+\eta/2)|x|$, we have $|x-y|\le\eta|x|$ and $B_{2\eta|x|}(x)\subset C_q$. By Lemma~\ref{lem:tet-short-paths}, $x$ and $y$ are joined by a path in
\begin{equation}\label{eq:annulus-path}
 D_g\cap C_q\cap\{|x|/2<|z|<2|x|\}.
\end{equation}
By Lemma~\ref{lem:tet-confinement}\textup{(ii)}, $E$ meets $\partial B_r$ for every $r<R$. Hence all points of $E$ with $|x|<R/2$ lie in one component $\cA_q$ of $E$, since this component is locally constant in $|x|$.

Since $D_g\cap B_R\setminus\{0\}$ is a smooth one-manifold, $\cA_q$ is a connected smooth one-manifold, and it is not compact. Each of its two ends tends to $0$ or to $\partial B_R$, and at least one end tends to $0$. Suppose that both ends tend to $0$, and let $z\in\cA_q$. For small $r$, both components of $\cA_q\setminus\{z\}$ meet $\partial B_r$, and by \eqref{eq:annulus-path}, these points are joined by a path in $\cA_q\setminus\{z\}$, a contradiction. Hence exactly one end of $\cA_q$ tends to $0$.

Therefore, near $0$, $D_g$ consists of $0$ and the four smooth arcs $\cA_q$, $q\in P_0$, that end at $0$, and $x/|x|\to q$ as $x\to0$ in $\cA_q$. Hence $D_g$ is four-valent at $p$. By Lemma~\ref{lem:tet-confinement}\textup{(i)}, we have $\ord_xu_g=3/2$ on these arcs.
\end{proof}

\begin{lemma}\label{lem:local-to-global-graph}
Suppose that at each $p \in D_g$ the set $D_g$ is $k_p$-valent for some finite $k_p$. Then $D_g$ is a finite embedded graph with valence $k_p$ at $p$.
\end{lemma}
\begin{proof}
For $p\in D_g$, let $\cO_p$ be a neighborhood of $p$ such that $D_g\cap\cO_p$ is homeomorphic to $\Sigma_{k_p}$, with $p$ corresponding to $o$. Every point of $D_g\cap\cO_p\setminus\{p\}$ has valence two. By compactness, finitely many of the sets $\cO_p$ cover $D_g$, so $V:=\{p\in D_g:k_p\ne2\}$ is finite.

For each $p\in V$, we choose a small closed star $K_p\subset D_g$ centered at $p$ with $k_p$ arcs, and let $\partial K_p$ be the set of its $k_p$ outer endpoints. We may assume that $K_p\cap K_q=\varnothing$ for $p\ne q$. We define
\[
 D':=D_g\setminus\bigcup_{p\in V}(K_p\setminus\partial K_p).
\]
Then $D'$ is a compact one-manifold with $\partial D'=\bigcup_{p\in V}\partial K_p$. Since $D_g=D'\cup\bigcup_{p\in V}K_p$ and $D'\cap K_p=\partial K_p$, we conclude $D_g$ is a finite embedded graph with valence $k_p$ at $p$.
\end{proof}

\subsection{Stability of tetrahedral points}\label{sec:tet-persistence}

We call $p\in D_g$ a \emph{tetrahedral point} if the tangent cone of $v_g$ at $p$ is $\vTW$. Recently, Walpuski \cite{WalpuskiSplitting} constructed a smoothing of the model $\vTW$ on $\R^3$ by perturbing the underlying tree. By contrast, if the tree is fixed, then tetrahedral points are stable under small perturbations of the metric.

Let $K$ be a closed tetrahedron with vertices $a_1,\dots,a_4$, and let $F_i$ be the face opposite to $a_i$. We use the following special case of the Knaster--Kuratowski--Mazurkiewicz lemma \cite{KKM}, see also Walpuski \cite{WalpuskiSplitting}, and include a short proof for completeness.

\begin{lemma}\label{lem:four-branches}
Let $A_1,\dots,A_4$ be closed subsets of $K$ with $K=\bigcup_{i=1}^4A_i$ and $A_i\cap F_i=\varnothing$ for every $i$. Then $\bigcap_{i=1}^4A_i\ne\varnothing.$
\end{lemma}
\begin{proof}
Suppose that $\bigcap_{i=1}^4A_i=\varnothing$. Then the open sets $K\setminus A_i$ cover $K$. Let $\{\varphi_i\}_{i=1}^4$ be a partition of unity subordinate to this cover, and define $f\colon K\to K$ by
\[
 f(x):=\sum_{i=1}^4\varphi_i(x)a_i.
\]
If $x\in A_i$, then $\varphi_i(x)=0$ and $f(x)\in F_i$. Since $A_i\cap F_i=\varnothing$, we have $f(x)\ne x$. Since the sets $A_i$ cover $K$, $f$ has no fixed point, which contradicts the Brouwer fixed point theorem.
\end{proof}

\begin{proposition}\label{prop:tet-persistence}
Let $p\in D_g$ be a tetrahedral point. Then there are a ball $B$ about $p$ and a neighborhood $\cU$ of $g$ such that, for every $g'\in\cU$, $D_{g'}\cap B$ contains exactly one tetrahedral point $p(g')$. Moreover, we have $u_{g'}(p(g'))=u_g(p)$, and $p(g')\to p$ as $g'\to g$.
\end{proposition}
\begin{proof}
Put $o:=u_g(p)$, let $u_0$ be the tangent map of $u_g$ at $p$, and write $P_0=\{q_1,\dots,q_4\}$. The four nodal domains of $u_0$ are the spherical triangles with vertices $q_j$, $j\ne i$, for $1\le i\le4$. By Lemma~\ref{lem:distinct-branches}, $u_0$ maps the cones over them into four different open branches $R_1,\dots,R_4$. Put
\[
 \Sigma_4:=\{o\}\cup R_1\cup\dots\cup R_4.
\]
By Theorem~\ref{thm:tangent-unique}, the rescalings $u_{g,p,r}$ converge to $u_0$ as $r\downarrow0$, and we have $u_0(\R^3)\subset\Sigma_4$. Hence, by Corollary~\ref{cor:exact-trapping}, there is a ball $B^+$ about $p$ with $u_g(B^+)\subset\Sigma_4$. By Corollary~\ref{cor:fixed-target}\textup{(i)}, for a ball $B'\Subset B^+$ about $p$, we have $u_{g'}(B')\subset\Sigma_4$ for $g'$ near $g$. By Proposition~\ref{prop:compactness}\textup{(iii)}, we may assume that $\ord_xu_{g'}<2$ for $x\in B'$.

We first prove uniqueness. Suppose that there are $g_j\to g$ and distinct tetrahedral points $p_j,p_j'\in D_{g_j}$ with $p_j,p_j'\to p$. Put $r_j:=2d_{g_j}(p_j,p_j')$. By Lemma~\ref{lem:equal-order}, after passing to a subsequence, the rescalings $u_{g_j,p_j,r_j}$ converge locally uniformly on $B_1$ to a homogeneous harmonic map $w$ of degree $\atet$, and the rescaled points $p_j'$ converge to $y$ with $|y|=1/2$. By Proposition~\ref{prop:compactness}\textup{(iii)}, we have $\ord_yw\ge\atet>3/2$. But $\ord_yw=3/2$ if $y\in Z_w$ by \eqref{eq:ray-order}, and $\ord_yw=1$ otherwise, a contradiction.

For existence, we first construct a tetrahedron whose $i$th face avoids $u_0^{-1}(R_i)$. Since $q_i\cdot q_j=-1/3$ for $j\ne i$, we have
\[
 u_0^{-1}(R_i)\subset\{x:x\cdot q_i<0\}.
\]
Let $K$ be the tetrahedron with vertices $a_i:=-q_i$, which is the reflection through $0$ of the tetrahedron with vertices $q_i$ (cf.\ \cite[Example~4.4]{WalpuskiSplitting}). Then the face $F_i$ of $K$ opposite to $a_i$ satisfies
\[
 F_i\subset\{x:x\cdot q_i=\tfrac13\}.
\]
Hence $u_0$ avoids $R_i$ near $F_i$ (see Figure~\ref{fig:reflected-tetrahedron}).

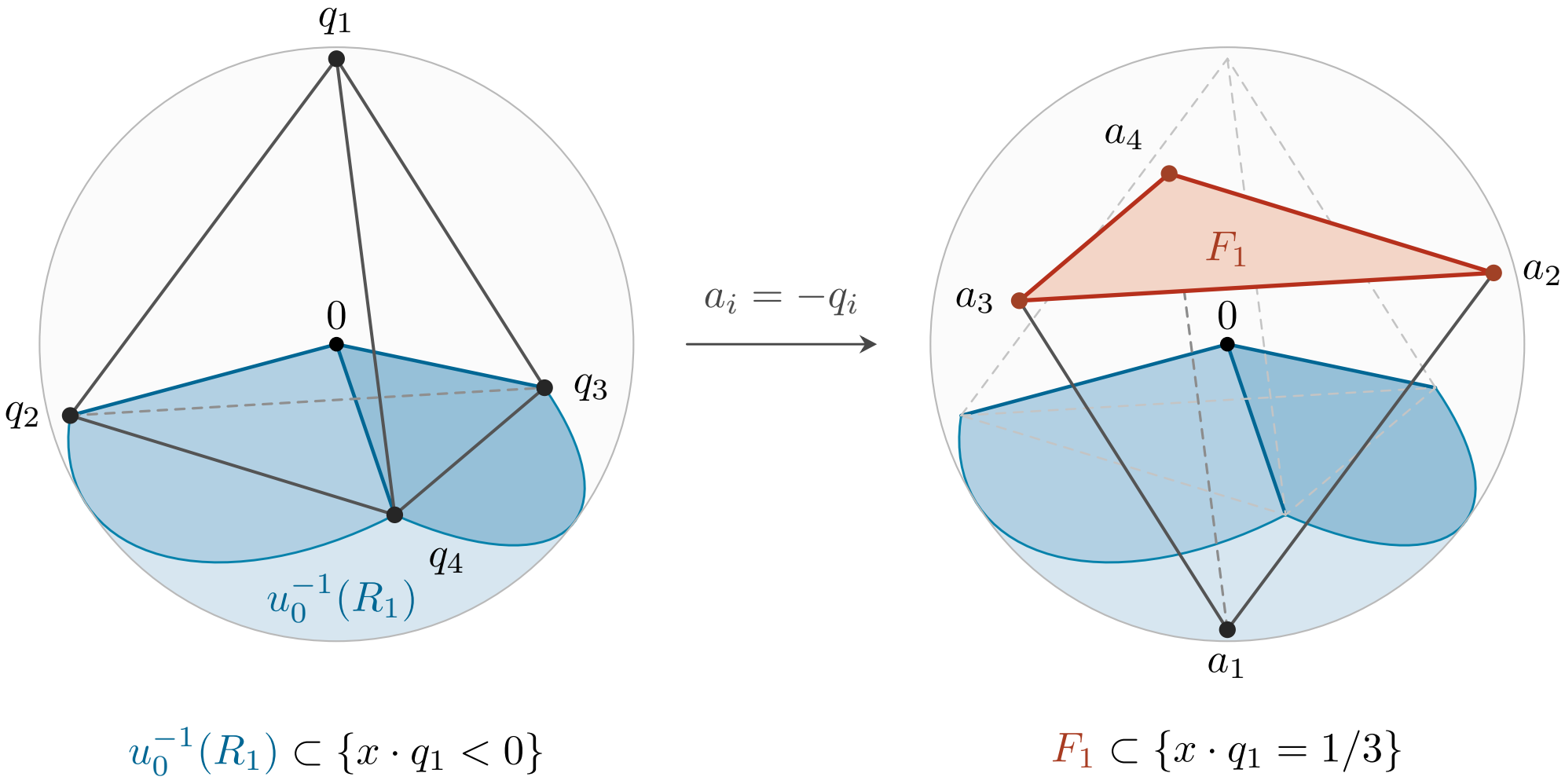
\begin{figure}[htbp]
\centering
\begin{tikzpicture}[x=2.5cm,y=2.5cm,font=\small,line join=round,line cap=round,
  frame/.style={black!67,line width=.75pt},
  back/.style={gray!88,line width=.6pt,dash pattern=on 2.2pt off 2pt},
  cone/.style={MidnightBlue,line width=.85pt},
  face/.style={BrickRed,line width=1pt},
  dot/.style={circle,inner sep=0pt,minimum size=4.0pt,fill=#1},
  originpoint/.style={circle,inner sep=0pt,minimum size=3.5pt,fill=black}]
% Use the same orthographic projection in both panels, at elevation 16 degrees.
% The polar axis is q_1. The other three vertices have height -1/3
% and azimuths 198, 318 and 78 degrees, respectively.
\def\vertices{%
  \coordinate (O) at (0,0);
  \coordinate (q1) at (0,.961262);
  \coordinate (q2) at (-.896665,-.240115);
  \coordinate (q3) at (.700644,-.146531);
  \coordinate (q4) at (.196021,-.574615);
  \foreach \i in {1,...,4} {\coordinate (a\i) at ($(O)!-1!(q\i)$);}
}
% Draw the cone over the spherical triangle q_2 q_3 q_4 inside the unit ball.
% Each great-circle arc subtends arccos(-1/3) on the sphere.
\def\leftarc#1#2{-- plot[domain=#1:#2,samples=37,variable=\t]
   ({-.896665*cos(\t)-.109107*sin(\t)},{-.240115*cos(\t)-.694365*sin(\t)})}
\def\rightarc#1#2{-- plot[domain=#1:#2,samples=37,variable=\t]
   ({.700644*cos(\t)+.455627*sin(\t)},{-.146531*cos(\t)-.661278*sin(\t)})}
\def\bluecone{%
  \fill[MidnightBlue!11] (O)--(q2) \leftarc{0}{27.6048}
    arc[start angle=-147.6880,end angle=-36.7363,radius=1]
    \rightarc{49.5233}{0}--cycle;
  \fill[MidnightBlue!22] (O)--(q2) \leftarc{0}{109.4712}--cycle;
  \fill[MidnightBlue!31] (O)--(q3) \rightarc{0}{109.4712}--cycle;
  \draw[cone] (q2)--(O)--(q3) (O)--(q4);
  \draw[MidnightBlue!75,line width=.55pt] (q2) \leftarc{0}{109.4712} (q3) \rightarc{0}{109.4712};
}
% The original tetrahedron and the cone over the first nodal domain.
\begin{scope}
  \vertices
  \fill[black!1.5] (O) circle (1);
  \bluecone
  \draw[gray!55,thin] (O) circle (1);
  \draw[frame] (q2)--(q1)--(q3);
  \draw[back] (q2)--(q3);
  \draw[frame] (q2)--(q4)--(q3) (q1)--(q4);
  \foreach \i in {1,...,4} {\node[dot=black!85] at (q\i) {};}
  \node[originpoint] at (O) {};
  \node[above=2pt] at (q1) {$q_1$};
  \node[left=3pt] at (q2) {$q_2$};
  \node[right=3pt] at (q3) {$q_3$};
  \node[below right=4.2pt] at (q4) {$q_4$};
  \node[above=-.1pt] at (O) {$0$};
  \node[MidnightBlue] at (.019,-.855) {$u_0^{-1}(R_1)$};
  \node at (0,-1.37) {${\color{MidnightBlue}u_0^{-1}(R_1)}\subset\{x\cdot q_1<0\}$};
\end{scope}
\draw[black!72,-{Stealth[length=4.2pt,width=4.4pt]},line width=.55pt] (1.18,0)--(1.82,0) node[midway,above=3pt] {$a_i=-q_i$};
% Reflect the vertices through the origin, keeping the blue cone fixed.
\begin{scope}[shift={(3,0)}]
  \vertices
  \fill[black!1.5] (O) circle (1);
  \bluecone
  \draw[gray!55,thin] (O) circle (1);
  % The original tetrahedron is shown in light gray.
  \draw[back,black!23,line width=.48pt] (q2)--(q1)--(q3) (q1)--(q4) (q2)--(q3)--(q4)--cycle;
  \draw[back,black!45] (a1)--(a4);
  \draw[frame] (a2)--(a1)--(a3);
  \filldraw[face,fill=BrickRed!16] (a2)--(a3)--(a4)--cycle;
  \node[dot=black!85] at (a1) {};
  \foreach \i in {2,3,4} {\node[dot=BrickRed!85!black] at (a\i) {};}
  \node[originpoint] at (O) {};
  \node[below=2pt] at (a1) {$a_1$};
  \node[right=3pt] at (a2) {$a_2$};
  \node[left=1.8pt] at (a3) {$a_3$};
  \node[above left=2pt] at (a4) {$a_4$};
  \node[above=-.1pt] at (O) {$0$};
  \node[BrickRed!90!black] at (0,.320421) {$F_1$};
  \node at (0,-1.37) {${\color{BrickRed!90!black}F_1}\subset\{x\cdot q_1=1/3\}$};
\end{scope}
\end{tikzpicture}
\caption{The face $F_1$ (red) of the reflected tetrahedron $K$ and the cone $u_0^{-1}(R_1)$ (blue) lie on opposite sides of $q_1^\perp$. The cone is shown inside the unit ball.}
\label{fig:reflected-tetrahedron}
\end{figure}

Let $x$ be the normal coordinates of $g$ at $p$. Applying Corollary~\ref{cor:exact-trapping} to the closed subtree $\Sigma_4\setminus R_i$, we see that $u_g$ avoids $R_i$ near $rF_i$ for small $r>0$. We fix such an $r$ with $rK\subset B'$. By Corollary~\ref{cor:fixed-target}\textup{(i)}, $u_{g'}$ also avoids $R_i$ near $rF_i$ for $g'$ near $g$. Put
\[
 A_i:=\overline{\{x\in rK:u_{g'}(x)\in R_i\}}.
\]
Since $u_{g'}(rK)\subset\Sigma_4$ and $u_{g'}$ is not constant on any open set, we have
\[
 rK=\bigcup_{i=1}^4A_i,\qquad A_i\cap rF_i=\varnothing.
\]
By Lemma~\ref{lem:four-branches}, there is a point $p'\in\bigcap_{i=1}^4A_i$.

We claim that $p'$ is a tetrahedral point. Since every neighborhood of $p'$ meets $u_{g'}^{-1}(R_i)$ for every $i$, we have $u_{g'}(p')=o$ and $p'\in S_{g'}$. Since $\ord_{p'}u_{g'}<2$, by Lemma~\ref{lem:order-two}, we have $p'\in D_{g'}$. Let $w$ be the tangent map of $u_{g'}$ at $p'$. If $w$ avoids $R_i$ for some $i$, then by Corollary~\ref{cor:exact-trapping}, $u_{g'}$ avoids $R_i$ near $p'$, a contradiction. Hence $w$ meets all four open branches. Since $\vnd$ has only three nodal domains, by Proposition~\ref{prop:low-frequency-models}, $p'$ is a tetrahedral point.

By uniqueness, we have $p'=p(g')$, and hence $u_{g'}(p(g'))=o=u_g(p)$. Since $r$ is arbitrarily small, $p(g')\to p$ as $g'\to g$.
\end{proof}

\section{Metric variations and a three-ball inequality}\label{sec:metric-tools}

In this section, we compute the derivative of $u_g$ with respect to the metric $g$, and prove a harmonic approximation result. We also prove a three-ball inequality to control the small-scale behavior of two harmonic maps.

\subsection{Derivative of the harmonic map with respect to the metric}\label{sec:response-section}

First, we explain how to compare harmonic maps with the same limit. Let $g_j\to g$ and $g_j'\to g$ smoothly on $\Omega$, and let
\[
 u_j\colon(\Omega,g_j)\to T,\qquad w_j\colon(\Omega,g_j')\to T
\]
be two sequences of harmonic maps that converge locally uniformly to the same nonconstant harmonic map $u\colon(\Omega,g)\to T$.

\begin{lemma}\label{lem:ordinary-alignment}
For every $x\in\Omega\setminus Z_u$, there are a ball $B$ centered at $x$ and a closed geodesic segment $\gamma\subset T$ with arclength coordinate $\tau$ such that, for large $j$, we have $u(B)\cup u_j(B)\cup w_j(B)\subset\gamma$ and
\[
 \tau\circ u_j\longrightarrow\tau\circ u,\qquad
 \tau\circ w_j\longrightarrow\tau\circ u\quad\text{in }C^\infty(B).
\]
\end{lemma}
\begin{proof}
Since $x\notin Z_u$, $x$ is regular, so $u$ maps a neighborhood of $x$ into a closed geodesic segment. The lemma follows from Corollary~\ref{cor:exact-trapping} and elliptic estimates.
\end{proof}

For every compact $K\subset\Omega\setminus Z_u$ and large $j$, we write $w_j-u_j$ for the section of $\cI_u$ near $K$ given locally by $\tau\circ w_j-\tau\circ u_j$. It is well defined, since two arclength coordinates are related by $\tau'=\pm\tau+c$.

Fix a smooth reference metric $g$, and let $\Sym_g(T^*M)$ be the bundle of $g$-symmetric endomorphisms of $T^*M$. The coefficient matrix $\sigma_{g'}$ of a metric $g'$ relative to $g$ is the positive section of $\Sym_g(T^*M)$ defined by
\[
 \langle\sigma_{g'}\omega_1,\omega_2\rangle_g\dd V_g
 =\langle\omega_1,\omega_2\rangle_{g'}\dd V_{g'}.
\]
Thus $\sigma_g=\Id$, and a scalar coordinate of $u_{g'}$ is a solution of $\Div_g(\sigma_{g'}df)=0$. In dimension three, the map $g'\mapsto\sigma_{g'}$ is a bijection onto the smooth positive sections of $\Sym_g(T^*M)$ \cite{LeeUhlmann}. We write $g(\sigma)$ for its inverse and $u_\sigma:=u_{g(\sigma)}$.

Suppose $\cI = \cI_g$ is nontrivial on $M \setminus Z_g$. Choose a smooth loop $\gamma$ in this complement with holonomy $-1$. For $\sigma$ sufficiently close to $\Id$ let
\[
 v_\sigma := v_{g(\sigma)}, \quad Z_\sigma := Z_{g(\sigma)}, \quad \cI_\sigma := \cI_{g(\sigma)},
 \quad H_\sigma := \{f:f, df \in L^2(M \setminus Z_\sigma)\},
\]
where $f$ ranges over sections of $\cI_\sigma$.

\begin{lemma}\label{lem:global-coercivity}
There exist a neighborhood $\cU$ of $g$ and a constant $C>0$ such that whenever $g(\sigma)\in\cU$, we have $\gamma\cap Z_\sigma=\varnothing$, $\Hol_\gamma(\cI_\sigma)=-1$ and
\[
 \|f\|_{L^2(M,g)}\le C\|df\|_{L^2(M,g)}\qquad(f\in H_\sigma).
\]
\end{lemma}
\begin{proof}
Fix a connected neighborhood $N\Subset M\setminus Z_g$ of $\gamma$. By Proposition~\ref{prop:fixed-action-continuity}\textup{(ii)}, $v_\sigma\otimes v_\sigma$ is close to $v_g\otimes v_g$ on $N$ for $g(\sigma)$ near $g$. Hence, by \eqref{eq:bundle-identification}, we have $\cI_\sigma|_N\cong\cI_g|_N$. In particular, $\gamma\cap Z_\sigma=\varnothing$ and $\Hol_\gamma(\cI_\sigma)=-1$. Since $\cI_g|_N$ has no nonzero parallel section, the estimate follows by a standard contradiction argument.
\end{proof}

We now compute the first variation of $u_\sigma$. Let $\Theta\in C^\infty(M;\Sym_g(T^*M))$. Since $u_{\sigma+t\Theta}$ is harmonic, we have $\Div_g\bigl((\sigma+t\Theta)v_{\sigma+t\Theta}\bigr)=0$. Formally, we write $f:=\frac{d}{dt}\big|_{t=0}u_{\sigma+t\Theta}$. Then we obtain
\begin{equation}\label{eq:first-variation}
 \Div_g(\sigma\,df+\Theta v_\sigma)=0.
\end{equation}
By Lemma~\ref{lem:global-coercivity} and the Lax--Milgram theorem, for $g(\sigma)\in\cU$, there is a unique weak solution $f_{\sigma,\Theta}\in H_\sigma$ such that
\begin{equation}\label{eq:scalar-response}
 \int_M\langle\sigma\,df_{\sigma,\Theta},d\varphi\rangle_g\dd V_g
 =-\int_M\langle\Theta v_\sigma,d\varphi\rangle_g\dd V_g
 \qquad(\varphi\in H_\sigma).
\end{equation}
Moreover, the map $\Theta\mapsto f_{\sigma,\Theta}$ is linear.

Let $\sigma_j\to\sigma$ and $\Theta_j\to\Theta$ smoothly, and let $t_j\to0$ with $t_j\ne0$. By Proposition~\ref{prop:fixed-action-continuity}\textup{(i)}, $u_{\sigma_j}$ and $u_{\sigma_j+t_j\Theta_j}$ converge uniformly to $u_\sigma$. Hence, for every compact $K\subset M\setminus Z_\sigma$ and large $j$, the difference $u_{\sigma_j+t_j\Theta_j}-u_{\sigma_j}$ is a section of $\cI_\sigma$ near $K$. Moreover, we have the following.

\begin{proposition}\label{prop:metric-response}
For $g(\sigma)\in\cU$, we have
\[
 \frac{u_{\sigma_j+t_j\Theta_j}-u_{\sigma_j}}{t_j}\longrightarrow f_{\sigma,\Theta}
 \quad\text{in }C^\infty_{\loc}(M\setminus Z_\sigma),\;\;
 \frac{d_T(u_{\sigma_j},u_{\sigma_j+t_j\Theta_j})}{|t_j|}\longrightarrow|f_{\sigma,\Theta}|
 \quad\text{in }L^2(M).
\]
\end{proposition}
\begin{proof}
Write $u_j:=u_{\sigma_j}$ and $w_j:=u_{\sigma_j+t_j\Theta_j}$. By Proposition~\ref{prop:fixed-action-continuity}\textup{(i)}, we have
\[
 |t_j|^{-1}d_T(u_j,w_j)\le C.
\]
Let $K\subset M\setminus Z_\sigma$ be compact. Since $u_j$ and $w_j$ are harmonic for $g(\sigma_j)$ and $g(\sigma_j+t_j\Theta_j)$, we could write
\[
 \Div_g(\sigma_jv_{u_j})=0,\;\;\;  \Div_g\bigl((\sigma_j+t_j\Theta_j)v_{w_j}\bigr)=0.
\]

Near $K$, we define $f_j:=t_j^{-1}(w_j-u_j)$. Then $df_j=t_j^{-1}(v_{w_j}-v_{u_j})$. Hence we obtain
\[
 \Div_g(\sigma_jdf_j+\Theta_jv_{w_j})=0.
\]
By Lemma~\ref{lem:ordinary-alignment}, $v_{w_j}\to v_\sigma$ smoothly near $K$. Then by elliptic estimates, there exists a bounded solution $f$ of \eqref{eq:first-variation} on $M\setminus Z_\sigma$ such that, after passing to a subsequence, $f_j\to f$ in $C^\infty_{\loc}(M\setminus Z_\sigma)$.

Using Lemma~\ref{lem:capacity}, we have $f\in H_\sigma$, and $f$ is a solution of \eqref{eq:scalar-response}. By uniqueness, we have $f=f_{\sigma,\Theta}$. Therefore, the full sequence converges. The $L^2$ convergence follows directly from dominated convergence.
\end{proof}

In particular, for $\sigma_j=\sigma$ and $\Theta_j=\Theta$, we obtain
\[
 f_{\sigma,\Theta}=\frac{d}{dt}\Big|_{t=0}u_{\sigma+t\Theta}\qquad\text{on }M\setminus Z_\sigma.
\]

\subsection{Runge-type approximation by metric variations}\label{sec:transfer-section}

Put
\[
 H:=H_{\Id}=\{f:f,df\in L^2(M\setminus Z_g)\},\qquad
 f_\Theta:=f_{\Id,\Theta}=\frac{d}{dt}\Big|_{t=0}u_{\Id+t\Theta},
\]
where $f$ ranges over sections of $\cI$. We equip $H$ with the inner product
\[
 \langle f_1,f_2\rangle_H
 :=\int_M\langle df_1,df_2\rangle_g\dd V_g.
\]
Let $B$ be a geodesic ball with $\overline B\cap\gamma=\varnothing$ such that $M\setminus\overline B$ is connected, and put $\Omega_B:=M\setminus(\overline B\cup Z_g)$. In our applications, $B$ is centered at a point of $Z_g$, and sections of $\cI$ over $B$ are defined only on $B\setminus Z_g$. Let
\[
 \cR_B:=\overline{\{f_\Theta:\Theta\in C_c^\infty(\Omega_B;\Sym_g(T^*M))\}}\subset H.
\]

\begin{lemma}\label{lem:exterior-annihilator}
We have $\cR_B^\perp = \{f \in H:f = 0\text{ on }M \setminus \overline{B}\}$.
\end{lemma}
\begin{proof}
Let $f\in H$ and put $v:=v_g$. For $\Theta\in C_c^\infty(\Omega_B;\Sym_g(T^*M))$, by \eqref{eq:scalar-response} with $\sigma=\Id$, we have
\[
 \langle f_\Theta,f\rangle_H=-\int_M\langle\Theta v,df\rangle_g\dd V_g
 =-\frac12\int_M\langle\Theta,v\otimes df+df\otimes v\rangle_g\dd V_g.
\]
Hence $f\in\cR_B^\perp$ if and only if $v\otimes df+df\otimes v=0$ almost everywhere on $\Omega_B$. Since $v\ne0$ on $\Omega_B$, this is equivalent to $df=0$ on $\Omega_B$, that is, $f$ is parallel on $\Omega_B$.

It remains to show that a parallel section $f$ of $\cI$ on $\Omega_B$ vanishes. Since $\cH^1(Z_g)<\infty$, the set $Z_g$ does not disconnect $M\setminus\overline B$, and hence $\Omega_B$ is connected. Recall that $\overline B\cap\gamma=\varnothing$. Hence the loop $\gamma$ lies in $\Omega_B$. Since $\Hol_\gamma(\cI)=-1$, we have $f=0$ along $\gamma$, and we conclude $f=0$ on $\Omega_B$.
\end{proof}

As a consequence, harmonic sections near $\overline B$ can be approximated by the sections $f_\Theta$. Let $V$ be a neighborhood of $\overline B$, and let $h$ be a harmonic section of $\cI$ on $V$.

\begin{corollary}\label{cor:exterior-harmonic-approximation}
There is a sequence $\Theta_j\in C_c^\infty(\Omega_B;\Sym_g(T^*M))$ such that $f_{\Theta_j}\to h$ in $H^1(B)$ and in $C^\infty_{\loc}(B\setminus Z_g)$. If $\cI$ is trivial on $B$, then $f_{\Theta_j}\to h$ in $C^\infty_{\loc}(B)$.
\end{corollary}
\begin{proof}
Let $\eta\in C_c^\infty(V)$ with $\eta=1$ near $\overline B$, and put $k:=\eta h\in H$. For $f\in\cR_B^\perp$, by Lemma~\ref{lem:exterior-annihilator}, we have $f=0$ on $M\setminus\overline B$. Since $h$ is harmonic on $V$, we obtain
\[
 \langle k,f\rangle_H=\int_B\langle dh,df\rangle_g\dd V_g=0.
\]
Since $\cR_B$ is a closed subspace of $H$, we conclude $k\in(\cR_B^\perp)^\perp=\cR_B$. Hence there are $\Theta_j\in C_c^\infty(\Omega_B;\Sym_g(T^*M))$ such that $df_{\Theta_j}\to dk$ in $L^2(M)$. By Lemma~\ref{lem:global-coercivity}, we have $f_{\Theta_j}\to k$ in $L^2(M)$. Since $k=h$ on $B$, we conclude $f_{\Theta_j}\to h$ in $H^1(B)$.

Since $f_{\Theta_j}-h$ is harmonic on $B$ and $f_{\Theta_j}\to h$ in $L^2(B)$, we conclude $f_{\Theta_j}\to h$ in $C^\infty_{\loc}(B\setminus Z_g)$ by elliptic estimates. If $\cI$ is trivial on $B$, the same argument applies on $B$.
\end{proof}

For a section or nonnegative function $f$ on a geodesic ball $B$ with metric $g'$, we denote its averaged $L^2$ norm by
\[
 \|f\|_{\uL^2(B)}:=\Bigl(\fint_B|f|^2\dd V_{g'}\Bigr)^{1/2}.
\]

Let $u_0$ be the tangent map of $u_g$ at $p\in S_g$, and put $\alpha:=\ord_pu_g$. The harmonic sections of $\cI_0$ given by Lemma~\ref{lem:four-modes} have degree less than $\alpha$. If $h$ is such a section of degree $\beta$, then we have
\[
 \frac{\|h\|_{\uL^2(B_{1/2})}}{\|h\|_{\uL^2(B_1)}}=2^{-\beta}>2^{-\alpha},
\]
so $h$ decays more slowly than $u_0$ at $0$. We look for variations $\Theta$ such that $f_\Theta$ has a similar lower bound for the ratio of its norms on $B_{R/2}^g(p)$ and $B_R^g(p)$. Corollary~\ref{cor:exterior-harmonic-approximation} does not apply directly, since $h$ is a section of $\cI_0$ and not of $\cI$.

Let $h_i=r^{\beta_i}\psi_i$, $1\le i\le d$, be homogeneous harmonic sections of $\cI_0$ over $\R^3\setminus Z_0$, where the $\psi_i$ are eigensections. For small $R>0$, we define
\[
 \exp_{p,R}\colon B_4\to M,\qquad \exp_{p,R}(x):=\exp_p^g(Rx).
\]
Then we have $g_{p,R}=R^{-2}\exp_{p,R}^*g$ and $u_{g,p,R}=A_{u_g}(p,R)^{-1}\exp_{p,R}^*u_g$. The zero set and the line bundle of $u_{g,p,R}$ are
\[
 Z_R:=\exp_{p,R}^{-1}(Z_g),\qquad \cI_R:=\exp_{p,R}^*\cI.
\]
By Theorem~\ref{thm:tangent-unique}, we have $u_{g,p,R}\to u_0$ as $R\to0$. Hence, by Proposition~\ref{prop:compactness}\textup{(ii)} and \eqref{eq:bundle-identification}, for every compact set $K\subset B_4\setminus Z_0$ and small $R$, we have $K\cap Z_R=\varnothing$, and there is a flat isometry
\[
 \Phi_R\colon\cI_0|_K\longrightarrow\cI_R|_K.
\]

For $\Theta_1,\dots,\Theta_d\in C^\infty(M;\Sym_g(T^*M))$, we define
\[
 \widehat f_i:=\exp_{p,R}^*f_{\Theta_i},\qquad 1\le i\le d,
\]
which is a section of $\cI_R$ over $B_4\setminus Z_R$. However, $h_i$ is a section of $\cI_0$, which is a different line bundle. For $c=(c_i)\in\R^d$, we will compare the functions $|\sum_ic_i\widehat f_i|$ and $|\sum_ic_ih_i|$ on $B_1$.

\begin{lemma}\label{lem:exterior-approximation}
For every $\varepsilon>0$ and every sufficiently small $R>0$, there exist $\Theta_1,\dots,\Theta_d\in C_c^\infty\bigl(M\setminus(\overline B_{2R}^g(p)\cup Z_g);\Sym_g(T^*M)\bigr)$ such that, for every $c\in\R^d$,
\[
 \Bigl\|\Bigl|\sum_ic_i\widehat f_i\Bigr|-\Bigl|\sum_ic_ih_i\Bigr|\Bigr\|_{L^2(B_1)}\le\varepsilon|c|.
\]
\end{lemma}
\begin{proof}
To apply Corollary~\ref{cor:exterior-harmonic-approximation}, we first construct harmonic sections of $\cI_R$ on $B_3$ that approximate $h_i$.

We first cut off near $Z_0$. Since $\Phi_R$ is defined only away from $Z_0$, we approximate $h_i$ by sections supported away from $Z_0$. Fix $\delta>0$. We could choose $k_i\in C_c^\infty(B_4\setminus Z_0;\cI_0)$ such that $\|k_i-h_i\|_{H^1(B_3)}\le\delta$. For small $R$, $\Phi_R$ is defined near $\bigcup_i\supp k_i$. Extending $\Phi_Rk_i$ by zero, we could regard it as a section $k_{i,R}\in C_c^\infty(B_4\setminus Z_R;\cI_R)$.

Now, we will try a harmonic replacement of $k_{i,R}$ on $B_3$. Let $e_{i,R}\in H^1_0(B_3\setminus Z_R;\cI_R)$ be the solution of
\begin{equation}\label{eq:replacement}
 \int_{B_3}\langle de_{i,R},d\varphi\rangle\dd V_{g_{p,R}}
 =\int_{B_3}\langle dk_{i,R},d\varphi\rangle\dd V_{g_{p,R}}
 \qquad(\varphi\in H^1_0(B_3\setminus Z_R;\cI_R)).
\end{equation}
Then $h_{i,R}:=k_{i,R}-e_{i,R}$ is a harmonic section of $\cI_R$ on $B_3$ with finite energy. We claim that
\[
 L:=\limsup_{R\to0}\|de_{i,R}\|_{L^2(B_3)}\le\delta.
\]
Taking $\varphi=e_{i,R}$ in \eqref{eq:replacement}, we see that $\|de_{i,R}\|_{L^2(B_3)}$ is bounded. We extend $e_{i,R}$ by zero to $B_4$. By the Poincar\'e inequality, there is a sequence $R\to0$ along which $\|de_{i,R}\|_{L^2(B_3)}\to L$ and $\Phi_R^{-1}e_{i,R}$ converges weakly in $H^1_{\loc}(B_4\setminus Z_0)$ to a section $e$ of $\cI_0$ with
\[
 \supp e\subset\overline B_3,\qquad \|de\|_{L^2(B_4)}\le L.
\]
Since $k_i$ has compact support in $B_4\setminus Z_0$, passing to the limit in \eqref{eq:replacement} with $\varphi=e_{i,R}$, we obtain
\[
 L^2=\int_{B_3}\langle dk_i,de\rangle\dd x=\int_{B_3}\langle d(k_i-h_i),de\rangle\dd x\le\delta L,
\]
where the second equality holds since $h_i$ is harmonic and $e\in H^1_0(B_4\setminus Z_0;\cI_0)$ by Lemma~\ref{lem:capacity}\textup{(i)}. This proves the claim. By the Poincar\'e inequality, for small $R$, we have
\[
 \|h_{i,R}-k_{i,R}\|_{L^2(B_3)}=\|e_{i,R}\|_{L^2(B_3)}\le C\delta,
\]
where $C$ is independent of $\delta$ and $R$.

Finally, we approximate $h_{i,R}$ by metric variations. We fix such an $R$. Then $(\exp_{p,R}^{-1})^*h_{i,R}$ is a harmonic section of $\cI$ on $B_{3R}^g(p)$ with finite energy. By Corollary~\ref{cor:exterior-harmonic-approximation} for the ball $B_{2R}^g(p)$, there is $\Theta_i$ supported as in the lemma with $\|\widehat f_i-h_{i,R}\|_{L^2(B_1)}\le\delta$. Hence we have
\[
 \|\widehat f_i-k_{i,R}\|_{L^2(B_1)}\le C\delta,\qquad
 \|k_i-h_i\|_{L^2(B_1)}\le\delta.
\]
Since $\Phi_R$ is an isometry, we have $|\sum_ic_ik_{i,R}|=|\sum_ic_ik_i|$. Hence we have
\[
 \Bigl|\Bigl|\sum_ic_i\widehat f_i\Bigr|-\Bigl|\sum_ic_ih_i\Bigr|\Bigr|
 \le\sum_i|c_i|\bigl(|\widehat f_i-k_{i,R}|+|k_i-h_i|\bigr),
\]
and the $L^2(B_1)$ norm of the right side is at most $C\delta|c|$. Choosing $\delta$ with $C\delta\le\varepsilon$, we complete the proof.
\end{proof}

Since $g_{p,R}\to \geuc$, for small $R$, we can choose $\Theta_1,\dots,\Theta_d$ in Lemma~\ref{lem:exterior-approximation} such that, for both $s=1$ and $s=1/2$,
\begin{equation}\label{eq:exterior-mode-norms}
 \Bigl|\Bigl\|\sum_ic_i\widehat f_i\Bigr\|_{\uL^2(B_s)}
 -\Bigl\|\sum_ic_ih_i\Bigr\|_{\uL^2(B_s)}\Bigr|\le\varepsilon|c|
 \qquad(c\in\R^d),
\end{equation}
where the norms are taken for $g_{p,R}$ and $\geuc$, respectively. The same argument applies to any fixed $s\in(0,1]$, but the estimate is not uniform as $s\to0$.

\subsection{A three-ball inequality}\label{sec:three-ball}

Let $u$ and $w$ be the harmonic maps for two metrics that are equal to $g$ on a ball about $p$. On this ball, both maps are harmonic for $g$. We show that a lower bound for the decay of $d_T(u,w)$ passes from one scale to the next smaller scale, as long as the rescalings of $u$ and $w$ are close to the tangent map.

Let $u_0\colon\R^3\to\Sigma_N$ be a homogeneous harmonic map of degree $\alpha$, normalized by $\int_{S^2}d_T(u_0,o)^2\dd\omega=1$, and put $P:=D_{u_0}\cap S^2$. In the rest of this subsection, we fix $\mu\in(0,\alpha)\setminus\cB_P$.

We first consider the linear case. Let $f\in L^2(B_1)$ be a nonzero harmonic section of $\cI_0$ on $B_1$, and let $\psi_i$ be an orthonormal basis of eigensections of $\cI_P$ with eigenvalues $\beta_i(\beta_i+1)$, $\beta_i\in\cB_P$. By separation of variables, and since $df\in L^2_{\loc}(B_1)$, we have
\[
 f(r,\omega)=\sum_ib_ir^{\beta_i}\psi_i(\omega),\qquad
 M(r)^2:=\|f\|_{\uL^2(B_r)}^2=\sum_im_ir^{2\beta_i},\qquad
 m_i:=\frac{3|b_i|^2}{4\pi(2\beta_i+3)}.
\]
By direct computation, we obtain
\[
 M(1/4)^2-4^{-\mu}M(1/2)^2=4^{-\mu}\bigl(M(1/2)^2-4^{-\mu}M(1)^2\bigr)+\sum_im_i\bigl(4^{-\beta_i}-4^{-\mu}\bigr)^2.
\]
Since $f\ne0$ and $\mu\notin\cB_P$, the last sum is positive. Hence we have
\begin{equation}\label{eq:linear-three-ball}
 M(1/2)\ge2^{-\mu}M(1)\quad\Longrightarrow\quad M(1/4)>2^{-\mu}M(1/2).
\end{equation}

We next prove an analogue of \eqref{eq:linear-three-ball} for the distance between two harmonic maps. Let $g'$ be a metric on $B_2$ for which $x$ are normal coordinates at $0$, and let $u,w\colon(B_2,g')\to\Sigma_N$ be harmonic maps. For $0<r\le1$, we put
\[
 D(r):=\|d_T(u,w)\|_{\uL^2(B_r)}.
\]
For $\delta>0$ and $\lambda>0$, we consider the condition
\begin{equation}\label{eq:close-to-model}
 \sup_{B_2}d_T(u,u_0)<\delta,\qquad
 \sup_{B_2}d_T(\lambda^{-1}w,u_0)<\delta.
\end{equation}

\begin{lemma}\label{lem:three-ball}
There are $\delta>0$ and a $C^\infty$ neighborhood $\cV$ of $\geuc$ on $B_2$ with the following property. Suppose that $g'\in\cV$, that \eqref{eq:close-to-model} holds for some $\lambda>0$, and that $D(1/2)\ge2^{-\mu}D(1)>0$. Then we have $D(1)\le1$ and
\[
 D(1/4)>2^{-\mu}D(1/2).
\]
\end{lemma}
\begin{proof}
Let $g_j\to\geuc$ and $\delta_j\to0$, and let $u_j,w_j\colon(B_2,g_j)\to\Sigma_N$ be harmonic maps that satisfy \eqref{eq:close-to-model} with $\delta_j$ and some $\lambda_j>0$, and $D(1/2)\ge2^{-\mu}D(1)>0$. Put
\[
 n_j:=\|d_T(u_j,w_j)\|_{\uL^2(B_1)},\qquad q_j:=\frac{d_T(u_j,w_j)}{n_j}.
\]
Then we have $\|q_j\|_{\uL^2(B_1)}=1$ and $\|q_j\|_{\uL^2(B_{1/2})}\ge2^{-\mu}$. It suffices to show that, for large $j$, we have $n_j\le1$ and $\|q_j\|_{\uL^2(B_{1/4})}>2^{-\mu}\|q_j\|_{\uL^2(B_{1/2})}$.

We first show that $\lambda_j\to1$. Suppose that, after passing to a subsequence, we have $|1-\lambda_j|\ge\varepsilon>0$. Since $d_T(u_0,\lambda_ju_0)=|1-\lambda_j|\,d_T(u_0,o)$, by the triangle inequality and \eqref{eq:close-to-model}, we have
\[
 \Bigl|\frac{n_j}{|1-\lambda_j|}\,q_j-d_T(u_0,o)\Bigr|\le\frac{1+\lambda_j}{|1-\lambda_j|}\,\delta_j\longrightarrow0\qquad\text{uniformly on }B_2.
\]
Since $d_T(u_0,o)$ is homogeneous of degree $\alpha$ and $g_j\to\geuc$, we obtain $\|q_j\|_{\uL^2(B_{1/2})}/\|q_j\|_{\uL^2(B_1)}\to2^{-\alpha}<2^{-\mu}$, a contradiction. Hence $\lambda_j\to1$. Then $u_j,w_j\to u_0$ uniformly on $B_2$, and $n_j\to0$. In particular, we have $n_j\le1$ for large $j$.

It remains to prove the inequality on $B_{1/4}$. Suppose that it fails along a subsequence. Then we have
\begin{equation}\label{eq:three-ball-normalized}
 \|q_j\|_{\uL^2(B_1)}=1,\qquad
 \|q_j\|_{\uL^2(B_{1/2})}\ge 2^{-\mu},\qquad
 \|q_j\|_{\uL^2(B_{1/4})}\le 2^{-\mu}\|q_j\|_{\uL^2(B_{1/2})}.
\end{equation}
As both maps are harmonic for $g_j$, $q_j$ is weakly subharmonic by Lemma~\ref{lem:weighted-distance}\textup{(ii)}. The submean inequality and the first equality above give $\sup_Kq_j\le C_K$ on any compact subset $K\subset B_1$.

On every compact subset of $B_1\setminus Z_0$, for large $j$, $w_j-u_j$ is a $g_j$-harmonic section of $\cI_0$ with $|w_j-u_j|=n_jq_j$. By elliptic estimates, after passing to a subsequence, we conclude
\[
 \frac{w_j-u_j}{n_j}\longrightarrow f\quad\text{in }C^\infty_{\loc}(B_1\setminus Z_0),
\]
where $f$ is a harmonic section of $\cI_0$ on $B_1\setminus Z_0$. Since $q_j=|w_j-u_j|/n_j$, we have $q_j\to|f|$ off $Z_0$, hence almost everywhere. The bounds on $q_j$ on compact subsets of $B_1$ carry over to $|f|$. By \eqref{eq:three-ball-normalized}, applying Fatou's lemma on $B_1$ and dominated convergence on $B_{1/2}$ and $B_{1/4}$, we have
\begin{equation}\label{eq:three-ball-limit}
 \begin{split}
 &\|f\|_{\uL^2(B_1)}\leq 1,\quad
   \|f\|_{\uL^2(B_{1/2})}\geq 2^{-\mu},\\
 &\|f\|_{\uL^2(B_{1/4})}\leq 2^{-\mu}\|f\|_{\uL^2(B_{1/2})}.
 \end{split}
\end{equation}
By Lemma~\ref{lem:capacity}\textup{(ii)}, $f$ is harmonic on $B_1$. By \eqref{eq:three-ball-limit}, we have $M(1/2)\ge2^{-\mu}\ge2^{-\mu}M(1)$, so $f\ne0$. By \eqref{eq:linear-three-ball}, we have $M(1/4)>2^{-\mu}M(1/2)$, which contradicts \eqref{eq:three-ball-limit}.
\end{proof}

Lemma~\ref{lem:three-ball} involves three consecutive scales. We now apply it at the scales $r_j:=2^{-j}R$, $j\ge0$. Let $u,w\colon B_{2R}^g(p)\to\Sigma_N$ be harmonic maps for $g$ with $u(p)=o$, and put
\[
 D_j:=\|d_T(u,w)\|_{\uL^2(B_{r_j}^g(p))},\qquad
 A_j:=A_u(p,r_j)=\Bigl(\frac1{r_j^2}\int_{\partial B_{r_j}^g(p)}d_T(u,o)^2\dd S_g\Bigr)^{1/2}.
\]
Recall that $g_{p,r}=r^{-2}\bigl(\exp_p^g(r\,\cdot)\bigr)^*g$ is the normal rescaling of $g$ at $p$. For $x\in B_2$, we put
\[
 u_j(x):=A_j^{-1}u(\exp_p^g(r_jx)),\qquad w_j(x):=A_j^{-1}w(\exp_p^g(r_jx)).
\]
Then $u_j,w_j\colon(B_2,g_{p,r_j})\to\Sigma_N$ are harmonic maps, and we have
\[
 d_T(u_j,w_j)(x)=A_j^{-1}\,d_T(u,w)(\exp_p^g(r_jx)).
\]
Hence, for $g'=g_{p,r_j}$ and the maps $u_j$, $w_j$, we have
\[
 D(1)=\frac{D_j}{A_j},\qquad D(1/2)=\frac{D_{j+1}}{A_j},\qquad D(1/4)=\frac{D_{j+2}}{A_j}.
\]
Suppose that $g_{p,r_j}$, $u_j$ and $w_j$ satisfy the assumptions of Lemma~\ref{lem:three-ball}. Then we obtain
\begin{equation}\label{eq:three-ball-step}
 D_{j+2}>2^{-\mu}D_{j+1},\qquad D_j\le A_j.
\end{equation}
Now suppose that, for $j=0,\dots,k$, we have $g_{p,r_j}\in\cV$, and \eqref{eq:close-to-model} holds for $u_j$, $w_j$ and some $\lambda>0$. If $D_1\ge2^{-\mu}D_0>0$, then by induction on $j$ and \eqref{eq:three-ball-step}, we obtain
\begin{equation}\label{eq:iterated-three-ball}
 2^{-k\mu}D_0\le D_k\le A_k.
\end{equation}
If $\ord_pu=\alpha$, then $2^{k\mu}A_k\to0$ as $k\to\infty$, since $\mu<\alpha$. Hence \eqref{eq:iterated-three-ball} bounds $k$, that is, the number of scales $r_j$ at which \eqref{eq:close-to-model} holds for $u_j$ and $w_j$.

\section{Generic regularity for a fixed action on a tree}\label{sec:generic}

We prove that, for a generic metric $g$, the tangent maps of $u_g$ at points of $D_g$ are given by the two models, and the zeros of $v_g$ outside $D_g$ are Morse. In Sections~\ref{sec:four-parameters}--\ref{sec:exceptional-metrics}, we prove the following proposition.

\begin{proposition}\label{prop:generic-exclusion}
There is a residual set $\sR \subset \Mmet$ with the following property. Let $g\in\sR$, and suppose that $\cI_g$ is nontrivial over $M\setminus Z_g$. Then, for every $p\in S_g$, the tangent map $u_0$ of $u_g$ at $p$ satisfies $v_0\sim \vnd$ or $v_0\sim \vTW$. Moreover, $S_g=D_g$.
\end{proposition}

A pair $(g,p)\in\Mmet\times M$ is called \emph{exceptional} if $\cI_g$ is nontrivial, $p\in S_g$, and the tangent map $u_0$ of $u_g$ at $p$ satisfies $v_0\not\sim \vnd$ and $v_0\not\sim \vTW$.

\subsection{A four-parameter family of metrics}\label{sec:four-parameters}

Fix an exceptional pair $(g^\circ,p^\circ)$. By Corollary~\ref{cor:fixed-target}\textup{(iii)}, there are a ball $B^\circ$ about $p^\circ$ and a labeled star $\Sigma_N$ with vertex $o$ such that $u_g(B^\circ)\subset\Sigma_N$ for $g$ near $g^\circ$. Hence we have $u_g(p)=o$ for $p\in S_g\cap B^\circ$. For $p\in B^\circ$, we take normal coordinates at $p$ with respect to the orthonormal frame obtained from one fixed coordinate frame by Gram--Schmidt. In Sections~\ref{sec:four-parameters} and~\ref{sec:parameter-estimates}, the pair $(g,p)$ is close to $(g^\circ,p^\circ)$.

Let $u_0$ be the tangent map of $u_{g^\circ}$ at $p^\circ$, and put $\alpha:=\ord_{p^\circ}u_{g^\circ}$ and $P:=D_{u_0}\cap S^2$. By Lemma~\ref{lem:four-modes}, there are homogeneous harmonic sections $h_i=r^{\beta_i}\psi_i$ of $\cI_0$, $1\le i\le4$, with
\[
 \fint_{B_1}h_ih_j=\delta_{ij},\qquad
 \beta_1,\beta_2,\beta_3\le\alpha-1,\quad \beta_4<\alpha.
\]

We take $g^\circ$ as the reference metric in Section~\ref{sec:metric-tools}. Let $R>0$ be small, and let $\Theta_1,\dots,\Theta_4\in C_c^\infty\bigl(M\setminus(\overline B_{2R}^{g^\circ}(p^\circ)\cup Z_{g^\circ});\Sym_{g^\circ}(T^*M)\bigr)$. For $\bt=(t_1,\dots,t_4)\in\R^4$ near $0$, let $g_{\bt}$ be the metric with
\[
 \sigma_{g_{\bt}}=\sigma_g+\sum_{i=1}^4t_i\Theta_i.
\]
Then we have $g_{\bt}=g$ on $B_{2R}^g(p)$. For $\bt,\bt'$ near $0$, we write $u:=u_{g_{\bt}}$, $w:=u_{g_{\bt'}}$ and $r_j:=2^{-j}R$. As in Section~\ref{sec:three-ball}, we put
\[
 D_j:=\|d_T(u,w)\|_{\uL^2(B_{r_j}^g(p))},\qquad A_j:=A_u(p,r_j),
\]
and, for $x\in B_2$, $u_j(x):=A_j^{-1}u(\exp_p^g(r_jx))$ and $w_j(x):=A_j^{-1}w(\exp_p^g(r_jx))$.

We now fix the exponents. Put
\[
 b:=\max\{\alpha-1,\beta_4\}<\alpha.
\]
Since $\cB_P$ is discrete, we can fix $\zeta\in(0,(\alpha-b)/8)$ such that
\begin{equation}\label{eq:exponents}
 \mu_1:=b+\zeta,\qquad \mu_2:=\alpha-1+\zeta
\end{equation}
do not lie in $\cB_P$. We define $\kappa_i:=\alpha-\zeta-\mu_i$ for $i=1,2$, that is,
\[
 \kappa_1=\alpha-b-2\zeta,\qquad \kappa_2=1-2\zeta.
\]
Since $8\zeta<\alpha-b\le1$, we have $\mu_1,\mu_2\in(0,\alpha)$ and
\begin{equation}\label{eq:two-thresholds}
 \kappa_1>0,\qquad \kappa_2>0,\qquad \kappa_1+3\kappa_2=3+(\alpha-b-8\zeta)>3.
\end{equation}
The exponent $\mu_1$ is larger than the degrees of $h_1,\dots,h_4$, and $\mu_2$ is larger than the degrees of $h_1,h_2,h_3$, which suffice if $t'_4=t_4$. In Section~\ref{sec:parameter-estimates}, $\mu_1$ and $\mu_2$ are the exponents in the three-ball inequality, $A_j$ decays at the rate $\alpha-\zeta$, and $\kappa_1$, $\kappa_2$ are the H\"older exponents in Lemma~\ref{lem:holder-separation}.

\begin{lemma}\label{lem:initial-separation}
For every sufficiently small $R>0$, there are $\Theta_1,\dots,\Theta_4$ as above such that, for $(g,p)$ near $(g^\circ,p^\circ)$ and $\bt\ne\bt'$ near $0$, we have
\begin{equation}\label{eq:initial-separation}
 D_0\ge\tfrac12|\bt'-\bt|,\qquad
 D_1\ge2^{-\mu_1}D_0,\qquad
 D_1\ge2^{-\mu_2}D_0\quad\text{if }t'_4=t_4.
\end{equation}
\end{lemma}
\begin{proof}
For $e\in S^3$ and $0<s\le1$, put $M_e(s):=\|\sum_ie_ih_i\|_{\uL^2(B_s)}$. Since $\fint_{B_1}h_ih_j=\delta_{ij}$ and $h_i$ is homogeneous of degree $\beta_i$, we have $M_e(s)^2=\sum_ie_i^2s^{2\beta_i}$. Hence we obtain
\[
 M_e(1)=1,\qquad M_e(1/2)\ge2^{-b}>2^{-\mu_1},\qquad
 M_e(1/2)\ge2^{-(\alpha-1)}>2^{-\mu_2}\quad\text{if }e_4=0.
\]
Put $f_e:=\sum_ie_if_{\Theta_i}$ and $\widehat M_e(s):=\|f_e\|_{\uL^2(B_{sR}^{g^\circ}(p^\circ))}$. By \eqref{eq:exterior-mode-norms} with small $\varepsilon$, for small $R$, we can choose $\Theta_1,\dots,\Theta_4$ such that $|\widehat M_e(s)-M_e(s)|\le\varepsilon$ for $s=1,1/2$ and every $e\in S^3$. Hence we have
\begin{equation}\label{eq:fe-margins}
 \widehat M_e(1)>\tfrac12,\qquad
 \widehat M_e(1/2)>2^{-\mu_1}\widehat M_e(1),\qquad
 \widehat M_e(1/2)>2^{-\mu_2}\widehat M_e(1)\quad\text{if }e_4=0.
\end{equation}

Suppose that one of the inequalities in \eqref{eq:initial-separation} fails along a sequence $(g_n,p_n,\bt_n,\bt'_n)\to(g^\circ,p^\circ,0,0)$ with $\bt_n\ne\bt'_n$. Put $\varepsilon_n:=|\bt'_n-\bt_n|$ and $e_n:=\varepsilon_n^{-1}(\bt'_n-\bt_n)$. After passing to a subsequence, we have $e_n\to e\in S^3$. We define
\[
 \sigma_n:=\sigma_{g_n}+\sum_it_{n,i}\Theta_i\longrightarrow\Id,\qquad
 \Xi_n:=\sum_ie_{n,i}\Theta_i\longrightarrow\sum_ie_i\Theta_i.
\]
Then, for $(g_n,p_n,\bt_n,\bt'_n)$, we have $u=u_{\sigma_n}$ and $w=u_{\sigma_n+\varepsilon_n\Xi_n}$. By Proposition~\ref{prop:metric-response}, we have $\varepsilon_n^{-1}d_T(u,w)\to|f_e|$ in $L^2(M)$, and hence
\[
 \varepsilon_n^{-1}D_0\longrightarrow\widehat M_e(1),\qquad
 \varepsilon_n^{-1}D_1\longrightarrow\widehat M_e(1/2).
\]
If the third inequality fails for every $n$, then $t'_{n,4}=t_{n,4}$, and hence $e_4=0$. In each case, the limit contradicts \eqref{eq:fe-margins}.
\end{proof}

\subsection{H\"older estimates for the parameters}\label{sec:parameter-estimates}

We bound $|\bt'-\bt|$ by a power of the distance between singular points $p$ of $g_{\bt}$ and $q$ of $g_{\bt'}$ at which the rescalings are close to $u_0$. We apply the three-ball inequality on the balls $B_{r_j}^g(p)$. Since the rescaling of $w$ is controlled at $q$, we change its center to $p$, which is possible as long as $r_j$ is large compared with $d_g(p,q)$.

By Lemma~\ref{lem:three-ball} for $\mu=\mu_1$ and $\mu=\mu_2$, there are $\delta>0$ and a $C^\infty$ neighborhood $\cV$ of $\geuc$ on $B_2$ with the following property. Suppose that, for $j=0,\dots,k$, we have $g_{p,r_j}\in\cV$ and, for some $\lambda>0$,
\begin{equation}\label{eq:joint-closeness}
 \sup_{B_2}d_T(u_j,u_0)\le2\delta,\qquad
 \sup_{B_2}d_T(\lambda^{-1}w_j,u_0)\le2\delta.
\end{equation}
Then, for $\mu=\mu_1$ and $\mu=\mu_2$, if $D_1\ge2^{-\mu}D_0>0$, we have \eqref{eq:iterated-three-ball}. In \eqref{eq:joint-closeness}, we allow $\delta$ for the rescaling of each map at its own center, and $\delta$ for the change of center.

Since $A_{u_0}(0,1/2)=2^{-\alpha}<2^{-(\alpha-\zeta)}$, after decreasing $\delta$ and shrinking $\cV$, we have
\begin{equation}\label{eq:height-decay}
 A_U(0,1/2)\le2^{-(\alpha-\zeta)}
\end{equation}
for every harmonic map $U\colon(B_2,g')\to\Sigma_N$ with $g'\in\cV$, $U(0)=o$ and $\sup_{B_2}d_T(U,u_0)\le\delta$.

For $q$ near $p^\circ$ and small $r>0$, the rescaled change of normal coordinates from $p$ to $q$ is
\[
 \Psi^g_{p,q,r}(x):=r^{-1}(\exp_q^g)^{-1}\bigl(\exp_p^g(rx)\bigr).
\]
Since the orthonormal frames depend smoothly on the center, we have $|\Psi^g_{p,q,r}(x)-x|\le Cd_g(p,q)/r$ for $x\in B_2$ and $d_g(p,q)\le r$. Since $u_0$ is Lipschitz on $\overline B_4$, we can fix $\theta\in(0,1)$ such that
\begin{equation}\label{eq:center-change}
 d_g(p,q)\le\theta r\quad\Longrightarrow\quad
 \Psi^g_{p,q,r}(B_2)\subset B_3\quad\text{and}\quad
 \sup_{B_2}d_T(u_0\circ\Psi^g_{p,q,r},u_0)\le\delta.
\end{equation}

Since $g_{p,r}\to\geuc$ as $r\downarrow0$ locally uniformly in $(g,p)$, the following holds for small $R>0$, for $(g,p)$ near $(g^\circ,p^\circ)$ and $q$ near $p^\circ$. The ball $B_{5R}^g(p)$ is a normal ball in $B^\circ$, and for $0<r\le R$, we have $g_{p,r}\in\cV$ and \eqref{eq:center-change}. By Theorem~\ref{thm:tangent-unique}, we have $u_{g^\circ,p^\circ,r}\to u_0$ uniformly on $\overline B_4$ as $r\downarrow0$. Hence we can fix such an $R$ for which Lemma~\ref{lem:initial-separation} holds and
\begin{equation}\label{eq:reference-close}
 \max_{\overline B_4}d_T(u_{g^\circ,p^\circ,r},u_0)\le\delta/2\qquad(0<r\le R).
\end{equation}
We fix $\Theta_1,\dots,\Theta_4$ given by Lemma~\ref{lem:initial-separation} for this $R$. We then fix a neighborhood $\cU$ of $g^\circ$, a compact neighborhood $X\subset B^\circ$ of $p^\circ$ and a ball $J\subset\R^4$ about $0$ such that the properties above and the following hold for $g\in\cU$, $p,q\in X$ and $\bt,\bt'\in J$.
\begin{enumerate}
\item We have $u_g(B^\circ)\subset\Sigma_N$, and $A_{u_g}(p,R)$ is bounded.
\item We have $g_{\bt}=g_{\bt'}=g$ on $B_{2R}^g(p)$, and \eqref{eq:initial-separation} holds if $\bt\ne\bt'$.
\item We have $d_g(p,q)<\theta R$.
\end{enumerate}

We consider the pairs $(g,p)$ whose rescalings at $p$ are close to $u_0$ at all scales $r_j$. Put
\begin{equation}\label{eq:coarse-class}
 \cK:=\Bigl\{(g,p)\in\cU\times X:p\in S_g,\ \max_{\overline B_4}d_T(u_{g,p,r_j},u_0)\le\delta\text{ for every }j\ge0\Bigr\}.
\end{equation}
By \eqref{eq:reference-close}, we have $(g^\circ,p^\circ)\in\cK$. By Corollary~\ref{cor:fixed-target}\textup{(ii)}, the condition $p\in S_g$ is relatively closed in $\cU\times X$. By Proposition~\ref{prop:fixed-action-continuity}\textup{(i)}, for each $j$, $u_{g,p,r_j}\in C^0(\overline B_4,\Sigma_N)$ depends continuously on $(g,p)$. Hence $\cK$ is relatively closed in $\cU\times X$.

For $(g,p)\in\cK$, applying \eqref{eq:height-decay} to $U=u_{g,p,r_j}$, we obtain
\begin{equation}\label{eq:coarse-height}
 \frac{A_{u_g}(p,r_{j+1})}{A_{u_g}(p,r_j)}=A_{u_{g,p,r_j}}(0,1/2)\le2^{-(\alpha-\zeta)}\qquad(j\ge0).
\end{equation}

\begin{lemma}\label{lem:holder-separation}
There is $C>0$ such that, for $g\in\cU$, $\bt,\bt'\in J$ and $p,q\in X$ with $(g_{\bt},p),(g_{\bt'},q)\in\cK$, we have $|\bt'-\bt|\le C\,d_g(p,q)^{\kappa_1}$. Moreover, if $t'_4=t_4$, we have $|\bt'-\bt|\le C\,d_g(p,q)^{\kappa_2}$.
\end{lemma}
\begin{proof}
Suppose that $\bt'\ne\bt$, and put $\rho:=d_g(p,q)$. Let $k\ge0$ with $\rho\le\theta r_k$. We claim that \eqref{eq:joint-closeness} holds for $j\le k$.

Since $g_{\bt}=g$ on $B_{2R}^g(p)$, we have $u_j=u_{g_{\bt},p,r_j}$ on $B_2$. Since $(g_{\bt},p)\in\cK$, we obtain $d_T(u_j,u_0)\le\delta$ on $B_2$.

For $w$, we change the center from $q$ to $p$. Since $g_{\bt'}=g$ on $B_{2R}^g(p)$, the normal coordinates of $g_{\bt'}$ and $g$ at $p$ agree on $B_{2R}$, and we have $d_{g_{\bt'}}(p,q)\le\rho\le\theta r_j$. Put $\Psi:=\Psi^{g_{\bt'}}_{p,q,r_j}$. Then on $B_2$, we have
\[
 \lambda^{-1}w_j=u_{g_{\bt'},q,r_j}\circ\Psi,\qquad
 \lambda:=\frac{A_w(q,r_j)}{A_j}.
\]
By \eqref{eq:center-change} for $g_{\bt'}$, $\Psi$ maps $B_2$ into $B_3$, and we have $d_T(u_0\circ\Psi,u_0)\le\delta$ on $B_2$. Since $(g_{\bt'},q)\in\cK$, we have $d_T(u_{g_{\bt'},q,r_j},u_0)\le\delta$ on $B_3$. Hence, on $B_2$, we obtain
\[
 d_T(\lambda^{-1}w_j,u_0)
 \le d_T\bigl(u_{g_{\bt'},q,r_j}\circ\Psi,u_0\circ\Psi\bigr)
 +d_T\bigl(u_0\circ\Psi,u_0\bigr)
 \le2\delta.
\]
This proves the claim.

Let $i=1$, or let $i=2$ if $t'_4=t_4$. By \eqref{eq:initial-separation}, we have $D_0\ge\tfrac12|\bt'-\bt|>0$ and $D_1\ge2^{-\mu_i}D_0$. Since $g_{p,r_j}\in\cV$ and \eqref{eq:joint-closeness} holds for $j\le k$, we obtain $2^{-k\mu_i}D_0\le D_k\le A_k$. By \eqref{eq:coarse-height} for $(g_{\bt},p)$, we have $A_k\le2^{-k(\alpha-\zeta)}A_0$. Hence we conclude
\[
 \tfrac12|\bt'-\bt|\,2^{-k\mu_i}\le D_k\le A_k\le2^{-k(\alpha-\zeta)}A_0.
\]
Since $A_0=A_{u_{g_{\bt}}}(p,R)$ is bounded, we obtain
\[
 |\bt'-\bt|\le C\,2^{-k\kappa_i}\qquad\text{if }\rho\le\theta r_k.
\]
If $\rho=0$, this holds for every $k$, which contradicts $\bt'\ne\bt$. Hence $\rho>0$. Since $\rho<\theta R$, there is a largest integer $k\ge0$ with $\rho\le\theta r_k$. Then $\rho>\theta r_{k+1}$, so $2^{-k}<2\rho/(\theta R)$, and we conclude $|\bt'-\bt|\le C\rho^{\kappa_i}$.
\end{proof}

\subsection{Exclusion of exceptional points}\label{sec:exceptional-metrics}
Now we consider the metrics $g\in\cU$ with $(g,p)\in\cK$ for some $p\in X$. Using Lemma~\ref{lem:holder-separation}, we will show that they form a nowhere dense set.

\begin{lemma}\label{lem:four-parameter-category}
The projection of $\cK$ to $\cU$ is relatively closed and nowhere dense in $\cU$.
\end{lemma}
\begin{proof}
Since $\cK$ is relatively closed and $X$ is compact, the projection is relatively closed. It remains to show that it has no interior point. Suppose that $g$ is an interior point. Since $g_{\bt}\to g$ as $\bt\to0$, there is a ball $J'\subset J$ about $0$ such that, for every $\bt\in J'$, we have $(g_{\bt},p)\in\cK$ for some $p\in X$.

Let $\varepsilon>0$ be small. We cover $X$ by $O(\varepsilon^{-3})$ compact sets $Q\subset X$ with $\diam_gQ\le\varepsilon$, and define
\[
 \cE(Q):=\{\bt\in J':(g_{\bt},p)\in\cK\text{ for some }p\in Q\}.
\]
Then $J'=\bigcup_Q\cE(Q)$. Since $\cK$ is relatively closed and $Q$ is compact, $\cE(Q)$ is relatively closed in $J'$. For $\bt,\bt'\in\cE(Q)$, the corresponding points of $Q$ have distance at most $\varepsilon$. Hence, by Lemma~\ref{lem:holder-separation}, we have
\[
 \diam\{t_4:\bt\in\cE(Q)\}\le C\varepsilon^{\kappa_1},\qquad
 \diam\{\bt\in\cE(Q):t_4=s\}\le C\varepsilon^{\kappa_2}\quad(s\in\R).
\]
By Fubini's theorem, we obtain $|\cE(Q)|\le C\varepsilon^{\kappa_1}(\varepsilon^{\kappa_2})^3$. Taking the sum over $Q$, we conclude
\[
 |J'|\le C\varepsilon^{\kappa_1+3\kappa_2-3}.
\]
By \eqref{eq:two-thresholds}, the right side tends to $0$ as $\varepsilon\to0$, which contradicts $|J'|>0$.
\end{proof}

\begin{proof}[Proof of Proposition~\ref{prop:generic-exclusion}]
The set $\cK$ in \eqref{eq:coarse-class} depends on the exceptional pair $(g^\circ,p^\circ)$ fixed in Section~\ref{sec:four-parameters}. We claim that countably many of these sets cover the set of exceptional pairs. By \eqref{eq:reference-close}, the set $\cK$ contains $(g^\circ,p^\circ)$. However, we do not know whether the tangent map depends continuously on the pair, so $\cK$ need not contain all exceptional pairs near $(g^\circ,p^\circ)$. Therefore, we use a finer topology on the set of exceptional pairs.

By Corollary~\ref{cor:fixed-target}\textup{(iii)}, every exceptional pair has a neighborhood $\cU'\times B'$ in $\Mmet\times M$ with the following property. There are a ball $B\Supset B'$, a labeled star $\Sigma_N$ and $R'>0$ such that, for $g\in\cU'$ and $p\in B'$, we have
\[
 u_g(B)\subset\Sigma_N,\qquad B_{5R'}^g(p)\subset B.
\]
Since $\Mmet\times M$ is second countable, countably many such neighborhoods cover the exceptional pairs. Hence it suffices to prove the claim for the set $\cQ$ of exceptional pairs in one neighborhood $\cU'\times B'$. We fix a coordinate frame on $B$.

For $(g,p)\in\cQ$, let $u_{g,p,0}$ be the tangent map of $u_g$ at $p$. By Theorem~\ref{thm:tangent-unique}, we have $u_{g,p,r}\to u_{g,p,0}$ uniformly on $\overline B_4$ as $r\downarrow0$. Hence the family $(u_{g,p,r})_{0\le r\le R'}$ is a continuous map $[0,R']\times\overline B_4\to\Sigma_N$, that is, a point of $Y:=C([0,R']\times\overline B_4,\Sigma_N)$. We give $\cQ$ the topology induced by the injective map $(g,p)\mapsto\bigl(g,p,(u_{g,p,r})_{0\le r\le R'}\bigr)$ into $\Mmet\times M\times Y$. In this topology, a sequence $(g_n,p_n)$ converges to $(g,p)$ if and only if it converges in $\Mmet\times M$ and
\[
 \sup_{0<r\le R'}\max_{\overline B_4}d_T(u_{g_n,p_n,r},u_{g,p,r})\longrightarrow0.
\]
Since $Y$ is separable in the uniform metric, $\cQ$ is second countable.

Let $(g^\circ,p^\circ)\in\cQ$. We carry out the construction of Sections~\ref{sec:four-parameters} and~\ref{sec:parameter-estimates} with the star $\Sigma_N$, the coordinate frame on $B$ and $R\le R'$, and obtain $\cU$, $X$, $\delta$ and $\cK$. Put
\[
 \cO:=\Bigl\{(g,p)\in\cQ\cap(\cU\times\Int X):\sup_{j\ge0}\max_{\overline B_4}d_T(u_{g,p,r_j},u_0)<\delta\Bigr\}.
\]
Since convergence in $\cQ$ is uniform in $r$, the set $\cO$ is open in $\cQ$. By \eqref{eq:reference-close}, we have $(g^\circ,p^\circ)\in\cO$, and by \eqref{eq:coarse-class}, we have $\cO\subset\cK$. Since $\cQ$ is second countable, countably many of the sets $\cO$ cover $\cQ$. This proves the claim.

By Lemma~\ref{lem:four-parameter-category}, the projection of each of these sets $\cK$ to $\Mmet$ is nowhere dense. Let $\sR$ be the complement of the union of the closures of these projections. Then $\sR$ is residual, and there is no exceptional pair $(g,p)$ with $g\in\sR$.

Let $g\in\sR$, and suppose that $\cI_g$ is nontrivial. Then, for every $p\in S_g$, the tangent map $u_0$ of $u_g$ at $p$ satisfies $v_0\sim\vnd$ or $v_0\sim\vTW$. In particular, we have $\ord_pu_g<2$, and hence $p\in D_g$ by Lemma~\ref{lem:order-two}. Since $D_g\subset S_g$, we conclude $S_g=D_g$.
\end{proof}

\subsection{Morse zeros away from the discontinuity locus}\label{sec:morse-zeros}

\begin{lemma}\label{lem:morse-local}
Let $\cI_g$ be nontrivial and $p\in Z_g\setminus S_g$. There exist a neighborhood $\cU$ of $g$ and a compact ball $X$ containing $p$ in its interior such that the set of $g' \in \cU$ for which all zeros of $v_{g'}$ in $X$ are Morse is open and dense in $\cU$.
\end{lemma}
\begin{proof}
We take $g$ as the reference metric in Section~\ref{sec:metric-tools}, and let $\gamma\subset M\setminus Z_g$ be a loop with holonomy $-1$. Since $p\notin S_g$, by Corollary~\ref{cor:fixed-target}\textup{(i)}, there are a ball $B$ centered at $p$ and a closed geodesic segment $c\subset T$ with arclength coordinate $\tau$ such that $u_{g'}(B)\subset c$ for $g'$ near $g$. After shrinking $B$, we have $\overline B\cap\gamma=\varnothing$, and $M\setminus\overline B$ is connected. Put
\[
 F_{g'}:=\tau\circ u_{g'},\qquad F_\sigma:=F_{g(\sigma)}.
\]
Then $F_{g'}$ is a $g'$-harmonic function on $B$ with $v_{g'}=dF_{g'}$.

Let $\Theta\in C_c^\infty(M\setminus\overline B;\Sym_g(T^*M))$. Then $t^{-1}(F_{\sigma'+t\Theta}-F_{\sigma'})$ is $g(\sigma')$-harmonic on $B$, and by Proposition~\ref{prop:fixed-action-continuity}\textup{(i)}, it is uniformly bounded. Since $B\setminus Z_{g(\sigma)}$ is dense in $B$, by Proposition~\ref{prop:metric-response} and elliptic estimates, $f_{\sigma,\Theta}$ extends smoothly to $B$, and we have
\begin{equation}\label{eq:F-derivative}
 \frac{F_{\sigma'+t\Theta}-F_{\sigma'}}t\longrightarrow f_{\sigma,\Theta}
 \quad\text{in }C^\infty_{\loc}(B)\quad\text{as }(\sigma',t)\to(\sigma,0).
\end{equation}
In particular, $f_{\sigma,\Theta}$ is the derivative of $F_\sigma$ in the direction $\Theta$, and it depends continuously on $\sigma$.

After shrinking $B$, there are $g$-harmonic coordinates $y_1,y_2,y_3$ near $\overline B$. Since $\cI_g$ is trivial on $B$, by Corollary~\ref{cor:exterior-harmonic-approximation} for the harmonic functions $y_i$, there exist perturbations $\Theta_1,\Theta_2,\Theta_3\in C_c^\infty(M\setminus(\overline B\cup Z_g);\Sym_g(T^*M))$ such that $df_{\Theta_i}(p)$ is close to $dy_i(p)$ for $i=1,2,3$.

For $g'$ near $g$ and $\bt\in\R^3$ near $0$, let $g'_{\bt}$ be the metric with $\sigma_{g'_{\bt}}=\sigma_{g'}+\sum_it_i\Theta_i$. We identify a one-form on $B$ with the map to $\R^3$ given by its components in the frame $dy_1,dy_2,dy_3$. For $x\in B$, we define
\[
 \cF_{g'}(\bt,x):=dF_{g'_{\bt}}(x)
 =\Bigl(\frac{\partial F_{g'_{\bt}}}{\partial y_1}(x),\frac{\partial F_{g'_{\bt}}}{\partial y_2}(x),\frac{\partial F_{g'_{\bt}}}{\partial y_3}(x)\Bigr)\in\R^3.
\]
By \eqref{eq:F-derivative}, $\cF_{g'}$ is a $C^1$ map, and we have
\[
 \partial_{t_i}\cF_{g'}(\bt,x)=df_{\sigma_{g'_{\bt}},\Theta_i}(x),
\]
which is continuous in $(g',\bt,x)$. Since $\partial_{t_i}\cF_g(0,p)=df_{\Theta_i}(p)$ is close to $dy_i(p)=e_i$, the matrix $D_{\bt}\cF_g(0,p)$ is close to the identity, and hence invertible. Hence, after shrinking $B$, there are a neighborhood $\cU$ of $g$ and a ball $J_0\subset\R^3$ about $0$ such that $D_{\bt}\cF_{g'}$ is invertible on $J_0\times B$ for $g'\in\cU$. Let $X\subset B$ be a compact ball with $p\in\Int X$.

Let $g'\in\cU$. By the parametric transversality theorem, for almost every $\bt\in J_0$, the map $\cF_{g'}(\bt,\cdot)=dF_{g'_{\bt}}\colon B\to\R^3$ is transverse to $0$, that is, every zero of $v_{g'_{\bt}}$ in $B$ is Morse. Since $g'_{\bt}\to g'$ as $\bt\to0$, the set of $g'\in\cU$ for which all zeros of $v_{g'}$ in $X$ are Morse is dense in $\cU$. Since $X$ is compact and $F_{g'}\in C^2(X)$ depends continuously on $g'$, this set is open in $\cU$.
\end{proof}

Let $\Mmet^0\subset\Mmet$ be the set of metrics $g$ with $\cI_g$ trivial. For $g\in\Mmet^0$, by Proposition~\ref{prop:primitive}, we regard $v_g$ as a harmonic one-form on $M$. Since $u_g$ is nonconstant, we have $[v_g]\ne0$ in $H^1(M;\R)$. For a fixed nonzero class in $H^1(M;\R)$, the harmonic representative is Morse for a generic metric. However, $[v_g]$ may depend on $g$. To apply this result, we show that $[v_g]$ is locally constant on $\Mmet^0$.

\begin{lemma}\label{lem:morse-trivial}
The set of $g\in\Mmet^0$ for which $v_g$ has a degenerate zero is closed and nowhere dense in $\Mmet$.
\end{lemma}
\begin{proof}
By Lemma~\ref{lem:global-coercivity}, $\Mmet^0$ is closed. Fix $g\in\Mmet^0$. Since $\cH^1(Z_g)<\infty$, there are loops in $M\setminus Z_g$ with a common base point that represent a basis of $H_1(M;\R)$. Let $g'\in\Mmet^0$ be near $g$. By Lemma~\ref{lem:ordinary-alignment}, after changing the sign of $v_{g'}$ if necessary, we have
\[
 v_{g'}-v_g=d(u_{g'}-u_g)\quad\text{near these loops}.
\]
Hence $v_{g'}$ and $v_g$ have the same periods, that is, $[v_{g'}]=[v_g]$.

Let $\cN$ be the set of metrics $g'$ for which the $g'$-harmonic representative of $[v_g]$ has a degenerate zero. Since this representative depends smoothly on $g'$, $\cN$ is closed. By \cite[Lemma~5.1]{LalondeMcDuffPolterovich}, $\cN$ is nowhere dense. In a neighborhood of $g$, the set in the lemma is equal to $\Mmet^0\cap\cN$. Since $\Mmet^0$ is closed, the lemma follows.
\end{proof}

\begin{proposition}\label{prop:morse-zeros}
For a residual set of metrics $g\in\Mmet$ all the zeros of $v_g$ outside $D_g$ are Morse.
\end{proposition}
\begin{proof}
Let $\sR_0$ be the residual set obtained by removing the closed nowhere dense set in Lemma~\ref{lem:morse-trivial} from the residual set given by Proposition~\ref{prop:generic-exclusion}. For $g\in\sR_0$ with $\cI_g$ trivial, we have $D_g=\varnothing$, and all zeros of $v_g$ are Morse by Lemma~\ref{lem:morse-trivial}. For $\cI_g$ nontrivial we have $D_g=S_g$ by Proposition~\ref{prop:generic-exclusion}, and the zeros in question are precisely the points of $Z_g\setminus S_g$.

It therefore suffices to apply Lemma~\ref{lem:morse-local} to pairs $(g, p)$ with $\cI_g$ nontrivial and $p \in Z_g \setminus S_g$. By second countability we can cover these pairs by countably many of the resulting open sets $\cU_n \times \Int X_n$, $n \ge 1$. For each $n$ the metrics $g' \in \cU_n$ for which $v_{g'}$ has a degenerate zero in the compact ball $X_n$ form a relatively closed nowhere dense set in $\cU_n$ by Lemma~\ref{lem:morse-local}. Its closure in $\Mmet$ adds at most points of $\partial\cU_n$, so it is nowhere dense in $\Mmet$ as well. Removing these sets for all $n$ from $\sR_0$ proves the proposition.
\end{proof}

\subsection{Proofs of Theorem~\ref{thm:main} and Corollary~\ref{cor:trivalent}}\label{sec:main-proof}

\begin{proof}[Proof of Theorem~\ref{thm:main}]
Take $g$ in the intersection of the residual sets in Propositions~\ref{prop:generic-exclusion} and~\ref{prop:morse-zeros}. For $p\in D_g$, $\cI_g$ is nontrivial. By Propositions~\ref{prop:generic-exclusion} and~\ref{prop:clean-link}, the tangent map $u_0$ of $u_g$ at $p$ satisfies
\[
 \begin{array}{ll}
 v_0\sim \vnd & \text{and }D_g\text{ is a smooth arc near }p,\quad\text{or}\\
 v_0\sim \vTW & \text{and }p\text{ has valence four}.
 \end{array}
\]
Lemma~\ref{lem:local-to-global-graph} gives the tetrahedral graph singularity. It remains to show that $Z_g\setminus D_g$ is finite. By Lemma~\ref{lem:order-two}, we have $\ord_xu_g\ge2$ for $x\in Z_g\setminus D_g$, while $\ord_xu_g<2$ for $x\in D_g$ and $\ord_xu_g=1$ for $x\notin Z_g$. Hence we have
\[
 Z_g\setminus D_g=\{x\in M:\ord_xu_g\ge2\}.
\]
By Proposition~\ref{prop:compactness}\textup{(iii)}, this set is closed, and hence compact. By Proposition~\ref{prop:morse-zeros}, each of its points is a Morse zero, and hence isolated. Therefore, $Z_g\setminus D_g$ is finite.
\end{proof}

\begin{proof}[Proof of Corollary~\ref{cor:trivalent}]
Let $g$ be as in Theorem~\ref{thm:main}. Suppose that $v_0\sim \vTW$ for the tangent map $u_0$ of $u_g$ at some $p\in D_g$. Since $u_0$ takes values in the star at $u_g(p)$, by Lemma~\ref{lem:distinct-branches}, $u_g(p)$ has valence at least four, a contradiction. Therefore, $v_0\sim \vnd$ at every $p\in D_g$, and $D_g$ is a smooth embedded link.
\end{proof}

\section{Generic points of the Morgan--Shalen boundary}\label{sec:ms-boundary}

We prove Corollary~\ref{cor:ms-boundary} by the Kuratowski--Ulam theorem. We write $\bdX$ for $\partial\overline{\cX(\Gamma)}$.

\begin{lemma}\label{lem:boundary-actions}
Let $\xi\in\bdX$.
\begin{enumerate}
\item If $\xi$ is realized by an action on $\R$, then $D_{g,\xi}=\varnothing$ for every $g\in\Mmet$.
\item Otherwise, $\xi$ is realized by an action of $\Gamma$ on a tree without fixed points, fixed ends or invariant geodesics, and we have $v_{g,\xi}=v_g/\|v_g\|_{L^2(g)}$ for this action.
\end{enumerate}
\end{lemma}
\begin{proof}
\textup{(i)} Let the action be $x\mapsto\varepsilon(\gamma)x+b(\gamma)$, and let $\R_\varepsilon$ be the flat real line bundle over $M$ with holonomy $\varepsilon$. By \cite[Section~6.1]{HWZ}, $v_{g,\xi}$ is, up to sign, the normalized $g$-harmonic representative of $[b]\in H^1(M;\R_\varepsilon)$. Hence $\cI_{g,\xi}$ extends to $\R_\varepsilon$ over $M$, and $D_{g,\xi}=\varnothing$.

\textup{(ii)} By \cite[Section~6.1]{HWZ}, $\xi$ is realized by a minimal action on a possibly incomplete tree $T_\xi$ that is not a line, with nonzero and non-abelian length function, and $v_{g,\xi}=v_g/\|v_g\|_{L^2(g)}$ for the equivariant harmonic map into the completion $\overline T_\xi$. The actions on $T_\xi$ and $\overline T_\xi$ have the same length function. Since it is nonzero, the action on $\overline T_\xi$ has no fixed point. Every point of $\overline T_\xi\setminus T_\xi$ is an endpoint of $\overline T_\xi$, so the two trees have the same ends and the same geodesic lines. By \cite[Theorem~2.1]{HWZ}, there is no fixed end. By minimality, an invariant geodesic would be all of $T_\xi$, but $T_\xi$ is not a line.
\end{proof}

\begin{proof}[Proof of Corollary~\ref{cor:ms-boundary}]
Let $\sE\subset\Mmet\times\bdX$ be the set of $(g,\xi)$ such that $\ord_pu_g\ge2$ for some $p\in D_{g,\xi}$, where $u_g$ is the harmonic map for the action in Lemma~\ref{lem:boundary-actions}\textup{(ii)}. For $(g,\xi)\notin\sE$, by Proposition~\ref{prop:clean-link} and Lemma~\ref{lem:local-to-global-graph}, $(v_{g,\xi},D_{g,\xi})$ has a tetrahedral graph singularity. By Proposition~\ref{prop:generic-exclusion}, for every $\xi$, the set $\{g:(g,\xi)\in\sE\}$ is meager in $\Mmet$. If $\sE$ has the Baire property, then by the Kuratowski--Ulam theorem \cite[Theorem~8.41]{Kechris}, for a residual set of $g$, the set $\{\xi:(g,\xi)\in\sE\}$ is meager in $\bdX$, and the corollary follows.

It remains to show that $\sE$ has the Baire property. The space $\Mmet$ is a Polish space, that is, separable and completely metrizable, and $\bdX$ is compact and metrizable \cite[Lemmas~2.2 and~6.4]{HWZ}. Put
\[
 Q(g,\xi):=v_{g,\xi}\otimes v_{g,\xi}\in C^0(M,\Sym^2T^*M).
\]
For fixed $g$, $Q(g,\cdot)$ is continuous by \cite[Theorem~1.1 and Proposition~3.5]{HWZ}. For fixed $\xi$, $Q(\cdot,\xi)$ is continuous by Hodge theory in case \textup{(i)} of Lemma~\ref{lem:boundary-actions}, and by Proposition~\ref{prop:fixed-action-continuity}\textup{(ii)} in case \textup{(ii)}. Hence $Q$ is Borel \cite[Lemma~4.51]{AliprantisBorder}.

We next show that $\{(g,\xi,p):p\in D_{g,\xi}\}$ is Borel. Let $\cP$ be the set of $q\in C^0(M,\Sym^2T^*M)$ with $q\ge0$ and $\operatorname{rank}q\le1$. For $q\in\cP$, the image of $q\colon TM\to T^*M$ is a line bundle $\img q$ over $\{q\ne0\}$, and for $q=Q(g,\xi)$, it is isomorphic to $\cI_{g,\xi}$. For a ball $B\subset M$, we put
\[
 \cO_B:=\bigl\{q\in\cP:\Hol_\gamma(\img q)=-1\text{ for some loop }\gamma\subset B\cap\{q\ne0\}\bigr\}.
\]
Let $q\in\cO_B$, and let $\gamma$ be such a loop. For $q'\in\cP$ close to $q$, we have $q'\ne0$ along $\gamma$, and $\img q'$ is close to $\img q$ along $\gamma$. Hence we have $\Hol_\gamma(\img q')=-1$, and $\cO_B$ is open in $\cP$. Let $\cB$ be a countable basis of balls in $M$. Then $p\in D_{g,\xi}$ if and only if $Q(g,\xi)\in\cO_B$ for every $B\in\cB$ with $p\in B$, and we have
\[
 \{(g,\xi,p):p\in D_{g,\xi}\}
 =\bigcap_{B\in\cB}\bigl(\{p\notin B\}\cup\{Q(g,\xi)\in\cO_B\}\bigr).
\]
Since $Q$ is Borel, each set on the right side is Borel.

For $r>0$, put
\[
 E_{g,\xi,p}(r):=\int_{B_r^g(p)}\tr_gQ(g,\xi)\dd V_g.
\]
The integral depends continuously on $(g,p)$ and $Q(g,\xi)$. Hence $E_{g,\xi,p}(r)$ is Borel in $(g,\xi,p)$. For $p\in D_{g,\xi}$, by \eqref{eq:scaling-ratio}, we have
\[
 \lim_{j\to\infty}\frac{E_{g,\xi,p}(2^{-j-1})}{E_{g,\xi,p}(2^{-j})}=2^{-(2\ord_pu_g+1)},
\]
and $\ord_pu_g\ge2$ if and only if this limit is at most $1/32$. Hence $\sE$ is the projection of a Borel subset of $\Mmet\times\bdX\times M$. Therefore, $\sE$ is analytic and has the Baire property \cite[Theorem~21.6]{Kechris}.
\end{proof}

\appendix
\section{Compactness and dependence on the metric}\label{app:compactness}

Here we prove the results of Section~\ref{sec:prelim} whose proofs were deferred, and a lemma on sections of finite energy.

\subsection{Sections of finite energy}\label{sec:capacity}

Let $Z:=Z_u$ and $\cI:=\cI_u$ for a nonconstant harmonic map $u\colon\Omega\to T$, or let $\Omega$ be a surface, $Z\subset\Omega$ a finite set and $\cI$ a flat real line bundle over $\Omega\setminus Z$. Let $H^1_0(\Omega\setminus Z;\cI)$ be the closure of $C_c^\infty(\Omega\setminus Z;\cI)$ in the $H^1$ norm. A section $f$ of $\cI$ is \emph{(Friedrichs) harmonic} on $\Omega$ if it is harmonic on $\Omega\setminus Z$ and $f,df\in L^2_{\loc}(\Omega)$. By density, a harmonic section $f$ on $\Omega$ satisfies
\[
 \int_\Omega\langle df,d\zeta\rangle_g\dd V_g=0
\]
for every $\zeta\in H^1_0(\Omega\setminus Z;\cI)$ with compact support in $\Omega$.

\begin{lemma}\label{lem:capacity}
\begin{enumerate}
\item If $f,df\in L^2(\Omega\setminus Z)$ and $f$ has compact support in $\Omega$, then $f\in H^1_0(\Omega\setminus Z;\cI)$.
\item Let $\sigma$ be a smooth positive definite symmetric endomorphism of $T^*\Omega$, and let $G\in L^2_{\loc}(\Omega)$ be an $\cI$-valued one-form. If $f$ is locally bounded on $\Omega$ and $\Div_g(\sigma\,df+G)=0$ on $\Omega\setminus Z$, then $df\in L^2_{\loc}(\Omega)$, and
\[
 \int_\Omega\langle\sigma\,df+G,d\zeta\rangle_g\dd V_g=0
\]
for every $\zeta\in H^1_0(\Omega\setminus Z;\cI)$ with compact support in $\Omega$.
\end{enumerate}
\end{lemma}
\begin{proof}
By \cite{Taubes,Zhang}, $Z_u$ has locally finite length. Hence, in both cases, $Z$ has zero $H^1$ capacity \cite[Theorem~2.27]{HKM}. So for every $K\Subset\Omega$ there are $\chi_j\in C^\infty(\Omega)$ with $0\le\chi_j\le1$, vanishing near $Z\cap K$, such that
\[
 \chi_j\to1\quad\text{on }K\setminus Z,\qquad \|d\chi_j\|_{L^2(K)}\to0.
\]

\textup{(i)} Truncating $|f|$, we may assume that $f$ is bounded. Take $K:=\supp f$. Then $\chi_jf\to f$ in $H^1$, and mollifying $\chi_jf$ gives \textup{(i)}.

\textup{(ii)} Let $\eta\in C_c^\infty(\Omega)$, take $K:=\supp\eta$, and put $\eta_j:=\eta\chi_j$. Testing the equation with $\eta_j^2f$, we obtain
\[
 \|\eta_j\,df\|_2\le
 C\bigl(\|\eta_jG\|_2+\|f\|_{L^\infty(\supp\eta)}\|d\eta_j\|_2\bigr).
\]
The right side is bounded in $j$, so $\eta\,df\in L^2$ by Fatou's lemma. The integral identity holds for $\zeta\in C_c^\infty(\Omega\setminus Z;\cI)$, and hence for every $\zeta$ in \textup{(ii)} by density.
\end{proof}

\subsection{Local compactness}\label{app:local-compactness}

By \cite[Theorem~5.12]{HWZ}, for a harmonic map $u$ for a metric $g$ and small $r$, we have
\begin{equation}\label{eq:local-gradient}
 \sup_{B_{r/2}^g(p)}|\nabla u|_g^2\le Cr^{-3}\int_{B_r^g(p)}|\nabla u|_g^2\dd V_g,
\end{equation}
where $C$ is locally uniform in $g$ and $p$.

We consider harmonic maps to different trees. The \emph{pullback pseudometric} of a map $u\colon\Omega\to T$ is
\[
 d_u(x,y):=d_T(u(x),u(y))\qquad(x,y\in\Omega).
\]
For maps $u_j\colon\Omega\to T_j$, we write $d_{u_j}\to d_u$ if the pullback pseudometrics $d_{u_j}$ converge to $d_u$ locally uniformly on $\Omega\times\Omega$.

\begin{lemma}\label{lem:pullback-compactness}
Let $g_j\to g$ smoothly on a domain $\Omega$, and let $u_j\colon(\Omega,g_j)\to T_j$ be harmonic maps to trees with $\sup_jE_{g_j}(u_j;\Omega')<\infty$ for every $\Omega'\Subset\Omega$.
\begin{enumerate}
\item After passing to a subsequence, there is a harmonic map $u$ from $(\Omega,g)$ to a tree such that the pullback pseudometrics $d_{u_j}$ converge to $d_u$, and
\[
 |\nabla u_j|_{g_j}^2\dd V_{g_j}\rightharpoonup|\nabla u|_g^2\dd V_g,\qquad
 v_{u_j}\otimes v_{u_j}\dd V_{g_j}\rightharpoonup v_u\otimes v_u\dd V_g
\]
weakly as measures on $\Omega$. If $d_{u_j}\to d_u$ for the original sequence, then both limits hold for the original sequence.
\item Suppose that $u$ is nonconstant, and let $p_j\to p$ in $\Omega$. Then, for the sequence in \textup{(i)}, we have $\limsup_{j\to\infty}\ord_{p_j}u_j\le\ord_pu$.
\end{enumerate}
\end{lemma}
\begin{proof}
\textup{(i)} By \eqref{eq:local-gradient}, the maps $u_j$ are uniformly Lipschitz on compact subsets of $\Omega$. Hence, by \cite[Proposition~3.7 and Theorem~3.11]{KS97}, after passing to a subsequence, there is a harmonic map $u$ from $(\Omega,g)$ such that the pullback pseudometrics $d_{u_j}$ converge to $d_u$, and the two weak limits in \textup{(i)} hold. By \cite[Section~3.1]{Sun}, the target of $u$ is a tree. By \cite[Sections~2.5--2.7]{BDM}, the measures $|\nabla u|_g^2\dd V_g$ and $v_u\otimes v_u\dd V_g$ are determined by $d_u$. Hence, if $d_{u_j}\to d_u$ for the original sequence, both limits hold for the original sequence.

\textup{(ii)} Fix a small $r>0$. By \textup{(i)} and the local Lipschitz bounds, we have $E_{u_j}(p_j,r)\to E_u(p,r)$. Since $d_{u_j}\to d_u$, we have $A_{u_j}(p_j,r)\to A_u(p,r)$, and $A_u(p,r)>0$ since $u$ is nonconstant near $p$. Hence $N_{u_j}(p_j,r)\to N_u(p,r)$. By \eqref{eq:frequency-monotone}, we have $\ord_{p_j}u_j\le e^{Cr^2}N_{u_j}(p_j,r)$, so
\[
 \limsup_j\ord_{p_j}u_j\le e^{Cr^2}N_u(p,r).
\]
Since $N_u(p,r)\to\ord_pu$ as $r\downarrow0$, we obtain \textup{(ii)}.
\end{proof}

\begin{lemma}\label{lem:differential-convergence}
Let $g_j$, $g$ and $u_j$ be as in Lemma~\ref{lem:pullback-compactness}, and let $u$ be a nonconstant harmonic map from $(\Omega,g)$ to a tree. Suppose that the pullback pseudometrics $d_{u_j}$ converge to $d_u$. Then the following hold.
\begin{enumerate}
\item $v_{u_j}\otimes v_{u_j}\to v_u\otimes v_u$ in $C^{\infty}$ on compact subsets of $\Omega\setminus Z_u$.
\item $|\nabla u_j|\to|\nabla u|$ and $v_{u_j}\otimes v_{u_j}\to v_u\otimes v_u$ locally uniformly on $\Omega$.
\end{enumerate}
\end{lemma}
\begin{proof}
\textup{(i)} Let $K\subset\Omega\setminus Z_u$ be compact. If $K$ meets $Z_{u_j}$ infinitely often, we may pass to a subsequence and take $p_j\in K\cap Z_{u_j}$ with $p_j\to p\in K$. Since $p\notin Z_u$, we have $\ord_pu = 1$, whereas $\ord_{p_j}u_j \ge 1 + \delta_0$ by \eqref{eq:order-gap}. This contradicts Lemma~\ref{lem:pullback-compactness}\textup{(ii)}. Hence $K \cap Z_{u_j} = \varnothing$ for all large $j$.

Apply this to the closure of a ball $B$ with $\overline{B} \subset \Omega \setminus Z_u$. Trivializing $\cI_{u_j}$ on $B$, we have $v_{u_j} = dF_j$ for a harmonic function $F_j$. Fix $x_B \in B$ and require $F_j(x_B) = 0$. Then $F_j$ is bounded on $B$ by the Lipschitz estimate. By elliptic estimates, every subsequence has a further subsequence with $F_j\to F$ in $C^\infty_{\loc}(B)$.

On $B$, we have $v_{u_j}\otimes v_{u_j}=dF_j\otimes dF_j$. Hence, by Lemma~\ref{lem:pullback-compactness}\textup{(i)}, we have $dF_j\otimes dF_j\dd V_{g_j}\rightharpoonup v_u\otimes v_u\dd V_g$ on $B$. Thus $dF \otimes dF = v_u \otimes v_u$ for any choice of subsequence. This proves $v_{u_j} \otimes v_{u_j} \to v_u \otimes v_u$ in $C^\infty_{\loc}(B)$. A finite covering of $K$ gives \textup{(i)}.

\textup{(ii)} Let $x_j\to x$ in $\Omega$. Since the limits are continuous, it suffices to prove the convergence at $x_j$. If $x\notin Z_u$, this follows from \textup{(i)}. Let $x\in Z_u$. For small $r>0$, by \eqref{eq:local-gradient} and Lemma~\ref{lem:pullback-compactness}\textup{(i)}, we have
\[
 \limsup_{j\to\infty}|\nabla u_j|^2(x_j)
 \le Cr^{-3}\int_{B_{2r}^g(x)}|\nabla u|^2\dd V_g.
\]
Since $|\nabla u|$ is continuous and vanishes at $x$, letting $r\downarrow0$, we obtain $|\nabla u_j|(x_j)\to0$. As $|v_{u_j}\otimes v_{u_j}|=|\nabla u_j|^2$, this proves \textup{(ii)}.
\end{proof}

\begin{lemma}[{cf.\ \cite[Theorem~3.2]{Sun}}]\label{lem:normalized-pullback}
Let $g_j\to g$ be as in Lemma~\ref{lem:normalized-compactness}, and let $u_j\colon(B_1,g_j)\to T_j$ be harmonic maps to trees, defined near $\overline B_1$, with $A_{u_j}(0,1)=1$ and $N_{u_j}(0,1)\le\Lambda$. Then, after passing to a subsequence, there is a nonconstant harmonic map $u$ from $(B_1,g)$ to a tree such that the pullback pseudometrics $d_{u_j}$ converge to $d_u$.
\end{lemma}
\begin{proof}
Since $A_{u_j}(0,1)=1$, we have $E_{u_j}(0,1)=N_{u_j}(0,1)\le\Lambda$. Hence, by Lemma~\ref{lem:pullback-compactness}\textup{(i)}, after passing to a subsequence, there is a harmonic map $u$ from $(B_1,g)$ to a tree with $d_{u_j}\to d_u$. It remains to show that $u$ is nonconstant. Put $f_j:=d_{T_j}(u_j,u_j(0))$. Then $|df_j|_{g_j}\le|\nabla u_j|_{g_j}$, and the normalization $A_{u_j}(0,1)=1$ is the first of the identities
\[
 \int_{\partial B_1}f_j^2\dd S_{g_j}=1,\qquad
 \int_{B_1}|df_j|_{g_j}^2\dd V_{g_j}\le E_{u_j}(0,1)\le\Lambda.
\]
By the Poincar\'e inequality, $f_j$ is bounded in $H^1(B_1)$. After passing to a subsequence, we have $f_j\rightharpoonup f$ in $H^1(B_1)$, and $f=d_T(u,u(0))$ since $d_{u_j}\to d_u$. Since the trace map $H^1(B_1)\to L^2(\partial B_1)$ is compact, we obtain $\int_{\partial B_1}|\Tr f|^2\dd S_g=1$. Hence $u$ is nonconstant.
\end{proof}

\begin{proof}[Proof of Proposition~\ref{prop:compactness}]
On each compact subset, the maps $u_j$ stay within bounded distance of a fixed point of $T$. Contracting towards this point in Caccioppoli's inequality gives local energy bounds uniform in $j$. Since $u_j\to u$ locally uniformly, the pullback pseudometrics $d_{u_j}$ converge to $d_u$. Then \textup{(i)} and \textup{(ii)} follow from Lemma~\ref{lem:differential-convergence}, and \textup{(iii)} follows from Lemma~\ref{lem:pullback-compactness}\textup{(ii)}.
\end{proof}

\begin{proof}[Proof of Lemma~\ref{lem:normalized-compactness}]
By Lemma~\ref{lem:normalized-pullback}, after passing to a subsequence, there is a nonconstant harmonic map $u'$ from $(B_1,g)$ to a tree such that the pullback pseudometrics $d_{u_j}$ converge to $d_{u'}$. By \eqref{eq:local-gradient}, the maps $u_j$ are uniformly Lipschitz on compact subsets of $B_1$. Since $u_j(0)=o$ and $\Sigma_N$ is proper, by the Arzel\`a--Ascoli theorem, after passing to a subsequence, $u_j$ converges locally uniformly to a map $u\colon B_1\to\Sigma_N$. Then we have $d_u=d_{u'}$, so $u$ is harmonic and nonconstant.
\end{proof}

\subsection{Lipschitz dependence on the metric}\label{app:fixed-action-continuity}

\begin{lemma}\label{lem:weighted-distance}
Fix a metric $g_0$ on $\Omega$. For a coefficient matrix $\sigma$ relative to $g_0$, write $L_\sigma f := \Div_{g_0}(\sigma\,df)$. Suppose $u, w\colon\Omega \to T$ are harmonic for $g(\sigma')$ and $g(\sigma)$, respectively, and let $\ell := d_T(u, w)$.
\begin{enumerate}
\item There exists a measurable one-form $J$ on $\Omega$ with $J = 0$ on $\{\ell = 0\}$ such that for every $x$ with $\ell(x) > 0$ and every interior point $y$ of $[u(x), w(x)]$ we have
\[
 J = (\sigma-\sigma')\,d \bigl(d_T(u, y)\bigr) \quad\text{near }x.
\]
Moreover,
\[
 |J| \le \|\sigma-\sigma'\|\,|\nabla u|, \qquad
 L_\sigma\ell \ge \Div_{g_0}J
 \quad\text{weakly on }\{\ell > 0\}.
\]
\item \textup{(\cite[Lemma~5.3]{GS})} If $\sigma = \sigma'$, then $L_\sigma\ell \ge 0$ weakly on $\Omega$.
\end{enumerate}
\end{lemma}
\begin{proof}
Let $y$ be an interior point of the segment joining $u(x_0)$ and $w(x_0)$, where $\ell(x_0) > 0$. The components of $T \setminus \{y\}$ containing these two points are open and disjoint. Consequently the segment joining $u(x)$ and $w(x)$ still passes through $y$ for $x$ near $x_0$, and we have
\[
 \ell=d_T(u,y)+d_T(w,y)\quad\text{near }x_0.
\]
Since the distance to a point of a tree is convex, we have $L_{\sigma'}d_T(u, y)\ge 0$ and $L_\sigma d_T(w, y)\ge 0$. Since $L_\sigma=L_{\sigma'}+\Div_{g_0}((\sigma-\sigma')d)$, we obtain, near $x_0$,
\[
 L_\sigma\ell \ge
 \Div_{g_0} \bigl((\sigma-\sigma')d(d_T(u, y))\bigr).
\]
The differential on the right does not depend on $y$. In fact, for two interior points $y, y'$ of $[u(x_0), w(x_0)]$, the order in which they occur on $[u(x), w(x)]$ is the same for all $x$ near $x_0$. For $x$ near $x_0$,
\[
 d_T(u(x),y)-d_T(u(x),y')=\pm d_T(y,y').
\]
Hence $d(d_T(u,y))=d(d_T(u,y'))$. We define $J$ to be $(\sigma-\sigma')d(d_T(u,y))$ if $\ell>0$, and zero otherwise. As $|d(d_T(u,y))|\le|\nabla u|$, we obtain \textup{(i)}.
\end{proof}

By \cite[Theorem~5.19 and its proof]{HWZ}, a $\rho$-equivariant map is harmonic if and only if it minimizes $E_g$ among $\rho$-equivariant maps in $W^{1,2}_{\loc}$.

\begin{lemma}\label{lem:coincidence}
Let $g\in\Mmet$, and let $w\colon\tM\to T$ be a continuous $\rho$-equivariant map. Then $\min_Md_T(u_g,w)=0$.
\end{lemma}
\begin{proof}
Put $u:=u_g$ and $\ell:=d_T(u,w)$, and suppose that $\min_M\ell>0$. Let $0<2c<\min_M\ell$, and let $u_c(x)$ be the point of $[u(x),w(x)]$ with $d_T(u(x),u_c(x))=c$. Then $u_c$ is $\rho$-equivariant.

Fix $x_0$, and let $y$ be the midpoint of $[u(x_0),w(x_0)]$. For $x$ near $x_0$, we have $y\in[u(x),w(x)]$ and $d_T(u(x),y)>c$. Hence $u_c(x)=\pi_y(u(x))$, where $\pi_y\colon T\to T$ is given on every segment issuing from $y$ by $t\mapsto(t-c)_+$ in arclength. The map $\pi_y$ is $1$-Lipschitz, so $|\nabla u_c|\le|\nabla u|$ almost everywhere. Therefore, we have $E_g(u_c)\le E_g(u)$, and $u_c$ is harmonic. Since $d_T(u,u_c)=c>0$, this contradicts the uniqueness of $u$.
\end{proof}

\begin{proof}[Proof of Proposition~\ref{prop:fixed-action-continuity}\textup{(i)}]
Let $\cU$ be a small neighborhood of $g_0$. For any $g'\in\cU$, by minimality we have
\[
 E_{g'}(u_{g'})\le E_{g'}(u_{g_0})\le C E_{g_0}(u_{g_0}).
\]
The energy on each lift of an evenly covered ball is bounded by this constant. Since $M$ is compact, by \eqref{eq:local-gradient} we have $|\nabla u_{g'}|\le C$ uniformly for $g'\in\cU$.

For $g',g''\in\cU$, let $u:=u_{g'}$, $w:=u_{g''}$ and $\ell:=d_T(u,w)$. By Lemma~\ref{lem:coincidence}, we have $\min_M\ell=0$. Denote by $\sigma',\sigma$ the coefficients of $g',g''$ with respect to $g_0$, and let $J$ be the one-form of Lemma~\ref{lem:weighted-distance}\textup{(i)}. Since $\sigma,\sigma'$ are pulled back from $M$ and $d_T(u(\gamma z),\gamma y)=d_T(u(z),y)$ for $\gamma\in\Gamma$, we have $\gamma^*J=J$. We still denote by $J$ the induced one-form on $M$. By Lemma~\ref{lem:weighted-distance}\textup{(i)} and the gradient bound we have
\[
 L_\sigma\ell\ge\Div_{g_0}J\quad\text{on }\{\ell>0\},
 \qquad \|J\|_\infty\le C\|\sigma-\sigma'\|_\infty.
\]
Let $b$ be the weak solution of
\[
 L_\sigma b=\Div_{g_0}J,\qquad \int_M b\dd V_{g_0}=0.
\]
By elliptic estimates and $W^{1, 4}(M)\hookrightarrow C^0(M)$,
\[
 \osc_M b \le C\|b\|_{W^{1, 4}}
 \le C\|J\|_{L^4} \le C\|\sigma-\sigma'\|_\infty.
\]
It remains to bound $\ell$ by the oscillation of $b$. On $\{\ell > 0\}$ we have $L_\sigma(\ell-b)\ge 0$, while on the nonempty set $\{\ell = 0\}$ we have $\ell-b \le-\min_Mb$. By the weak maximum principle, $\ell \le b-\min_Mb$ on $M$. We conclude that
\[
 \|\ell\|_\infty \le \osc_M b
 \le C\|\sigma-\sigma'\|_\infty \le C\|g'-g''\|_{C^0(g_0)},
\]
which is \eqref{eq:tree-endpoint-bound}.
\end{proof}

\subsection{Maps into a fixed subtree}\label{app:subtree-confinement}

\begin{proof}[Proof of Corollary~\ref{cor:exact-trapping}]
Let $B'\Subset B$, and suppose that, along a subsequence, there are $x_j\in B'$ with $u_j(x_j)\notin X$ and $x_j\to x\in\overline{B'}$. Since the normal rescalings of a metric converge to $\geuc$ locally uniformly, there is $r_0>0$ such that, for large $j$ and $0<s\le r_0$, we have $\overline B_{2s}^{g_j}(x_j)\subset B$, and the normal rescalings of $g_j$ at $x_j$ by $s$ are defined near $\overline B_1$ and form a smoothly precompact family. For $0<s\le r_0$, we put
\[
 A_j(s) := A_{u_j}(x_j,s), \qquad N_j(s) := N_{u_j}(x_j,s).
\]
Since $u_j\to u$ locally uniformly and $u$ is nonconstant, we have $A_j(r_0)\to A_u(x,r_0)>0$. By Proposition~\ref{prop:compactness}\textup{(i)}, the energies $E_{u_j}(x_j,r_0)$ are bounded. Hence $N_j(r_0)$ is bounded, and by \eqref{eq:frequency-monotone}, there is $\Lambda<\infty$ such that $N_j(s)\le\Lambda$ for large $j$ and $0<s\le r_0$.

Let $y_j$ be the point of $X$ nearest to $u_j(x_j)$, and let $C_j$ be the component of $T\setminus\{y_j\}$ that contains $u_j(x_j)$. Put $b_j:=d_T(u_j,T\setminus C_j)$. Since $T\setminus C_j$ is closed and convex, $b_j$ is nonnegative and subharmonic. Since $X\subset T\setminus C_j$, we have $b_j\le d_T(u_j,X)$. Let $z$ be a point with $b_j(z)>0$. Then we have $u_j(z)\in C_j$, and hence $b_j(z)=d_T(u_j(z),y_j)$. Since $b_j(x_j)=d_T(u_j(x_j),y_j)$, by the triangle inequality, we obtain
\begin{equation}\label{eq:component-distance}
 d_T(u_j(z),u_j(x_j))\le b_j(z)+b_j(x_j).
\end{equation}

For $0<s\le r_0$, we define
\[
 H_j(s):=\frac{\sup_{B_s^{g_j}(x_j)}b_j}{A_j(s)}.
\]
Since $u(B)\subset X$ and $u_j\to u$ locally uniformly, we have $H_j(r_0)\to0$. For fixed $j$, the function $H_j$ is continuous. Since $b_j(x_j)>0$ and $A_j(s)\to0$ as $s\downarrow0$, we have $H_j(s)\to\infty$. Hence $H_j$ attains its minimum at some $s_j\in(0,r_0]$, and we have
\begin{equation}\label{eq:minimal-scale}
 0<H_j(s_j)\le H_j(r_0)\longrightarrow0,\qquad H_j(s_j)\le H_j(s_j/4).
\end{equation}

Let $w_j(z):=u_j(\exp_{x_j}^{g_j}(s_jz))$, with the distance of $T$ divided by $A_j(s_j)$, and let $\widetilde b_j(z):=b_j(\exp_{x_j}^{g_j}(s_jz))/A_j(s_j)$. The map $w_j$ is harmonic for the normal rescaling of $g_j$ at $x_j$ by $s_j$, with
\[
 A_{w_j}(0,1)=1,\qquad N_{w_j}(0,1)=N_j(s_j)\le\Lambda.
\]
After passing to a subsequence, the rescaled metrics converge smoothly near $\overline B_1$. By Lemma~\ref{lem:normalized-pullback}, after passing to a further subsequence, there is a nonconstant harmonic map $w$ from $B_1$ to a tree such that the pullback pseudometrics $d_{w_j}$ converge to $d_w$. Then $A_{w_j}(0,1/4)\to A_w(0,1/4)$. If $A_w(0,1/4)=0$, then the subharmonic function $d(w,w(0))^2$ vanishes on $\partial B_{1/4}$. By the maximum principle, $w$ is constant on $B_{1/4}$, and hence on $B_1$ by \cite[Proposition~3.4]{GS}, a contradiction. Hence $A_w(0,1/4)>0$.

Now we consider the set $\{\widetilde b_j>0\}$. By \eqref{eq:component-distance}, in the rescaled tree, we have
\[
 d(w_j(z),w_j(0))\le\widetilde b_j(z)+\widetilde b_j(0)\le2H_j(s_j)
 \qquad\text{if }z\in B_1,\ \widetilde b_j(z)>0.
\]
Every fiber of $w$ has volume zero, since $Z_w$ has locally finite length and the fiber is a smooth surface off $Z_w$. For $z\in\overline B_{1/2}$ with $w(z)\ne w(0)$, we have $\widetilde b_j(z)=0$ for large $j$. Hence we have
\[
 \vol\bigl(\{\widetilde b_j>0\}\cap B_{1/2}\bigr)\longrightarrow0.
\]

By the definition of $H_j$, we have
\[
 \sup_{B_1}\widetilde b_j=H_j(s_j),\qquad
 \sup_{B_{1/4}}\widetilde b_j=A_{w_j}(0,1/4)\,H_j(s_j/4).
\]
The function $\widetilde b_j$ is nonnegative and subharmonic for the rescaled metric. By the submean inequality, with a constant $C$ independent of $j$, we have
\[
 \sup_{B_{1/4}}\widetilde b_j
 \le C\int_{B_{1/2}}\widetilde b_j\dd V
 \le C\vol\bigl(\{\widetilde b_j>0\}\cap B_{1/2}\bigr)\sup_{B_1}\widetilde b_j.
\]
By \eqref{eq:minimal-scale}, we have $\sup_{B_1}\widetilde b_j=H_j(s_j)\le H_j(s_j/4)$. Since $\sup_{B_{1/4}}\widetilde b_j=A_{w_j}(0,1/4)\,H_j(s_j/4)$ and $H_j(s_j/4)>0$, we conclude
\[
 A_{w_j}(0,1/4)\le C\vol\bigl(\{\widetilde b_j>0\}\cap B_{1/2}\bigr)\longrightarrow0,
\]
which contradicts $A_{w_j}(0,1/4)\to A_w(0,1/4)>0$.
\end{proof}

\section{An example with two tetrahedral points}\label{app:tetrahedral-example}

In this appendix, we prove the following theorem. It shows that the four-valent vertices in Theorem~\ref{thm:main} cannot be removed by a generic choice of metric.

\begin{theorem}\label{thm:tetrahedral-example}
Let $M=(S^1\times S^2)\#(S^1\times S^2)$, and let $T$ be the Cayley tree of $F_2=\pi_1(M)$. Then there is a metric $g_0\in\Mmet$ such that, for every $g\in\Mmet$ sufficiently close to $g_0$, the set $D_g$ is a finite embedded graph with exactly two vertices, and both are tetrahedral points.
\end{theorem}

\subsection{An equivariant harmonic map to the Cayley tree of \texorpdfstring{$F_2$}{F2}}\label{app:cayley-map}

Let $S^3\subset\R^4$ be the round sphere, and let $e_1,\dots,e_4$ be the coordinate vectors. For $1\le i\le4$, the \emph{chamber} $C_i$ is the set of points whose $i$th coordinate is the largest, that is,
\[
 C_i:=\{x\in S^3:x_i\ge x_k\text{ for all }k\}.
\]
For $i\ne k$, the set $C_i\cap C_k$ lies in the great sphere $\{x_i=x_k\}$, and we call it a \emph{wall}. Three chambers meet along $L_i:=\bigcap_{k\ne i}C_k$, which is a great semicircle from $p_+$ to $p_-$, where
\[
 p_\pm:=\pm\tfrac12(1,1,1,1)
\]
are the two points that lie on all four chambers. Put $L:=L_1\cup\dots\cup L_4$.

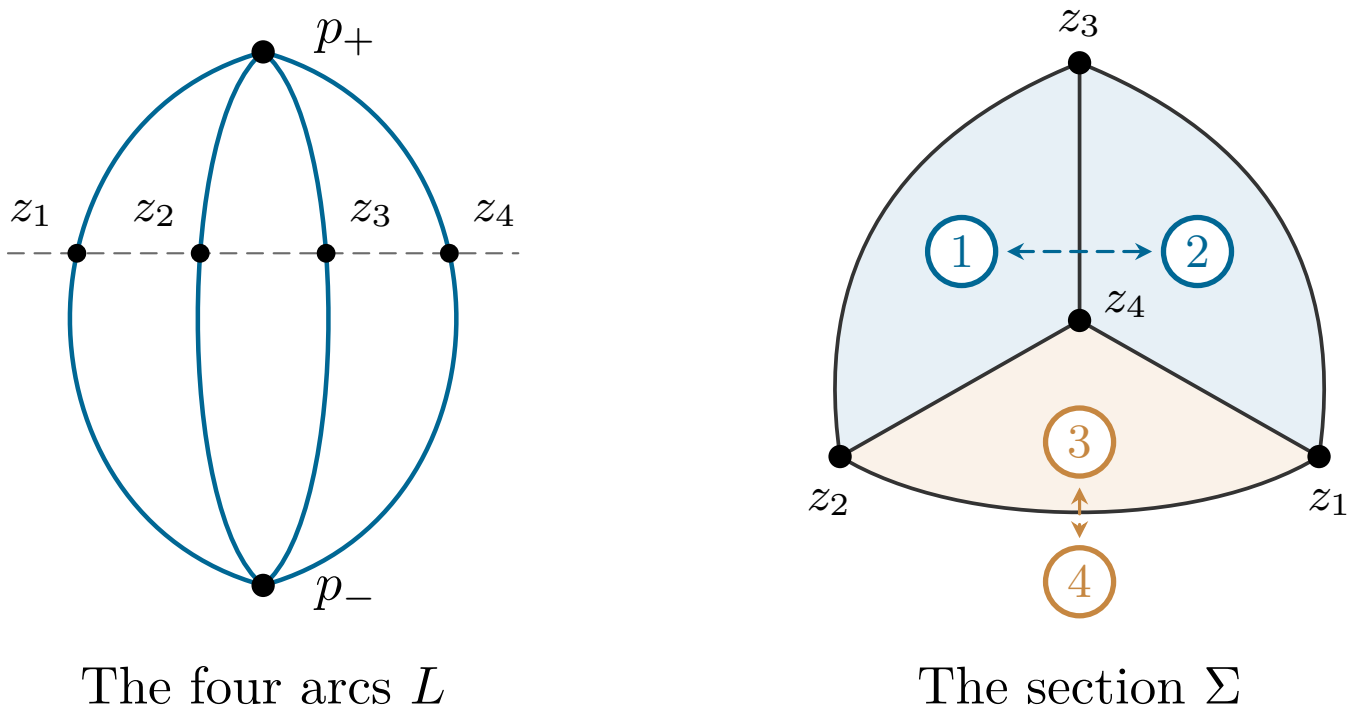
\begin{figure}[!htb]
\centering
\begin{tikzpicture}[
 x=1.2cm,y=1.2cm,line cap=round,line join=round,font=\small,
 dot/.style={circle,fill=black,inner sep=1.55pt},
 seam/.style={line width=.85pt,MidnightBlue},
 wall/.style={line width=.7pt,black!80},
 mark/.style={circle,inner sep=0pt,minimum size=4.5mm,fill=white,
     draw=#1,text=#1,line width=1pt,font=\footnotesize},
 map/.style={-{Stealth[length=4.2pt,width=4.2pt]},line width=.6pt},
 glue/.style={{Stealth[length=3.2pt,width=3.2pt]}-{Stealth[length=3.2pt,width=3.2pt]},
     densely dashed,line width=.6pt,#1},
 arm/.style={line width=1.15pt,#1},
 sub/.style={font=\footnotesize,inner sep=1pt}]
 \colorlet{ca}{MidnightBlue}
 \colorlet{cb}{BurntOrange!76!black}
 \begin{scope}
  \coordinate (P) at (0,1.47);
  \coordinate (N) at (0,-1.47);
  \foreach \i/\b in {1/-1.42,2/-.48,3/.48,4/1.42}{
   \draw[seam] (P)..controls (\b,1.08) and (\b,-1.08)..(N)
     coordinate[pos=.405] (l\i);
  }
  \draw[black!58,densely dashed] ($(l1)+(-.38,0)$)--($(l4)+(.38,0)$);
  \foreach \i/\x in {1/-.25,2/-.25,3/.25,4/.25}{
   \node[dot,inner sep=1.25pt] at (l\i) {};
   \node[sub] at ($(l\i)+(\x,.22)$) {$z_{\i}$};
  }
  \node[dot] at (P) {};
  \node[dot] at (N) {};
  \node at (.46,1.55) {$p_+$};
  \node at (.46,-1.52) {$p_-$};
  \node at (0,-2.02) {The four arcs $L$};
 \end{scope}
 \begin{scope}[xshift=5.4cm]
  \coordinate (z1) at (1.32,-.76);
  \coordinate (z2) at (-1.32,-.76);
  \coordinate (z3) at (0,1.41);
  \coordinate (z4) at (0,-.01);
  \fill[ca!6] (z2) ..controls (-1.49,.42) and (-.87,1.06).. (z3)
             ..controls (.87,1.06) and (1.49,.42).. (z1) -- (z4) -- cycle;
  \fill[cb!8] (z1) ..controls (.65,-1.17) and (-.65,-1.17).. (z2)--(z4)--cycle;
  \draw[wall] (z2) ..controls (-1.49,.42) and (-.87,1.06).. (z3)
             ..controls (.87,1.06) and (1.49,.42).. (z1)
             ..controls (.65,-1.17) and (-.65,-1.17).. (z2);
  \foreach \i in {1,2,3} \draw[wall] (z\i)--(z4);
  \foreach \i in {1,2,3,4} \node[dot] at (z\i) {};
  \foreach \i/\dx/\dy in {1/.06/-.25,2/-.06/-.25,3/0/.22,4/.255/.09}
    \node[sub] at ($(z\i)+(\dx,\dy)$) {$z_{\i}$};
  \draw[glue=ca] (-.40,.37)--(.40,.37);
  \draw[glue=cb] (0,-.93)--(0,-1.21);
  \node[mark=ca] at (-.65,.37) {$1$};
  \node[mark=ca] at (.65,.37) {$2$};
  \node[mark=cb] at (0,-.68) {$3$};
  \node[mark=cb] at (0,-1.45) {$4$};
  \node at (0,-2.02) {The section $\Sigma$};
 \end{scope}
\end{tikzpicture}
\caption{Left: the four arcs $L_i$ from $p_+$ to $p_-$. The dashed line marks the sphere $\Sigma:=\{\sum_kx_k=1\}\subset S^3$, which contains $e_1,\dots,e_4$ and meets $L_i$ at $z_i:=p_+-e_i$. Right: the sphere $\Sigma$. The disk labeled $i$ is $K_i\cap\Sigma$, the region around it is $W_i\cap\Sigma$, and $W_4\cap\Sigma$ is the outer region. The dashed arrows indicate the gluing of $\partial K_1$ to $\partial K_2$ and of $\partial K_3$ to $\partial K_4$.}
\label{fig:chambers}
\end{figure}

Let $K_i$ be small congruent closed balls about $e_i\in\Int C_i$. We remove their interiors from $S^3$ and denote the result by $W$. Put $W_i:=W\cap C_i$. We choose a metric on $W$ that is invariant under permutations of the coordinates, round near the walls, and a product near $\partial W$. We glue $\partial K_1$ to $\partial K_2$ by the transposition $(12)$, and $\partial K_3$ to $\partial K_4$ by $(34)$. This gives
\[
 M=(S^1\times S^2)\#(S^1\times S^2)
\]
with a smooth metric $g_0$. Then $\pi_1(M)$ is the free group $F_2=\langle a,b\rangle$, where $a$ crosses from $W_1$ to $W_2$ and $b$ crosses from $W_3$ to $W_4$. See Figure~\ref{fig:chambers}.

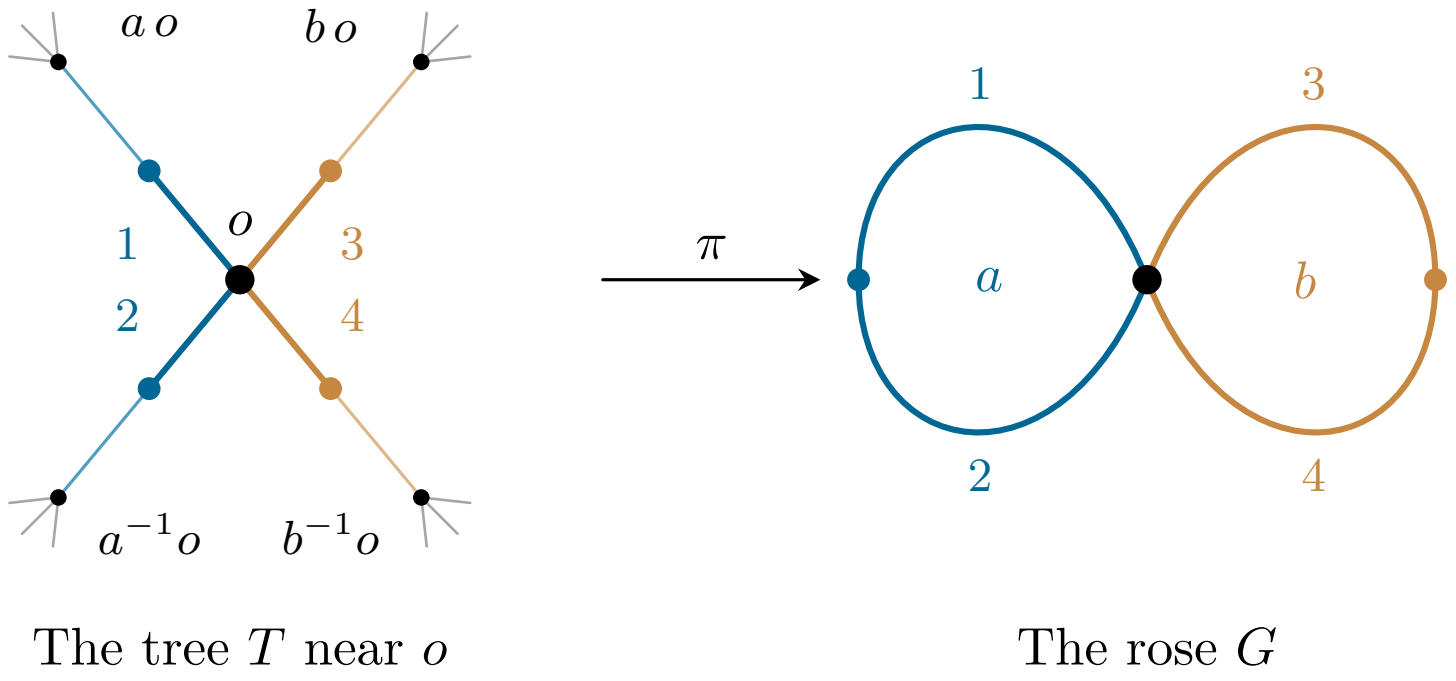
\begin{figure}[!htb]
\centering
\begin{tikzpicture}[
 x=1.2cm,y=1.2cm,line cap=round,line join=round,font=\small,
 dot/.style={circle,fill=black,inner sep=1.55pt},
 seam/.style={line width=.85pt,MidnightBlue},
 wall/.style={line width=.7pt,black!80},
 mark/.style={circle,inner sep=0pt,minimum size=4.5mm,fill=white,
     draw=#1,text=#1,line width=1pt,font=\footnotesize},
 map/.style={-{Stealth[length=4.2pt,width=4.2pt]},line width=.6pt},
 glue/.style={{Stealth[length=3.2pt,width=3.2pt]}-{Stealth[length=3.2pt,width=3.2pt]},
     densely dashed,line width=.6pt,#1},
 arm/.style={line width=1.15pt,#1},
 sub/.style={font=\footnotesize,inner sep=1pt}]
 \colorlet{ca}{MidnightBlue}
 \colorlet{cb}{BurntOrange!76!black}
 \begin{scope}[xshift=0cm]
  \foreach \i/\sx/\sy/\col/\lab in {1/-1/1/ca/{a\,o},2/-1/-1/ca/{a^{-1}o},3/1/1/cb/{b\,o},4/1/-1/cb/{b^{-1}o}}{
   \coordinate (m\i) at (\sx*.5,\sy*.6);
   \coordinate (n\i) at (\sx*1.0,\sy*1.2);
   \draw[line width=.6pt,\col!55] (m\i)--(n\i);
   \foreach \ex/\ey in {.27/.03,.03/.27,.2/.2}
     \draw[line width=.5pt,black!35] (n\i)--++(\sx*\ex,\sy*\ey);
   \draw[arm=\col] (0,0)--(m\i);
   \fill[\col] (m\i) circle (2.15pt);
   \node[dot,inner sep=1.1pt] at (n\i) {};
   \node[text=\col,sub] at (\sx*.62,\sy*.2) {$\i$};
   \node[sub] at (\sx*.5,\sy*1.4) {$\lab$};
  }
  \node[dot,inner sep=1.95pt] at (0,0) {};
  \node at (0,.31) {$o$};
  \node at (0,-2.02) {The tree $T$ near $o$};
 \end{scope}
 \draw[map] (2.0,0)--node[above] {$\pi$} (3.2,0);
 \begin{scope}[xshift=6.0cm]
  \foreach \s/\c/\g/\first/\second in {-1/ca/a/1/2,1/cb/b/3/4}{
   \begin{scope}[xscale=\s]
    \draw[arm=\c] (0,0)..controls (.48,1.22) and (1.59,1.02)..(1.59,0)
                  ..controls (1.59,-1.02) and (.48,-1.22)..(0,0);
    \fill[\c] (1.59,0) circle (2.15pt);
    \node[text=\c] at (.87,0) {$\g$};
    \node[text=\c,sub] at (.92,1.08) {$\first$};
    \node[text=\c,sub] at (.92,-1.08) {$\second$};
   \end{scope}
  }
  \node[dot,inner sep=1.95pt] at (0,0) {};
  \node at (0,-2.02) {The rose $G$};
 \end{scope}
\end{tikzpicture}
\caption{The map $H$ sends the walls to $o$ and $W_i$ onto the half-edge labeled $i$, and it sends $\partial K_i$ to the midpoint of an edge of $T$. The covering map $\pi$ sends the half-edges labeled $1$ and $2$ onto the loop $a$, and those labeled $3$ and $4$ onto the loop $b$.}
\label{fig:chambers-to-tree}
\end{figure}

Let $T$ be the Cayley tree of $F_2$ with edges of length one. It is the universal cover of the rose $G=a\vee b$, and we write $\pi\colon T\to G$ for the covering map. The action of $F_2$ on $T$ has no fixed point, no fixed end and no invariant geodesic, so the harmonic map $u_{g_0}\colon\tM\to T$ is defined. Let $o\in T$ be a vertex, and let $\gamma_i\colon[0,\tfrac12]\to T$, $1\le i\le4$, parametrize by arclength the half-edges from $o$ in the directions $a,a^{-1},b,b^{-1}$. Let $h_i$ be the solution of
\[
 \Delta h_i=0\ \text{ in }W_i,\qquad h_i=0\ \text{ on }\partial C_i,\qquad
 h_i=\tfrac12\ \text{ on }\partial K_i,
\]
and define $H\colon W\to T$ by $H:=\gamma_i\circ h_i$ on $W_i$. Then $H=o$ on the walls. Since $\pi\circ\gamma_1$ and $\pi\circ\gamma_2$ have the same endpoint, and so do $\pi\circ\gamma_3$ and $\pi\circ\gamma_4$, the map $\pi\circ H$ descends to a map $M\to G$. This map induces the identity on $F_2$, so it lifts to an $F_2$-equivariant map $u\colon\tM\to T$. See Figure~\ref{fig:chambers-to-tree}.

\begin{proposition}\label{prop:cayley-lift}
We have $u=u_{g_0}$. Moreover, away from the preimage of $L$, the map $u$ takes values locally in a geodesic.
\end{proposition}
\begin{proof}
We first show that, away from the preimage of $L$, the map $u$ takes values locally in a geodesic and is harmonic. In the interior of $W_i$, this holds since $h_i$ is harmonic. Near a wall $C_i\cap C_k$, the image of $u$ lies in a geodesic, and the arclength coordinate of $u$ is $h_i$ on $C_i$ and $-h_k$ on $C_k$. The transposition $(ik)$ is an isometry of $W$ that fixes the wall, and we have $h_k\circ(ik)=h_i$. Hence the arclength coordinate is the odd reflection of $h_i$ across the wall, and it is harmonic. Near the sphere $\partial K_1=\partial K_2$ in $M$, the arclength coordinate is $h_1-\tfrac12$ on $W_1$ and $\tfrac12-h_2$ on $W_2$, which is again an odd reflection. The same holds near $\partial K_3=\partial K_4$.

It remains to show that $u=u_{g_0}$. The function $\ell:=d_T(u,u_{g_0})$ is invariant under $F_2$, and we regard it as a function on $M$. By Lemma~\ref{lem:weighted-distance}\textup{(ii)}, $\ell$ is subharmonic on $M\setminus L$. Since $\ell$ is bounded and $L$ has zero $H^1$ capacity, $\ell$ is subharmonic on $M$, and hence constant. By Lemma~\ref{lem:coincidence}, this constant is $0$.
\end{proof}

\begin{proposition}\label{prop:cayley-seed}
We have $S_{g_0}=D_{g_0}=L$. At the interior points of the arcs $L_i$, the map $u$ has order $3/2$, and $v_{g_0}$ has tangent cone $\vnd$. At $p_\pm$, the map $u$ has order $\atet$, and $v_{g_0}$ has tangent cone $\vTW$.
\end{proposition}
\begin{proof}
We work on a lift of $W$ on which $u=H$. Let $R_k$ be the open branch at $o$ that contains $\gamma_k((0,\tfrac12])$. By the definition of $H$, we have $u=o$ on the walls. By the strong maximum principle, we have $h_k>0$ in the interior of $W_k$, and hence $u$ maps the interior of $W_k$ into $R_k$. Since the balls $K_i$ are disjoint from $L$, we have $W_k=C_k$ near $L$.

We first describe the chambers near a point $x\in L$. Let $S^2$ be the unit sphere in $T_xS^3$. Since the metric is round near $x$, for small $y\in T_xS^3$, the exponential map could be written explicitly as
\[
 \exp_x(y)=(\cos|y|)\,x+\frac{\sin|y|}{|y|}\,y.
\]
Hence, if $x_k=x_j$, then $(\exp_xy)_k>(\exp_xy)_j$ if and only if $y_k>y_j$.

Let $x$ be an interior point of $L_i$. Then we have $x_k=x_j>x_i$ for $j,k\ne i$, and $x$ lies in the three chambers $C_k$, $k\ne i$. Hence, for small $y$, we have $\exp_x(y)\in\Int C_k$ if and only if $y$ lies in the open cone
\[
 V_k:=\{y\in T_xS^3:y_k>y_j\text{ for }j\ne i,k\}.
\]
A tangent vector of $L_i$ at $x$ has equal coordinates $y_j$, $j\ne i$. Hence we could write $V_k=T_xL_i\times\Lambda_k$, where $\Lambda_k$ is a sector in the plane $(T_xL_i)^\perp$. The permutations of the coordinates $j\ne i$ are isometries that fix $x$ and permute the sectors $\Lambda_k$, $k\ne i$. Since the closures of these three sectors cover the plane, each of them has angle $2\pi/3$.

Let $x=p_+$. Then $x$ lies in all four chambers, and for small $y$, we have $\exp_x(y)\in\Int C_k$ if and only if $y$ lies in the open cone
\[
 V_k:=\{y\in T_xS^3:y_k>y_j\text{ for }j\ne k\}.
\]
The unit tangent vector of $L_i$ at $p_+$ is
\[
 q_i:=\frac{p_+-2e_i}{\sqrt3},\qquad\text{with}\quad\langle q_i,q_j\rangle=-\frac13\quad(i\ne j).
\]
Hence $q_1,\dots,q_4$ are the vertices of a regular tetrahedron. For $i\ne k$, the vector $y=q_i$ satisfies $y_k=y_j$ for $j\ne i$ and $y_k>y_i$. Hence $\overline{V_k}\cap S^2$ is the spherical triangle with vertices $q_i$, $i\ne k$. The case $x=p_-$ is the same.
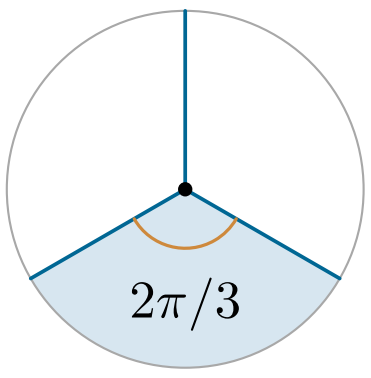
\Needspace{12\baselineskip}
\begin{center}
\begin{tikzpicture}[line join=round,line cap=round,
 wall/.style={line width=.7pt,MidnightBlue},
 labeltext/.style={font=\small,align=left,anchor=west},
 every node/.style={font=\small}]
\begin{scope}[xshift=0cm]
 \fill[MidnightBlue!11] (0,0)--(210:1.18) arc(210:330:1.18)--cycle;
 \draw[black!34,thin] (0,0) circle (1.18);
 \foreach \theta in {90,210,330} \draw[wall] (0,0)--(\theta:1.18);
 \draw[BurntOrange!80!black,semithick] (210:.39) arc(210:330:.39);
 \fill (0,0) circle (1.35pt);
 \node at (0,-.76) {$2\pi/3$};
 \node[labeltext] at (1.41,0) {\textit{Interior of $L_i$}\\[2pt]The three chambers in a\\plane normal to the arc.};
\end{scope}
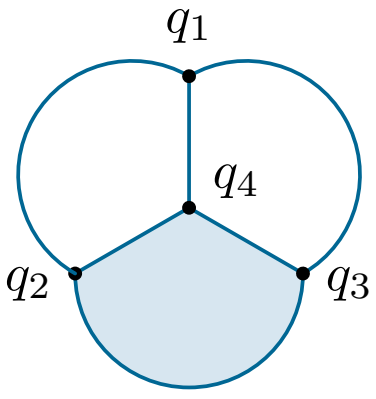
\begin{scope}[xshift=7.85cm,yshift=.03cm,scale=.87]
 \fill[MidnightBlue!11] (0,0)--(-.866025,-.5) arc(180:360:.866025)--cycle;
 \foreach \angle in {0,120,240}{
  \begin{scope}[rotate=\angle]
   \draw[wall] (0,0)--(-.866025,-.5) arc(180:360:.866025);
   \fill (-.866025,-.5) circle (1.5pt);
  \end{scope}}
 \fill (0,0) circle (1.5pt);
 \node at (0,1.38) {$q_1$};
 \node at (-1.22,-.58) {$q_2$};
 \node at (1.22,-.58) {$q_3$};
 \node at (.36,.20) {$q_4$};
 \node[labeltext] at (1.76,0) {\textit{Either endpoint}\\[2pt]The unit tangent sphere with\\the spherical section of $C_1$\\shaded in blue.};
\end{scope}
\end{tikzpicture}
\end{center}

In both cases, $x$ lies in the closure of $\Int C_k$ for at least three $k$. Let $N$ be a neighborhood of $x$. Since $u$ maps $\Int C_k$ into $R_k$, the set $u(N)$ meets at least three of the branches $R_k$. A geodesic in $T$ meets at most two components of $T\setminus\{o\}$. Hence $u(N)$ is not contained in a geodesic, and $x$ is not a regular point. Therefore, we have $L\subset S_{g_0}$. By Proposition~\ref{prop:cayley-lift}, every point outside $L$ is regular, and we conclude $S_{g_0}=L$.

Now we compute $\ord_xu$ for $x\in L$. Put $\alpha:=\ord_xu$. By Theorem~\ref{thm:tangent-unique}, the rescalings
\[
 u_r(y):=A_u(x,r)^{-1}u(\exp_x(ry))
\]
converge to the tangent map $u_0\colon\R^3\to\Sigma_4$ as $r\downarrow0$, where the $k$-th ray of $\Sigma_4$ contains $\gamma_k$. Let $y\in V_k$. For small $r$, we have $\exp_x(ry)\in\Int C_k$, and hence $u_r(y)$ lies on the $k$-th ray. Letting $r\downarrow0$, we conclude that $u_0$ maps $V_k$ into the $k$-th ray. Similarly, we have $u_0=o$ on $\partial V_k$. Since $u_0$ is nonconstant, there is $k$ with $u_0\not\equiv o$ on $V_k$. On $V_k$, the function $w:=d_T(u_0,o)$ is the arclength coordinate of $u_0$ along the $k$-th ray. Hence $w$ is a nonnegative harmonic function on $V_k$ with $w=0$ on $\partial V_k$, and by the strong maximum principle, we have $w>0$ in $V_k$.

Let $U:=V_k\cap S^2$. Since $u_0$ is homogeneous of degree $\alpha$, we have $w(r\omega)=r^\alpha\varphi(\omega)$, where $\varphi>0$ in $U$, $\varphi=0$ on $\partial U$ and $-\Delta_{S^2}\varphi=\alpha(\alpha+1)\varphi$. Since $\varphi>0$, it is a first Dirichlet eigenfunction of $U$, and we obtain
\[
 \alpha(\alpha+1)=\lambda_1(U).
\]

Let $x$ be an interior point of $L_i$, and let $(\rho,\theta)$ be polar coordinates on $(T_xL_i)^\perp$ with $\Lambda_k=\{0<\theta<2\pi/3\}$. Then $\rho^{3/2}\sin(3\theta/2)$ is a positive harmonic function on $V_k=T_xL_i\times\Lambda_k$ that vanishes on $\partial V_k$ and is homogeneous of degree $3/2$. Hence we have $\lambda_1(U)=\tfrac32\cdot\tfrac52$, and we conclude $\ord_xu=3/2$.

Let $x=p_\pm$. Then $U$ is a spherical triangle whose vertices are three vertices of a regular tetrahedron. By the construction of $\fTW$ in Section~\ref{sec:cone-spectra}, we have $\lambda_1(U)=\atet(\atet+1)$, and we conclude $\ord_xu=\atet$.

Since $3/2<\atet<2$, every point of $L$ has order less than two. Hence, by Lemma~\ref{lem:order-two}, we have $D_{g_0}=S_{g_0}=L$. By Proposition~\ref{prop:low-frequency-models} for $u_0$, the tangent cone of $v_{g_0}$ is $\vnd$ at the interior points of the arcs and $\vTW$ at $p_\pm$.
\end{proof}

\subsection{Stability of the graph under perturbations of the metric}\label{app:cayley-stability}

\begin{proof}[Proof of Theorem~\ref{thm:tetrahedral-example}]
Let $g_0$ be the metric constructed in Section~\ref{app:cayley-map}, and let $g$ be close to $g_0$. By Corollary~\ref{cor:fixed-target}\textup{(ii)}, the set of pairs $(g,x)$ with $x\in S_g$ is closed. Since $S_{g_0}=L$, the set $S_g$ lies in a small neighborhood of $L$. Every point of $L$ has order less than two for $u_{g_0}$. Hence, by Proposition~\ref{prop:compactness}\textup{(iii)}, we have $\ord_xu_g<2$ for every $x\in S_g$. Then Proposition~\ref{prop:clean-link} applies at every point of $D_g$, and by Lemma~\ref{lem:local-to-global-graph}, $D_g$ is a finite embedded graph whose vertices are the tetrahedral points of $g$. By Proposition~\ref{prop:tet-persistence}, there is exactly one tetrahedral point $p_\pm(g)$ near $p_\pm$. There is no other vertex, since $\ord_xu_{g_0}=3/2<\atet$ for $x\in L\setminus\{p_\pm\}$ and the order is upper semicontinuous by Proposition~\ref{prop:compactness}\textup{(iii)}.
\end{proof}

\begin{corollary}\label{cor:cayley-boundary}
Let $M$ and $T$ be as in Theorem~\ref{thm:tetrahedral-example}, and let $\Gamma:=\pi_1(M)=F_2$. Then the action of $\Gamma$ on $T$ represents a point $\xi$ of the Morgan--Shalen boundary $\partial\overline{\cX(\Gamma)}$.
\end{corollary}
\begin{proof}
The translation length of $\gamma\in F_2$ on $T$ is the length $m$ of a cyclically reduced word $s_1\cdots s_m$ conjugate to $\gamma$. For $t>1$, let $\rho_t\colon F_2\to\SL_2(\R)$ be a representation for which $\rho_t(a)$ and $\rho_t(b)$ have eigenvalues $t,t^{-1}$, and the four eigenlines are distinct and independent of $t$. For $s\in\{a,a^{-1},b,b^{-1}\}$, let $P_s$ be the projection onto the $t$-eigenline of $\rho_t(s)$ along the $t^{-1}$-eigenline. The coefficient of $t^m$ in $\tr\rho_t(\gamma)$ is $\tr(P_{s_1}\cdots P_{s_m})$. The kernel of $P_s$ is the image of $P_{s^{-1}}$, and consecutive letters of $s_1\cdots s_m$, including $s_m$ and $s_1$, are not inverse to each other. Hence this coefficient is nonzero, and we have
\[
 \lim_{t\to\infty}\frac{\log\bigl(2+|\tr\rho_t(\gamma)|\bigr)}{\log t}=m.
\]
Therefore, the representations $\rho_t$ converge to a point $\xi\in\partial\overline{\cX(\Gamma)}$ given by the translation length function of $T$.
\end{proof}

\bibliographystyle{amsplain}
\bibliography{references}

\begingroup
\scriptsize
\bigskip
\indent\textsc{Academy of Mathematics and Systems Science,
Chinese Academy of Sciences, Beijing 100190, China}\par
\nobreak\indent\textit{Email address}: \href{mailto:sqhe@amss.ac.cn}{\texttt{sqhe@amss.ac.cn}}\par
\endgroup

\end{document}